\documentclass[11pt,twoside,reqno]{amsart}
\usepackage[letterpaper,hmargin=1.05in,vmargin=1.02in,headheight=15pt,headsep=16pt]{geometry}
\usepackage[T1]{fontenc}
\usepackage{lmodern,amsmath,amssymb}
\usepackage[expansion=false]{microtype}
\usepackage[unicode,hidelinks,bookmarksnumbered=true,bookmarksopen=false,
pdfauthor={O. Kharlampovich and A. Miasnikov},
pdftitle={The isomorphism problem for one-relator groups},
pdfsubject={Incidence hierarchies and marked generalized Baumslag--Solitar groups}]{hyperref}
\usepackage{bookmark}
\newtheorem{theorem}{Theorem}[section]
\newtheorem{lemma}{Lemma}[section]
\newtheorem{proposition}{Proposition}[section]
\newtheorem{corollary}{Corollary}[section]
\newtheorem*{maintheorem}{Main Theorem}
\theoremstyle{definition}
\newtheorem{definition}{Definition}[section]
\newtheorem{example}{Example}[section]
\newtheorem{remark}{Remark}[section]
\numberwithin{equation}{section}
\newcommand{\verts}{\operatorname{Vert}}
\newcommand{\Hom}{\operatorname{Hom}}
\newcommand{\Z}{\mathbb Z}
\newcommand{\Q}{\mathbb Q}
\newcommand{\gp}[1]{\langle #1\rangle}
\newcommand{\BS}{\operatorname{BS}}
\newcommand{\Comm}{\operatorname{Comm}}
\newcommand{\Fix}{\operatorname{Fix}}
\newcommand{\Stab}{\operatorname{Stab}}
\newcommand{\I}{\mathcal I}
\newcommand{\M}{\mathcal M}

\newcommand{\ang}[1]{\langle #1\rangle}
\newcommand{\arx}[1]{\href{https://arxiv.org/abs/#1}{arXiv:#1}}

\newcommand{\Ax}{\operatorname{Ax}}
\newcommand{\iso}{\overset{\sim}{\longrightarrow}}

\newcommand{\bs}{\operatorname{BS}}

\newcommand{\cH}{\mathcal H}
\newcommand{\cB}{\mathcal B}

\newcommand{\rk}{\operatorname{rk}}

\newcommand{\End}{\Omega}

\newcommand{\cD}{\mathcal D}

\title[The isomorphism problem for one-relator groups]{The isomorphism problem for one-relator groups}
\author[O. Kharlampovich]{O.~Kharlampovich}
\author[A. Miasnikov]{A.~Miasnikov}
\date{December 22, 2026}

\begin{document}
\begin{abstract}
We give an algorithm
which decides whether two finite one-relator presentations define
isomorphic groups and constructs an isomorphism whenever one exists.

\end{abstract}
\maketitle
\begingroup
\fontsize{10}{12.6}\selectfont
\tableofcontents
\endgroup
\section*{Introduction}
Magnus solved the word problem for one-relator groups in
1932~\cite{01:Mag32}. We treat the uniform conjugacy problem
in~\cite{KMC}, see also  Gillis' announcement  ~\cite{CG}. Here we consider the isomorphism problem. Pietrowski solved this problem for one-relator groups
with nontrivial centre~\cite{Pie}, and Pride solved it for
two-generator one-relator groups with torsion~\cite{Pri}. The
torsion case for any finite number of generators follows from
Newman's spelling theorem and the isomorphism theorem for hyperbolic
groups of Dahmani and Guirardel~\cite{01:DGh,01:New}.

In the torsion-free case, our approach relies on the relative
hyperbolicity theorem established in~\cite{01:R}. Every torsion-free
one-relator group $G$ is hyperbolic relative to a canonical family
of subgroups, defined as the smallest malnormal family with the
property that every Baumslag--Solitar subgroup of $G$ is contained
in one of its members. This family may be empty, in which case $G$
is hyperbolic, or it may consist of $G$ itself. An important
additional property is that, whenever the family is nonempty,
every peripheral subgroup is contained, up to conjugacy, in a
distinguished nonfree two-generator subgroup of $G$. These
structural results, established in Theorem~A, Lemma~2.1 and
Corollary~3.3 of~\cite{01:R}, form the starting point of our
solution of the isomorphism problem.

\begin{maintheorem}
There is an algorithm which, given two finite presentations
\[
              \gp{X\mid w=1}\qquad\text{and}\qquad\gp{Y\mid v=1},
\]
decides whether the groups they define are isomorphic.
In the affirmative case the algorithm produces mutually inverse
isomorphisms by specifying the images of the generators.
\end{maintheorem}

At a peripheral subgroup a single isomorphism must carry each
incident tuple to its prescribed image, up to a separate conjugation
for each tuple. A passage across a torus edge imposes the same lattice
variable at its two ends. The possible values of different variables
may be dependent, so we must compute them jointly.

\subsection*{The marked comparison}
We form the incidence graph of commensurability classes of cyclic
subgroups and tori, then iterate a partition of the cyclic classes.
The forest theorems of Sections~\ref{05:sec:forest} and~\ref{05:sec:all}
yield a finite hierarchy with generalized Baumslag--Solitar (GBS)
groups at the terminal vertices.

For non-solvable GBS groups with jointly filling tuples, Theorem~\ref{main} solves the simultaneous marked isomorphism problem. Moreover, for each prescribed pair of conjugators whose difference belongs to a distinguished free abelian subgroup of rank two, the algorithm computes all simultaneously attainable differences in the corresponding integer coordinates. The resulting set is either empty or an effectively computable coset of a subgroup of \(\mathbb Z^{2r}\), where \(r\) is the number of prescribed pairs. This solves the mixed Whitehead problem for
such tuples. We bound the maximum cost along a path of marked
trees, allowing increases in cost. The bound is computable from
the two inputs even when no comparison exists.

\subsection*{The rank estimate}
For the remaining tuples we use Papin's least system of special
factors~\cite{P}. The most difficult case arises when a vertex group $V$ at the
last stage of our hierarchy is a non-solvable, non-unimodular
generalized Baumslag--Solitar group. Recall that the modular
homomorphism
\[
    \Delta:V\longrightarrow\mathbb Q^\times
\]
is defined by $\Delta(g)=n/m$ whenever
$ga^mg^{-1}=a^n$, where $a$ is a nontrivial elliptic element
and $mn\ne 0$. The group $V$ is non-unimodular if
$|\Delta(g)|\ne 1$ for some $g\in V$. 
Collapse the subgraphs carrying the marked factors, write $\Gamma$
for the resulting quotient graph and $V_z$ for the vertex groups.
For the signed modular homomorphism $\Delta$ we obtain
\[
 b_1(\Gamma)+
 \#\{z\in\verts(\Gamma):\Delta(V_z)\ne\{1\}\}\le 1
 \qquad\text{(Theorem~\ref{rank}).}
\]
By \cite[Corollary~3.3]{01:R} each canonical peripheral lies, up
to conjugacy, in a nonfree two-generator subgroup $P$. The full
incidence markings allow a splitting of $V$ to be lifted to an
action of $P$ preserving edge orbits and edge stabilizers.
Identifying vertex orbits increases the first Betti number of
the quotient. Counting rational characters gives the inequality.

Clay and Forester \cite[Theorem~1.2]{CF} decided ordinary GBS
isomorphism when one input graph has first Betti number at most
one. Here only the complementary graph $\Gamma$ has this bound.
The isomorphisms of the collapsed factors must extend with their
lattice data intact.

The algorithm first uses Sections~\ref{canonical-section},
\ref{rigid} and~\ref{outer} to obtain the markings. It descends the
hierarchy of Sections~\ref{05:sec:forest}--\ref{solv} and uses
the rank estimate to select the comparison in
Sections~\ref{jointintro}--\ref{circuit}. Section~\ref{finish}
assembles the local solutions.

\section{Canonical peripherals}\label{canonical-section}

For nonzero integers $p,q$ write
$\BS(p,q)=\gp{a,t\mid ta^pt^{-1}=a^q}$.
A GBS group is the fundamental group of a finite connected graph
of infinite cyclic groups. We use simplicial trees without inversions
and the conventions of \cite{01:Se}. A subgroup is \emph{carried}
by a family if it is contained in one of its members.

A conjugation-invariant family of nontrivial subgroups of $G$ is
\emph{malnormal} if distinct members intersect trivially and
$D\cap gDg^{-1}\ne1$ implies $g\in D$ for every member $D$.
Write $\mathcal M(G)$ for the least conjugation-invariant
malnormal family of subgroups of $G$ such that every subgroup
isomorphic to some $\mathrm{BS}(p,q)$, including
$\mathbb Z^2=\mathrm{BS}(1,1)$, is contained in a member
of $\mathcal M(G)$. By malnormality, each such subgroup $B$
is contained in a unique member $D_B$ of $\mathcal M(G)$.
Moreover, for every $g\in G$,
\[
    D_{gBg^{-1}}=gD_Bg^{-1}.
\]

 We call $G$ \emph{self-peripheral}
if $\M(G)=\{G\}$.

\subsection{Structural hypotheses and effective recovery}
For a finitely generated torsion-free one-relator group $G$ we use
\cite[Theorem~A]{01:R}. The family $\M(G)$ has finitely many conjugacy
classes, its members are finitely generated, and $G$ is hyperbolic
relative to a set of representatives. The empty family gives ordinary
hyperbolicity, and we allow $\{G\}$ for $G$ infinite.
By \cite[Lemma~2.1]{01:R} every relatively hyperbolic structure
on $G$ carries $\M(G)$. We recall the containment assertion
of \cite[Corollary~3.3]{01:R} in Section~\ref{rankinput}.
The following argument obtains the peripheral presentations from the
one-relator presentation alone.

Each canonical peripheral
$D$ is self-peripheral as an abstract group. Otherwise replace the
conjugates of $D$ by all translates of the smaller carrying family
inside $D$. Nontrivial intersections first identify the old conjugate
of $D$, then identify the two new members inside it. This contradicts
minimality. The same argument covers the empty replacement.

\begin{theorem}\label{01:canonical}
Assume Theorem~A of \cite{01:R}. For torsion-free $G$ one can compute generators
in $G$ and finite presentations for one representative of each conjugacy
class in $\M(G)$. This includes detecting $\M(G)=\varnothing$ and
$\M(G)=\{G\}$.
\end{theorem}

On $G\setminus\{1\}$ enumerate the least equivalence relation $\sim$ invariant
under simultaneous conjugation and satisfying
\[
 x\sim x^{-1},\qquad
 x\sim y\ \Longrightarrow\ x\sim xy,\qquad
 x\sim gxg^{-1}\ \Longrightarrow\ x\sim g,
\]
where conclusions involving the identity are omitted. Enumerate finite
derivations on words, allowing replacement of a word by an equal one
using Magnus's word algorithm \cite{01:Mag32}. We need only a positive test.

\begin{lemma}\label{01:classes}
After adjoining $1$ to each class, the noncyclic classes are exactly the
members of $\M(G)$.
\end{lemma}
\begin{proof}
The first two rules make the enlarged classes subgroups. The last rule
makes them malnormal. If $sb^ms^{-1}=b^n$, with $b,s\ne1$ and $mn\ne0$,
then $b^m\sim b^n$, so $s\sim b^m\sim b$. Hence the family carries every
Baumslag--Solitar subgroup, and thus carries $\M(G)$.

Conversely, augment $\M(G)$ by all maximal cyclic subgroups $E(b)$ of
loxodromic elements for this relative structure. This gives a malnormal
family partitioning the nonidentity elements. Indeed nonzero powers of a
loxodromic element are loxodromic and have the same unique maximal
elementary subgroup, which is cyclic and self-normalizing by torsion-freeness
and \cite[Lemma~2.1, proof]{01:R}. Membership in a common subgroup of
the augmented family therefore satisfies all the rules. Each class lies
in one such subgroup. Since every member of $\M(G)$ is noncyclic, the
two containments prove the lemma.
\end{proof}
\begin{proof}[Proof of Theorem~\ref{01:canonical}]
Enumerate finite tuples of finite nonempty sets $S_i$ of nonidentity
elements, requiring finite derivations that all elements of each $S_i$
lie in one class. Allow the empty tuple. Run in parallel the relative
hyperbolicity tests of \cite[Theorem~2]{01:DGp} for these tuples. On success
record whether the structure is proper, retain the presentations on the
supplied generators and require every
$P_i=\ang{S_i}$ to be noncyclic. This last test uses commutation of the
generators and, in the abelian case, the computed abelianization. Also
accept $\{G\}$ directly if $G$ is noncyclic and its nonidentity generators
have a common class.

On a successful relative test, let $\mathcal P$ consist of all conjugates
of the $P_i$. Each $P_i$ lies in a member of $\M(G)$ by
Lemma~\ref{01:classes}. Conversely $\mathcal P$ carries $\M(G)$ by
\cite[Lemma~2.1]{01:R}. The families coincide, since distinct members in
each family have trivial intersection. Different indices in a successful
indexed relative presentation cannot give conjugate infinite subgroups,
by relative almost malnormality. The direct test follows from
Lemma~\ref{01:classes}. Finally Theorem~A of \cite{01:R} gives a finite tuple of
finite generating sets for the desired family. All required equivalences
have finite derivations. Thus at least one search terminates.
\end{proof}

\subsection{The two-generator subgroup}\label{rankinput}
Suppose the canonical family is nonempty. The group contains a
Baumslag--Solitar subgroup and therefore has a nonfree two-generated
subgroup. For the nonempty cyclically reduced defining word $w$ in
the presenting free group $F$, the primitivity rank $\pi(w)$ is the
least rank of a subgroup of $F$ containing $w$ as a nonprimitive
element, with value $\infty$ if there is none. By Louder and Wilton
\cite[Theorem~1.5]{LW}, every subgroup of rank less than $\pi(w)$
is free. Torsion-freeness excludes rank one. Thus $\pi(w)=2$.
Let $P$ be the corresponding $w$-subgroup of \cite[\S3]{01:R}.
It is nonfree, two-generated and embedded in $G$, and
\begin{equation}\label{containment}
 \M(G)=\{gDg^{-1}: D\in\M(P),\ g\in G\}.
\end{equation}
In particular each peripheral under consideration lies in such a
$P$ after conjugacy. If $G$ itself is the peripheral then $G=P$.
We need the existence of $P$ in the character argument, so no
choice of a presenting pair for a proper peripheral is required.

\section{The incidence graph of cyclic groups and tori}\label{05:sec:forest}

For a subgroup $L$ write $[L]$ for its commensurability class, where
$L$ and $L'$ are commensurable if $L\cap L'$ has finite index in
both. No conjugation is taken in this definition. Write $[a]=[\gp a]$
for $a\ne1$ of infinite order. A \emph{torus} means a subgroup
isomorphic to $\Z^2$.

\begin{definition}
Write $\Comm_G(L)$ for the stabilizer of $[L]$ under conjugation.
Use one vertex for each cyclic class $[a]$ and one vertex for each
torus class $[P]$. Join $[a]$ to $[P]$ if $a^r\in P$ for some
$r\ne0$. We also use a directed edge
\[
       [a]\longrightarrow [d]\quad\text{if}\quad
       d^s a^m d^{-s}=a^n,\qquad smn\ne0,\quad |m|\ne|n|.
\]
Call these latter edges \emph{unbalanced}. Use just one edge per pair,
irrespective of the number of witnesses. Write $\I(G)$ for this graph,
forgetting directions when discussing paths.
\end{definition}

Both conditions are invariant under replacement by commensurable
representatives. For the second, the modular homomorphism on
$\Comm_G(\gp a)$ sends $g$ with $ga^mg^{-1}=a^n$ to $n/m$.
The ratio is independent of the exponents by taking common multiples,
and ratios multiply under composition. The condition says that some
power of $d$ is in this commensurator with absolute ratio different
from one. Taking further powers preserves this property. There are no
loops or opposite arrows. Indeed if both directions occurred, suitable
nonzero powers of $a,d$ would both belong to $\Comm_G(\gp a)$ and the
reverse relation would force the absolute ratio for the power of $d$
to be one by applying the modular homomorphism.

\begin{theorem}\label{05:thm:incidence}
For every finitely generated torsion-free one-relator group $G$,
the graph $\mathcal I(G)$ is a forest. Isomorphisms induce isomorphisms
of these forests, equivariant for the conjugation actions.
\end{theorem}

We use the one-relator hierarchy of Linton \cite[Theorem~4.13 and Remark~4.14]{05:Lin},
as in \cite[\S42.1]{01:R}. At a nonterminal step the current
group $J$ is an HNN extension of a one-relator group $B$ along two
free groups which are Magnus subgroups of $B$, possibly for different
choices of basis. The two choices are independent. To obtain such a basis for a Magnus subgraph,
extend its maximal tree to a maximal tree of the ambient graph.
The immersed attaching loop cannot be supported on the union of
the subgraph with that tree, since the extra tree edges form a
forest attached at single vertices. Thus an omitted basis letter
occurs in the relator. If the base presentation has no relation, the
corresponding groups are free factors. A free group given by a one-relator
presentation is treated using that presentation. Let $T$ be the Bass--Serre tree, $t$ the stable letter,
$\chi:J\to\Z$ the height with $\chi(t)=1$, and $K=\ker\chi$.
The graph $K\backslash T$ is a line. We orient the edges by increasing
height. A segment with noncyclic pointwise stabilizer is directed.
Indeed, two distinct incoming edges at a vertex have stabilizers with
cyclic intersection by the cyclonormality theorem of Bagherzadeh
recalled in \cite[p.~136]{05:Collins}, applied to the incoming Magnus
subgroup of that vertex group. The same holds for two outgoing edges.

\subsection{Distinguishing cyclic subgroups in an edge group}

Use the division ring $D$ of $K$ inside the ring of operators affiliated
to the group von Neumann algebra $\mathcal N(K)$, as in
\cite[\S\S10--12]{01:R}. Here one uses the strong Atiyah theorem \cite{05:JLA} for
torsion-free one-relator groups and its inheritance by subgroups.
In particular every nonzero element of $\Q K$ is invertible in $D$.
The automorphism $\sigma$ of $K$ given by conjugation by $t^N$, for
any $N\ge1$, induces an automorphism of $D$, also denoted by $\sigma$.

Let $I_L$ be the augmentation ideal of $\Q L$ for $L\le K$, and put
\[
 V_L=D\otimes_{\Q L} I_L,\qquad
 d_L(g)=1\otimes(g-1),\qquad
 F_L(g)=(g-1)^{-1}d_L(g)\quad (1\ne g\in L).
\]
Use left vector spaces over $D$ and omit the subscript for $L=K$.
By the augmentation sequence, $H_1(L;D)$ is naturally the kernel
of the multiplication map $V_L\to D$. Each $F_L(g)$ maps to $1$.
The identity $d_L(gh)=d_L(g)+g d_L(h)$ gives
\begin{equation}\label{05:eq:forest-f}
 F_L(g^m)=F_L(g)\quad(m\ne0),\qquad
 F_L(kgk^{-1})=k F_L(g)-d_L(k).
\end{equation}
In particular $F_L(g)=F_L(h)$ for commuting nonidentity elements
$g,h$, by the second formula with $k=h$. We may write $F([g])=F(g)$
when $g\in K$.

The same notation with $G$ in place of $K$ gives a short proof of
the generator bound, a special case of the vanishing argument in
\cite[Lemma~11.2]{01:R}.

\begin{lemma}\label{05:lem:two-generators}
A finitely generated torsion-free self-peripheral one-relator group
containing a Baumslag--Solitar group has exactly two generators
in any presentation with one defining relation.
\end{lemma}
\begin{proof}
Use $V_G$ over the division ring $D_G$. The affine action
$g\cdot v=gv-d_G(g)$ has a unique fixed point $F_G(g)$ for every
$g\ne1$. Therefore the nontrivial point stabilizers form a malnormal
family. Indeed a common nonidentity element forces two points to
coincide, and an element taking a point to itself is in its
stabilizer. Every Baumslag--Solitar subgroup fixes a point, since
its stable letter commensurates the cyclic group of the base and
\eqref{05:eq:forest-f} identifies the fixed points of all nonzero powers.
Self-peripherality gives a point $v$ fixed by $G$. Thus
$d_G(g)=(g-1)v$ for all $g$, and $V_G$ has dimension one, since the
$d_G(g)$ span and $v$ maps to $1$. Equivalently $H_1(G;D_G)=0$.
In the presentation chain complex on $m$ generators the first
boundary has rank one and the second has rank at most one. Hence
$m\le2$. A cyclic group cannot contain a Baumslag--Solitar group.
\end{proof}

\begin{lemma}\label{05:lem:forest-edge}
If $U$ is an edge stabilizer in $T$ and $a,b\in U\setminus\{1\}$,
then $F(a)=F(b)$ implies $[a]=[b]$.
\end{lemma}
\begin{proof}
First $H_1(U;D)\to H_1(K;D)$ is injective. At either endpoint the
map into the vertex group is injective by the following special
case of the Magnus homology argument of \cite[Lemma~11.1]{01:R}.
Choose a basis in which the Magnus subgroup omits a letter $x$
occurring in the cyclically reduced relator. Its Fox derivative
in that letter is nonzero in the group ring. Indeed the proper
prefixes, including the empty prefix, give distinct elements by
Weinbaum's theorem \cite{05:Weinbaum}. Oppositely signed occurrences
could use the same prefix position modulo the length only at a cyclic
cancellation. A cycle on the subrose that becomes a boundary thus
bounds a two-chain whose coefficient times this nonzero derivative
is zero. The coefficient vanishes in $D$, proving injectivity.
For a free factor the assertion is immediate.

Over a finite subinterval of $K\backslash T$, attach one
vertex at a time, beginning with the given edge and its endpoints.
The Mayer--Vietoris sequence for an amalgam shows that the homology
of the old group injects into that of the enlarged group since the
map from the attaching edge into the new vertex group is injective
on first homology. Passing to the directed union proves the assertion.
Here the edge inclusions and the vertex inclusions can be taken
in a lift of the line through the given edge.

Thus $F(a)=F(b)$ implies $F_U(a)=F_U(b)$, since their difference
in $V_U$ lies in $H_1(U;D)$. Suppose $[a]\ne[b]$. The two elements
freely generate a free group of rank two. Conjugate both inside $U$
so that $a$ is cyclically reduced in a free basis of $U$,
using \eqref{05:eq:forest-f}. For a basis letter $s$, let
$\partial_s$ be the left Fox derivative, with
$\partial_s(gh)=\partial_s g+g\partial_s h$ for group elements.
The $s$-coordinate of the common vector in the free basis of $V_U$
is an affiliated operator $v$ satisfying
\[
 (a-1)v=\partial_s a,\qquad (b-1)v=\partial_s b .
\]
In fact $v$ is bounded. The positive operator
\[
 L=(a-1)^*(a-1)+(b-1)^*(b-1)
\]
on $\ell^2(K)$ is bounded below by $(4-2\sqrt3)1$. Indeed it is
the direct sum of the Laplacians on the $4$-regular trees on the
right cosets of $\gp{a,b}$. For the bound, orient each tree towards
an end so every vertex has one parent and three children. On each
parent--child pair use
$2|u w|\le |u|^2/\sqrt3+\sqrt3|w|^2$ and sum over the edges.
Consequently
\[
 v=L^{-1}\big((a-1)^*\partial_s a+(b-1)^*\partial_s b\big)
 \in\mathcal N(K).
\]

Choose $s$ occurring in $a$ in either direction. The signed terms of
$\partial_s a$ are the starting vertices of the positively oriented
$s$-edges crossed by the path from $1$ to $a$ in the Cayley tree
of $U$, with sign given by the direction of traversal.
These edges represent distinct $\gp a$-orbits, since the path is
a fundamental segment of the axis of $a$. On one such orbit the
coefficient vector of $\partial_s a$ has exactly one nonzero entry,
equal to $1$ or $-1$. But the coefficient vector of $(a-1)v$ is
the difference of a shift of $v\delta_1$ and $v\delta_1$.
On an infinite cyclic orbit an $\ell^2$ sequence cannot have
first difference supported at just one point with a nonzero value,
since it tends to zero in both directions. This is a contradiction.
\end{proof}

\subsection{Acyclicity of the incidence graph}

\begin{lemma}\label{05:lem:forest-sum}
Let $W$ be a left $D$-vector space with a $\sigma$-semilinear map
$S$, where $\sigma$ is conjugation by $t^N$, $N>0$.
Let $y_1,\ldots,y_m\in J$ have height $N$ and pairwise distinct cyclic
commensurability classes. Suppose $m\ge1$ and $0\ne w_j\in W$ satisfy
\[
               S(w_j)=(t^N y_j^{-1}) w_j .
\]
Then $\sum_{j=1}^m w_j\ne0$.
\end{lemma}
\begin{proof}
Reorder the vectors so that $w_1,\ldots,w_r$ form a basis of their
span. Write $w_j=\sum_{i=1}^r B_{ji}w_i$, with $B_{ji}\in D$.
Applying $S$ and comparing coefficients gives
\[
 (t^N y_j^{-1})B_{ji}=\sigma(B_{ji})(t^N y_i^{-1}),
 \qquad y_j B_{ji} y_i^{-1}=B_{ji}.
\]
The latter identity is taken in the affiliated operators of $J$,
using the natural inclusion for $K\le J$.
Fix $i\le r$ and abbreviate $B_j=B_{ji}$. If $\sum_jw_j=0$, then
$\sum_jB_j=0$, with $B_i=1$.

We give the bounded-operator reduction because the $B_j$ themselves
need not have square-summable Fourier coefficients.
Since $y_i$ commutes with each $B_j^*B_j$, it commutes with the
spectral projections of $|B_j|$. For $M>1$ put
\[
 p=\bigwedge_{j=1}^m {\bf1}_{[0,M]}(|B_j|)\in\mathcal N(K).
\]
For large $M$ this projection is nonzero. Indeed the trace of
$1-p$ is at most the sum of the traces of the complements of the
individual projections, and that sum tends to zero. Each $B_jp$
is bounded, lies in $\mathcal N(K)$ and satisfies
$y_j(B_jp)y_i^{-1}=B_jp$. Its Fourier coefficients in $\ell^2(K)$
are therefore constant on the orbits of the permutation
$k\mapsto y_j k y_i^{-1}$ of $K$. Only finite orbits can carry
a nonzero coefficient. Thus the support is contained in
\[
    \{ k\in K: y_j^q=k y_i^q k^{-1}\text{ for some }q>0\}.
\]
For different $j$ these sets are disjoint, by taking a common
multiple of two exponents. The equality $\sum_j B_jp=0$ forces
each summand to vanish, whereas $B_ip=p\ne0$.
\end{proof}

\begin{proof}[Proof of Theorem~\ref{05:thm:incidence}]
Induct up the hierarchy. A free group has no torus or unbalanced
relation, by its free action on its Cayley tree.

For the proof only, subdivide each unbalanced edge by a new vertex.
Suppose there is a simple circuit, with successive cyclic vertices
$c_i=[x_i]$, $1\le i\le n$. Write $b_i$ for the intervening vertex
between $c_i$ and $c_{i+1}$, with indices modulo $n$. Choose an
element $e_i\in K\setminus\{1\}$ at each $b_i$ as follows.
\begin{itemize}
\item For a torus $P_i$ take any nonidentity element of $P_i\cap K$.
If $\chi(P_i)\ne0$, this intersection is cyclic. Otherwise all choices
give the same $F(e_i)$ by commutation.
\item For a subdivided arrow take a representative of its source.
It has height zero and is elliptic in $T$, by applying height and
translation length respectively to the unbalanced relation.
\end{itemize}
At a height-zero cyclic vertex $c_i$, both neighbouring values equal
$F(x_i)$. For a torus this follows by passing to powers and using
commutation. At the target of an arrow some nonzero power $k$ of
$x_i$ commensurates its source $a$. Identity~\eqref{05:eq:forest-f} gives
$F(a)=kF(a)-d(k)$ and hence $F(a)=F(k)$. At the source the equality
holds by definition.

We record the geometry when $x_i$ is a translation, possibly of
height zero. For either neighbour define a cyclic class as follows.
For a torus use the kernel of its action on the axis of $x_i$.
The torus contains a nonzero power of $x_i$, so this is an infinite
cyclic kernel. For an arrow $c_i$ must be the target, and we use
the source class. In the latter case every finite segment of the axis
is fixed by a nonzero power of a representative $a$ of the source.
Indeed the union $\bigcup_{r>0}\Fix_T(a^r)$ is a nonempty subtree,
since the fixed subtrees are directed by divisibility. It is invariant
under a nonzero power of $x_i$, hence contains the axis. A single
power suffices on a finite segment.

The two neighbouring classes so obtained are distinct. Equality for
two tori would give a common rank-two subgroup using a power of $x_i$
and a common kernel element. Equality for two arrows would repeat
an edge. In the mixed case a power of $x_i$ would centralize a power
of the source and also act with absolute ratio different from one,
which is impossible. Thus each finite axis segment has noncyclic
stabilizer. The axis is directed by cyclonormality, and $\chi(x_i)\ne0$.
In particular a zero-height cyclic vertex on the circuit is elliptic.

Now form the telescoping sum
\[
          \sum_{i=1}^n v_i=0,\qquad v_i=F(e_i)-F(e_{i-1}).
\]
If $\chi(x_i)\ne0$, the two classes just considered are precisely
$[e_i]$ and $[e_{i-1}]$. Indeed on a torus containing a power of
$x_i$ the height and the action by translations have the same kernel,
since both factor through translations of the directed axis. Taking
powers puts both representatives in the stabilizer of a single axis
edge. Thus $v_i\ne0$ by Lemma~\ref{05:lem:forest-edge}.

If such indices occur, choose a common $N>0$ and signed powers $y_i$
of the corresponding $x_i$ with $\chi(y_i)=N$, commensurating both
neighbouring classes. These powers exist by taking common multiples.
Conjugation by $t^N$ induces a semilinear map $S$ on $V_K$, applying
$\sigma$ to both factors. Since $y_i$ takes each neighbouring element
to a commensurable one, \eqref{05:eq:forest-f} with $k=t^Ny_i^{-1}\in K$
gives $S(v_i)=k v_i$. Lemma~\ref{05:lem:forest-sum} contradicts the
telescoping identity, since all the remaining summands vanish.

It remains to descend a circuit of elliptic, height-zero classes.
A torus on the circuit contains two independent commuting elliptic
elements and fixes a unique vertex, since edge groups are free.
For an arrow $[a]\to[d]$, powers of the two representatives likewise
fix a common vertex. Project a fixed point of the commensurating
power of $d$ to $\bigcup_{r>0}\Fix_T(a^r)$. The projection is fixed
by that power and by a power of $a$. The common vertex is unique even
after taking further powers. A free edge group cannot contain powers
of both, as these would still satisfy an unbalanced relation after
taking suitable multiples. Assign the resulting vertex of $T$ to $b_i$
in either case.

If the assigned vertices are not all equal, cut $T$ at an edge
separating two of them. There are at least two transitions between
the sides around the circuit. Each transition gives a cyclic vertex
having a nonidentity power in that edge group. These cyclic vertices
are distinct, yet the values of $F$ agree all around the circuit,
contradicting Lemma~\ref{05:lem:forest-edge}. Thus the assigned vertices
coincide. Taking powers of representatives in the common vertex
group gives the same simple circuit there. The incidence and arrow
conditions are unchanged for representatives lying in a subgroup.
This contradicts induction. Naturality follows from the definitions.
\end{proof}

\section{From the forest to a canonical splitting}\label{05:sec:connected}

In this section $G$ lies in a finitely generated torsion-free
one-relator group. Write $\I^+(G)$ for the union of components
containing edges. Property $(*)$ means that $\I^+(G)$ is nonempty and connected.
Connectivity differs from self-peripherality. In testing the
latter one may reuse elements obtained at earlier steps by malnormality.

\begin{theorem}\label{05:thm:connected}
Let $G$ be a finitely generated non-GBS subgroup of a torsion-free
finitely generated one-relator group. Suppose that $G$ has property
$(*)$. Then there is a canonical nontrivial minimal tree $S$ with finite
quotient, GBS vertex groups, and edge groups isomorphic to $\Z$,
$\Z^2$ or the Klein bottle group.
\end{theorem}

We give the stabilizer calculations, including the distinction between
a cyclic subgroup and its commensurability class. The graph for a
subgroup embeds in that of the ambient group. Indeed all definitions
use equations involving only the representatives and their powers.

\begin{lemma}\label{05:lem:edge-types}
In $\I(G)$ the stabilizer of a torus vertex is virtually $\Z^2$.
The stabilizer of an edge incident to it is either $\Z^2$ or a Klein
bottle group. An unbalanced edge has infinite cyclic stabilizer,
commensurable with its target.
\end{lemma}
\begin{proof}
It suffices first to work in the ambient one-relator group $J$.
For a torus $P$ consider a step of the hierarchy used in
Theorem~\ref{05:thm:incidence}. If $P$ is elliptic then $P$ and all
its finite-index subgroups have the same unique fixed vertex,
since edges are free. Its commensurator lies in that vertex group
and we descend. Otherwise $P$ acts by translations on a line and
its commensurator preserves the line. The pointwise kernel of this
commensurator lies in a free edge stabilizer and commensurates
the infinite cyclic kernel of $P$ on the line. It is cyclic, since
the stabilizer of a line in the free action of a free group on its
Cayley tree is cyclic. Both the kernel and the image of $P$ thus have
finite index in the corresponding groups for the commensurator.
This proves the first assertion. For a torus incidence the edge
stabilizer contains $P$, since $P$ centralizes the relevant power of
the cyclic representative. A torsion-free virtually $\Z^2$ group is
$\Z^2$ or the Klein bottle group. For instance, realize it as a
two-dimensional crystallographic group by Bieberbach's theorem.
A nontrivial rotation would have a fixed point. Thus the quotient
surface is a torus or Klein bottle.

For an arrow $[a]\to[d]$ put
$L=\Comm_J(\gp a)\cap\Comm_J(\gp d)$.
It contains a nonzero power of $d$. Every $h\in L$ centralizes
some nonzero power of $d$, by applying the modular homomorphism at
$[a]$ to $hd^ih^{-1}=d^j$ after multiplying $i,j$ by a common
suitable integer. If $d$ is elliptic, the unique vertex fixed by
suitable powers of $a,d$ in the proof of Theorem~\ref{05:thm:incidence}
is preserved by $L$, and we descend. If $d$ translates, $L$ acts
by translations on its axis. An element of the pointwise kernel lies
in a free edge group containing a nonzero power of $a$. As it
commensurates this power, it is trivial or has a nonzero power in
$\gp a$. The latter would make a nonzero power of $d$ centralize a
nonzero power of $a$, impossible. Thus $L$ embeds in the translation
group of the line. This proves the assertion in $J$ by induction.
Intersection with $G$ preserves the indicated finite-index subgroups.
\end{proof}

\begin{lemma}\label{05:lem:active}
Suppose a component $C$ of $\I(G)$ with an edge is $G$-invariant.
Then $\I^+(G)=C$. In fact a nonidentity element $g$ is elliptic on
$C$ if and only if $[g]\in C$, and pointwise stabilizers of
five-edge segments are trivial.
\end{lemma}
\begin{proof}
If $g$ fixes $[a]$, its modular ratio there is either unbalanced,
giving an arrow, or has absolute value one. In the latter case $g^2$
centralizes a nonzero power of $a$. Thus $[g]=[a]$ or a torus joins
the two classes. In either case $[g]$ is at distance at most two
from $[a]$. If $g$ fixes a torus vertex it has a power in the torus
by Lemma~\ref{05:lem:edge-types}, so $[g]$ is adjacent to it.
Conversely $g$ fixes $[g]$. These estimates even bound the diameter
of the fixed subtree by four.

A translating element on $C$ has cyclic centralizer, since the
pointwise stabilizer of its axis is trivial. Hence all elements of a
torus are elliptic. Sources of arrows are elliptic by the translation
length argument. Every torus and every arrow therefore lies in $C$.
\end{proof}

\begin{proof}[Proof of Theorem~\ref{05:thm:connected}]
Take the conjugation action on $\I^+(G)$. Directions of unbalanced
edges and types of incidence vertices exclude inversions.
A fixed torus vertex would make $G$ virtually $\Z^2$. A fixed
cyclic vertex would give a commensurated infinite cyclic subgroup.
A finitely generated group of cohomological dimension two with such a
subgroup is GBS by Kropholler's theorem \cite{05:Kro}. Here cohomological
dimension is at most two by Lyndon's asphericity theorem for the
ambient group. In dimension one use the Stallings--Swan theorem and
the free group axis argument. Thus neither fixed vertex is possible.

Let $S$ be the minimal invariant subtree. It is the union of the
axes, so is canonical. Its quotient is finite, since the translates
of the finitely many paths from a vertex to its images by generators
form a connected invariant subtree. The edge stabilizers were
computed in Lemma~\ref{05:lem:edge-types}. The vertex stabilizers are
finitely generated by the normal form theorem for a finite graph of
groups with finitely generated edge groups. Indeed one takes the
vertex letters in normal forms of a finite generating set together
with generators for all incident images. These give a subgraph of
groups with unchanged edges which generates the whole group and
intersects each vertex group in the chosen subgroup. At cyclic
vertices apply Kropholler's theorem again. At torus vertices both
possibilities are GBS.
\end{proof}
\section{A finite sequence of intrinsic partitions}\label{05:sec:partitions}

We now give a reduction for the case where the components do not
form a single tree. We use actual subgroups throughout, before
taking conjugacy classes. Write $\mathcal L$ for the set of cyclic
classes. Let $\mathcal P_0$ be the partition of $\mathcal L$ into
the cyclic vertices of the connected components of $\I(G)$,
including singletons. Given $\mathcal P_i$, form a multigraph $Y_i$
as follows. Its vertices are the parts $P\in\mathcal P_i$.
Write $H_P$ for the setwise stabilizer of $P$ under conjugation.
For each $c=[g]\notin P$ with $g^m\in H_P$ for some $m\ne0$, draw
one arrow
\[
           P \ \xrightarrow{\ c\ }\ Q,\qquad c\in Q\in\mathcal P_i .
\]
Keep different labels as different edges, even when two arrows have the
same endpoints. The components of $Y_i$ give the coarser partition
$\mathcal P_{i+1}$ by taking unions of parts. A forest in this section
has no parallel edges, including oppositely directed ones.

Every construction is invariant under isomorphisms. If $[g]\in P$
then $g\in H_P$, because $g$ fixes $[g]$ and permutes the parts.
If $P$ is contained in a later part $R$, then $H_P\le H_R$.

\begin{proposition}\label{05:prop:finite}
For a finitely generated torsion-free self-peripheral group $G$,
some $\mathcal P_n$ with $n<\infty$ has a $G$-invariant part.
\end{proposition}
\begin{proof}
Let $\mathcal P_\infty$ be the union of the increasing equivalence
relations. For a limit part $R$ and a fixed $c\in R$, denote its
successive parts by $P_i$. We have
\[
 \Stab_G(R)=\bigcup_i H_{P_i}
            =\{1\}\cup\{g\ne1:[g]\in R\}.
\]
If $hR=R$, then $hc$ and $c$ lie in some common $P_i$, so
$h\in H_{P_i}$. By torsion-freeness each $1\ne g\in H_{P_i}$
has a class $[g]$, already in $P_i$ or added by an arrow at the
next step. The reverse inclusions follow as above.

Thus distinct limit stabilizers meet trivially and form a
malnormal family by equivariance. For each $\BS(m,n)$ its
generators $a,d$ lie in one limit stabilizer, by an arrow if
$|m|\ne|n|$ and by the torus $\gp{a^m,d^2}$ otherwise.
Thus some limit stabilizer equals $G$ by self-peripherality.
A finite generating set lies in some $H_{P_n}$, as required.
\end{proof}

The next statement separates the precise extra acyclicity needed
from the issue of the edge groups. It suffices to work inside the
one invariant part in the statement.

\begin{theorem}\label{05:thm:successor}
Let $G$ be a finitely generated subgroup of a finitely generated
torsion-free one-relator group. Assume the least index with an
invariant part $R$ exists and is $n>0$.
Suppose that for $0\le i<n$ the subgraph of $Y_i$ on the parts
contained in $R$ is a forest. Then $G$ has a canonical nontrivial
splitting over infinite cyclic groups. Every vertex stabilizer has
an invariant part at stage at most $n-1$ in its own construction.
\end{theorem}
\begin{proof}
We will prove uniqueness of the invariant part at this stage under
the forest assumption on $R$. We prove the action statements needed
for this assertion.

At stage zero, if $g^m$ stabilizes $P$ but $[g]\notin P$, then
$g^m$ translates on the component of $\I(G)$ corresponding to $P$.
Indeed, fixing a cyclic vertex or a torus vertex puts $[g]$ in $P$,
by the distance argument of Lemma~\ref{05:lem:active}. That argument
uses only the single element acting on the component, and bounds the
diameter of its fixed subtree by four.

At each later stage $j\le n$ and $P\subseteq R$ in $\mathcal P_j$,
the part $P$ has a tree given by the corresponding component of
$Y_{j-1}$. If $h\ne1$ fixes a vertex $U$ in this component, then
$[h]\in P$. In fact $U$ either contains $[h]$ or is joined by an
arrow to the unique part containing $[h]$. Thus the diameter of
the fixed subtree is at most two. Again if $g^m$ preserves $P$ but
$[g]\notin P$, then $g^m$ translates on its tree.

It follows that at any stage $i<n$ the stabilizer of an arrow with
initial part $P\subseteq R$ and label $[g]$ is
\[
                    H_P\cap\Comm_G(\gp g).
\]
It contains $g^m$ for a nonzero $m$ and preserves the axis of $g^m$
on the tree for $P$. The pointwise kernel is trivial by the diameter
bound. A torsion-free subgroup of the simplicial isometry group of
a line that contains a translation is infinite cyclic. This proves
the edge assertion.

The tree for $R$ has no global fixed point by minimality of $n$.
The diameter bound shows that a translation has cyclic centralizer.
Consequently every torus has all its elements elliptic, and the
source of every unbalanced arrow is elliptic by translation length.
The endpoints of every original incidence or unbalanced arrow are
in $R$, since they are in the same initial part and at least one
of their cyclic classes belongs to $R$. Any other invariant part
would have to consist of isolated initial vertices. But an isolated
initial vertex $[a]$ has stabilizer consisting entirely of the
identity and elements commensurable with $a$, by the argument of
Lemma~\ref{05:lem:active}. It therefore has no outgoing arrow until
it joins a part with a nonisolated initial vertex. Distinct isolated
singletons can never join each other directly. Thus such an invariant
part would be a singleton, invariant already at stage zero.
This proves uniqueness. Taking the minimal subtree now gives a
canonical nontrivial tree with finite quotient. Its vertex groups
are finitely generated by the normal form argument.

For a vertex $P\in\mathcal P_{n-1}$, put $H=H_P$. Each class in $P$
has all its representatives in $H$. All earlier parts contained
in $P$ have stabilizers contained in $H$. The initial components in
$P$ are unchanged in $H$ since membership of a torus vertex forces all
its cyclic classes into the component, so the entire torus lies in $H$.
At later stages every internal arrow is retained, since its label
has a representative in $H$ and its initial stabilizer is unchanged.
For clarity, inclusion of any subgroup carries each of its parts into
an ambient part at the same stage. Inductively, an element stabilizing
a subgroup part stabilizes the ambient part containing it, since their
translates still intersect. Thus no earlier connections in $H$ can
join distinct ambient parts. The internal partitions agree through
stage $n-1$, where $P$ itself is $H$-invariant. This proves the
claimed decrease.
\end{proof}

At index zero a fixed isolated class already gives a GBS group by
the commensurated cyclic subgroup criterion.
\section{Acyclicity at every stage}\label{05:sec:all}

\begin{theorem}\label{05:thm:allforests}
Let $G$ be any subgroup of a finitely generated torsion-free
one-relator group. For every $i\ge0$, the multigraph $Y_i(G)$
is a forest, including the exclusion of two-edge circuits.
\end{theorem}

The proof works in the universal cover of the ambient presentation
complex. A hypothetical circuit gives a sum of two-chains equal to
zero. We follow one of its labels out to infinity. At most two summands
can contribute there. Their supports are constrained by actions on two
different trees. Together these constraints yield a finite filling
of a loop generating first homology in the cover corresponding to
an infinite cyclic subgroup, a contradiction.

\subsection{Ordered chains}

Write $J=\gp{X\mid r}$ for the ambient group. The free case is
immediate, so take $r$ cyclically reduced and nontrivial.
Fix a right-invariant total order on $J$. Such an order exists by
local indicability \cite{05:Howie}. Indeed, for a finite list of
nonidentity elements choose signs so their positive semigroup omits
the identity. To do this, map the subgroup they generate onto $\Z$,
give positive signs in the image to those with nonzero image, and
recurse on the strictly shorter list in the kernel. Compactness gives
consistent signs for all nonidentity elements, with no positive
product equal to one. The resulting positive cone defines a right order.

Let $W$ be the rational vector space of coefficient functions on $J$
with well-ordered support. Use operators on the right, composed in
the order of application. Right multiplication by group elements
acts by actual right translations. Every nonzero $p\in\Q J$ acts
injectively. Indeed if $s$ is the least support element of a nonzero
row, the least of $su$ for $u\in\operatorname{supp}(p)$ is achieved
just once in the product, by right invariance.

For $a\ne1$, right multiplication by $a-1$ is bijective on $W$.
Inverting on a point mass gives
\begin{equation}\label{05:eq:order-inverse}
\delta_s(a-1)^{-1}=
\begin{cases}
 -\sum_{j\ge0}\delta_{sa^j},&sa>s,\\
 \phantom{-}\sum_{j<0}\delta_{sa^j},&sa<s .
\end{cases}
\end{equation}
For a general row these sums are well defined. On each orbit the
input support is bounded below in the order along the orbit, so
each output coefficient is a finite sum. The union of the resulting
supports is well ordered. Otherwise take a strictly decreasing
sequence of outputs from one of the two cases. Pass to a subsequence
with both the starting points and the absolute values of the
exponents nondecreasing. The corresponding outputs are nondecreasing
by right invariance and the chosen direction on each orbit.
Telescoping proves the inverse formula. No left invariance is used.

We need a quantitative observation. A term
\begin{equation}\label{05:eq:term}
       (a_1-1)^{-1}\cdots(a_k-1)^{-1}d,\qquad d\in J,
\end{equation}
has associated set
$\{a_1^{n_1}\cdots a_k^{n_k}d:n_j\in\Z\}$, allowing all signed
powers. If the map from $\Z^k$ to this set has multiplicity at most
$M$, the row obtained from $\delta_1$ has coefficients bounded by
$M$ in absolute value. This follows by successive application of
\eqref{05:eq:order-inverse}, since each tuple contributes at most once.
In particular the assertion is independent of changes of direction
among the different orbits.

Identify the cellular boundary of a two-chain in the universal cover
with right multiplication by the row $p=(\partial_x r)_{x\in X}$
of Fox derivatives evaluated in $J$. Some entry is nonzero by
asphericity, so this boundary is injective on $W$ as well.
For a word $u$ representing $a\ne1$, let $d(u)$ be the row of
the path from $1$ reading $u$, and write
\[
                 L(u)=(a-1)^{-1}d(u).
\]
All formulas with $L$ are identities of right operators. We have
$d(uv)=d(u)+a d(v)$ and $L(u^m)=L(u)$ for $m\ne0$.
If words $u,v$ represent the same element, $d(u)-d(v)$ is a finite
boundary, since the universal cover is simply connected.
Consequently changing words for a cyclic class changes $L$ by a
boundary with a primitive of the form $(a^m-1)^{-1}b$,
$b\in\Q J$, after taking common powers. Here and below a primitive
of a row $w$ means a two-chain operator $B$ with $Bp=w$.

\subsection{Primitives for a part}

Assume by induction that the graphs before stage $i$ are forests.
For a part $P$ at stage $i$ let $T_P$ be its initial incidence tree
if $i=0$, or its component of $Y_{i-1}$ otherwise.
The pointwise stabilizer argument in the proof of
Theorem~\ref{05:thm:successor} is local to this component and does
not require a globally invariant part. It shows that a nonidentity element $a\in H_P$
fixes a vertex of $T_P$ exactly when $[a]\in P$. All pointwise
stabilizers of five-edge segments are trivial. These assertions
include singleton parts.

Say that a subset of $H_P$ has bounded displacement if its orbit
of a chosen vertex $o_P\in T_P$ is bounded. The choice of vertex
does not affect this property.

\begin{lemma}\label{05:lem:chain-primitive}
If $u,v$ represent classes in $P$, then $L(u)-L(v)$ has a primitive
which is a finite rational linear combination of terms
\eqref{05:eq:term}. Each term has bounded multiplicity, and all its
products before the final letter $d$ lie in $H_P$ and have bounded
displacement on $T_P$.

If $u$ represents $g\in H_P$ with $[g]\notin P$ and $v$ represents
a class in $P$, one may use the same terms preceded by
$(g-1)^{-1}$. The resulting terms still have bounded multiplicity.
Their products before $d$ move $o_P$ into a bounded neighbourhood
of the axis of $g$.
\end{lemma}

\begin{proof}
At stage zero follow the incidence path between the two classes.
Passage through a torus uses powers of two independent commuting
elements. For an unbalanced arrow take powers witnessing its
relation. Both cases have the form $y a^m y^{-1}=a^n$, with $[y]$
and $[a]$ distinct, including $m=n=1$ in the commuting case.
Let $U,V$ represent $a,y$, respectively. Direct differentiation gives
\[
 d(VU^mV^{-1}U^{-n})=(a^n-1)(y-1)\big(L(U)-L(V)\big).
\]
The left side is a finite boundary. Hence the required primitive is
$(y-1)^{-1}(a^n-1)^{-1}b$ for some $b\in\Q J$. The products
$y^j a^{nk}$ are all distinct since the classes differ. Both
generators fix vertices of $T_P$, so the products have uniformly
bounded displacement. Changes of representatives use the one-factor
primitives just described. Adding along the path proves the first
assertion at stage zero.

At any stage the first assertion implies the second. With $u$
representing $g$, direct use of the path identity gives
\[
       (g-1)\big(L(u)-L(v)\big)= L(v)-L(uvu^{-1}).
\]
The two classes on the right are in $P$. Prepend $(g-1)^{-1}$ to
the primitive for their difference. If $B\subset H_P$ has displacement
at most $C$, the number of expressions of a given element as $g^n b$,
$b\in B$, is bounded independently of that element. Indeed two
expressions imply $|n-n'|\ell_{T_P}(g)\le2C$ by comparing the points
$g^n o_P$ and $g^{n'}o_P$. Here $\ell_{T_P}(g)>0$ is the translation
length. This proves both the multiplicity and the axis bound.

For the first assertion at stage $i>0$, take the path in $T_P$
between the earlier parts containing the two classes. On each edge
choose one word representing a power of its label preserving both
endpoints. At an intervening vertex $U$ both words under comparison
represent nonidentity elements of $H_U$. Insert any word of a class
in $U$ between them. The two assertions already proved for $U$ supply
the primitives, including at the ends of the path and when the path
has length zero. Every product before $d$ in such a term belongs
to $H_U$, so fixes the vertex $U$ of $T_P$. This proves the first
assertion and finishes the induction.
\end{proof}

\subsection{Two simultaneous constraints on the support}

We give the needed geometric assertion separately. Trees have their
simplicial metrics. A finite step set means that successive elements
$h,h'$ of a sequence satisfy $h^{-1}h'\in E$ for a fixed finite set $E$.

\begin{lemma}\label{05:lem:two-trees}
Suppose $L$ acts without inversions on trees $T_1,T_2$ and no
nonidentity element fixes a vertex in both. In either tree the
pointwise stabilizer of any segment of length $A$ is trivial, where
$A\ge1$ is fixed. Fix vertices $o_j\in T_j$ and $1\ne g\in L$.
In each tree let $Z_j$ be the axis of $g$ if it translates, and a
single fixed vertex otherwise. There is no infinite sequence $h_n\in L$
with a finite step set, pairwise distinct cosets $\gp g h_n$, and
\[
              d(h_n o_j,Z_j)\le C\qquad(j=1,2)
\]
for a fixed $C$.
\end{lemma}

\begin{proof}
First, any sequence of distinct elements with a fixed finite step set
whose two projected vertex sequences have diameters at most $a,b$ has
bounded length, uniformly in the positions of the projections.
We prove this by induction on $a+b$ for nonnegative integers.
If both bounds are zero the assertion follows from the common
stabilizer hypothesis. If a bound is not attained, decrease it.

For positive first diameter $a$, let $p$ be the midpoint of a
diameter, allowing edge midpoints. Every pair at distance $a$ has
midpoint $p$. Indeed the convex hull has radius $a/2$ about $p$,
as follows by projection to the chosen diameter. In a subinterval
whose successive geodesic segments avoid $p$, the first coordinates
lie in one branch at $p$, so have diameter at most $a-1$.
Induction shows that visits of the joined path to $p$ have bounded
gaps, also at the ends. Such a visit occurs on the translate by
$h_n$ of one of the finitely many segments $[o_1,s o_1]$ for $s\in E$.
Consequently at every index $k$, $h_k$ takes a point from a fixed
finite list to $p$. To form the list take vertices and edge midpoints
of the model segments and translate by words of bounded length in
$E^{\pm1}$. If $a=0$, just use $o_1$. Apply the same reasoning in
the second tree. Each pair of choices determines at most one $h_k$,
since fixing a midpoint also fixes both endpoints. This proves the
uniform bound.

Now choose an integer $D>2C+A+2$. In any sufficiently long block
the projected diameter is greater than $D$ in at least one tree.
The length of the block can be fixed using the preceding bound.
The large diameter occurs in a tree where $g$ translates. Some pair
in the block has the form $h,hw$, with $w$ from a fixed finite list,
and $h[o_j,wo_j]$ contains a segment of length $A$ on the axis of $g$.
Indeed both endpoints are within $C$ of the axis. There are only
finitely many choices of the directed subsegment in the model segment,
and only finitely many choices for its image modulo $\gp g$. The
trivial stabilizer condition determines $h$ up to left multiplication
by a power of $g$. Thus every such block contains a member of the
same finite set of cosets, which is impossible for infinitely many
disjoint blocks.
\end{proof}

\subsection{The circuit and its limiting two-chain}

\begin{proof}[Proof of Theorem~\ref{05:thm:allforests}]
Assume that $i$ is the first failure. Choose a simple circuit in $Y_i$,
allowing two parallel edges. Each label is a cyclic class $c$, and
every arrow with that label ends at the same part, namely its owner,
the part containing $c$. Thus a label occurs at most twice, and a
repeated label occurs at the two edges incident to its owner.
For each label choose a single word representing a nonzero power
preserving all its endpoints on the circuit.

Traverse the circuit. At a part $U$ take the difference of the
normalized rows $L$ of the outgoing and incoming words in this
traversal, irrespective of the original orientations. With equal labels
take zero. Otherwise apply Lemma~\ref{05:lem:chain-primitive}, inserting
an auxiliary class in $U$ between the two words. Evaluate the resulting
primitive on $\delta_1$, and call the row $f_U\in W$.
Its coefficients are uniformly bounded, and
\begin{equation}\label{05:eq:sumchain}
                            \sum_U f_U=0
\end{equation}
by telescoping the boundaries and using injectivity on $W$.
The support of $f_U$ lies in finitely many sets $H_U d$.
Writing an entry there as $k d$, $k\in H_U$, the point $k o_U$
is either in a fixed ball or a bounded distance from one of the axes
of the incident labels which translate on $T_U$. All statements here
apply piece by piece in a fixed finite union of such sets.

Choose an arrow with initial part $P$ and label represented by $g$.
The other incidence at $P$ on the circuit has a different label,
represented by $h$. We have $[g]\notin P$, so $g$ translates on $T_P$.
If the label occurs once, let $Q$ be its owner. If it occurs twice,
let $Q$ be the other initial part. In this second case the owner has
zero row. In either case $P\ne Q$ and $g\in H_P\cap H_Q$.

For arbitrary coefficient functions use left translation, so the
coefficient of $g^{-n}f_U$ at $s$ is $f_U(g^n s)$. These translations
are performed after evaluation and need not preserve $W$. Their
commutation with the finite right boundary is automatic.
Choose $\eta\in\{1,-1\}$ so the expansion of $\delta_1(g-1)^{-1}$
uses the ray in direction $g^\eta$. Consider the averages
\[
        f_{U,N}=\frac1N\sum_{n=1}^N g^{-\eta n} f_U.
\]
Since the coefficients are uniformly bounded, a common subsequence
converges coefficientwise to real rows $z_U$ by countability. These
rows are $g$-invariant, by subtracting successive translates of
the averages.

We justify the following support conclusions.
\begin{enumerate}
\item The only possibly nonzero rows are $z_P,z_Q$.
\item For $U=P,Q$ the support of $z_U$ lies in a finite union of
$H_U d$. In each piece, writing $s=k d$, $k\in H_U$, the point
$k o_U$ is a uniformly bounded distance from the $g$-axis in $T_U$
or, when $g$ is elliptic, from a fixed vertex of $g$.
\end{enumerate}
Indeed a nonzero coefficient at $s$ requires infinitely many
$g^{\eta n}s$ in one of the support pieces of $f_U$. Two occurrences
give a nonzero power of $g$ in $H_U$. If $U$ is not its owner, this
power translates on $T_U$. Taking a further subsequence of the
exponents in a single residue class modulo that power, the points
in the piece follow an orbit of a translation. This excludes a bounded
piece. An axis of an incident label must share a ray with that
translation. Two translations with such axes have commensurable
cyclic subgroups here. Suitable signed powers agree on a tail of
the ray, so their quotient fixes a five-edge segment and is trivial.
This forces the label $[g]$ at $U$. At the owner the repeated-label
case contributes zero. This proves (1).

For (2), $g$ itself belongs to $H_U$ at both indicated parts.
In the translating case the only remaining axis is that of $g$,
and its neighbourhood is $g$-invariant. In the elliptic case fix
a vertex $v$ of $g$. If an orbit $g^{\eta n} k o_U$ meets a bounded
piece infinitely often, the distance from $k o_U$ to $v$ is bounded
by the radius of that piece and the distance of its centre to $v$.
Otherwise it meets a fixed neighbourhood of an axis $B$ of the
other label infinitely often. All these orbit points have the same
distance from $v$. Their projections to $B$ therefore lie in a finite
segment, which for now may depend on $k$. Two of them have the
same projection. Their distance is at most twice the neighbourhood
radius $C'$, so a nonzero power $g^j$ moves $k o_U$ by at most $2C'$.
In a tree the displacement of an elliptic isometry is twice the
distance to its fixed subtree. That subtree for $g^j$ contains $v$
and has diameter at most four. Hence
$d(k o_U,v)\le C'+4$, independently of $k$. This proves (2).

By \eqref{05:eq:sumchain} we have $z_P=-z_Q$. The boundary of $z_P$
is, up to sign, the chain
\begin{equation}\label{05:eq:line}
                          \sum_{n\in\Z} g^n d(u)
\end{equation}
where $u$ is the chosen word representing $g$. Indeed, along the
chosen direction the translates of the one-sided series for $g$
converge coefficientwise to this two-sided series with the appropriate
sign. The terms for $h$ disappear since the intersection of a coset
$\gp g s$ with a coset $\gp h d$ has at most one point when the two
classes differ. Finite right multiplication commutes with these limits.

Put $L=H_P\cap H_Q$. No nonidentity element fixes a vertex in both
$T_P$ and $T_Q$, since its class would belong to both parts.
By (2) the support of $z_P$ is contained in a finite union of sets
$L d$ satisfying the two bounds in Lemma~\ref{05:lem:two-trees}.
Indeed intersect the finitely many pairs of cosets, take one
representative of each nonempty intersection and absorb the fixed
change of origins into the constants.

Project the $g$-invariant chain to the cover of the presentation
complex corresponding to $\gp g$, taking one coefficient per orbit.
The two-sided chain \eqref{05:eq:line} descends to the loop reading $u$
once. Indeed each edge of $d(u)$ contributes once to its orbit.
This is a finite cycle representing a generator of the first homology
of the cover over $\mathbb R$. The projected two-chain may initially
have infinite support. Join its nonzero cells when their boundaries
share an edge. Every component is finite. Otherwise local finiteness
gives an infinite simple path. Lift the path successively, taking
cells with a shared boundary edge at each step. Their indices in $J$
have a finite step set because the relator is finite. Write each
index as $k d$ using the finitely many representatives above.
The elements $k\in L$ still have a finite step set and obey both
bounds. Each coset $\gp g k$ occurs at most as many times as there
are representatives $d$. Hence there are infinitely many such
cosets. Choose a simple ray in the locally finite connected graph
of visited cosets with edges given by the steps. Lift this ray
successively by left multiplying the chosen steps by powers of $g$,
which preserves both bounds. The result contradicts
Lemma~\ref{05:lem:two-trees}.

Only finitely many components touch the finite boundary cycle.
Retain these and discard the rest. Distinct components have no
common boundary edge, so the result is a finite two-chain with the
same boundary. This would kill the generator of the first homology
of the cover. The contradiction completes the induction.
\end{proof}

\section{Recovering the incidence hierarchy}\label{01:sec:rec-inc}

The preceding forest and stabilizer theorems allow us to recover
the initial tree with all its incidence groups.
\begin{theorem}\label{01:thm:rec-inc}
Let $L$ be a nontrivial finitely generated subgroup of a torsion-free
finitely generated one-relator group. Suppose a finite presentation
of $L$ is given and some intrinsic partition of $L$ has an invariant
part. One can compute the least such index and the entire finite
hierarchy of minimal incidence trees, with presentations, inclusion
maps and markings. At positive index the edges are cyclic. At index
zero one obtains either a GBS presentation or the minimal initial
tree with GBS vertex groups and cyclic, rank-two abelian or Klein
bottle edge groups. In particular the assertion applies to each
nontrivial self-peripheral subgroup with a given finite presentation.
\end{theorem}

Recall that a label $[a]$ is a commensurability class of infinite
cyclic subgroups, taken without conjugacy. The initial graph
$\I(L)$ joins labels to the commensurability classes of tori
containing a power of a representative. It also has arrows
$[a]\to[d]$ if some power of $d$ commensurates $\gp a$ with
absolute modular ratio different from one. The parts at stage zero
are the sets of labels of its connected components. In $Y_i(L)$
an arrow from a part $P$ at stage $i$ is specified by a label
$[g]\notin P$ such that a nonzero power of $g$ stabilizes $P$.
It ends at the part containing $[g]$. Components give the parts
at stage $i+1$. Write $k(L)$ for the least index with an invariant
part, whenever defined.

By Theorems~\ref{05:thm:incidence}, \ref{05:thm:connected},
\ref{05:thm:successor} and \ref{05:thm:allforests}, at $k=k(L)$
for a non-GBS group there is a
distinguished invariant part. Its tree is the corresponding
component of $\I(L)$ for $k=0$ and of $Y_{k-1}(L)$ otherwise.
Write $S(L)$ for its minimal subtree. The action has finite quotient.
Pointwise stabilizers of segments of length five at zero and three
at positive index are trivial. A label belongs to the distinguished
part exactly when its representative is elliptic on $S(L)$. Passing
to the minimal subtree preserves ellipticity by nearest-point
projection. Every other part at $k$ is a singleton. Indeed all
nonisolated initial components belong to the distinguished part.
For a torus this follows because the centralizer of a translation
is cyclic, and for an unbalanced arrow the source is elliptic by
translation length. Isolated singleton labels have no outgoing
arrows until they join another part, since every nonidentity
commensurator of such a label has that very label. At $k+1$ all
labels belong to a single part, since every element preserves
the distinguished part. A GBS group has just one part already at
zero, since all elements commensurate its fibre. Thus membership
in the distinguished part at any stage $i\ge k$ requires at most
an ellipticity test when the minimal tree is supplied.

\subsection{Local parts in an arbitrary cyclic splitting}

The next observation certifies the least index without first
deciding equality of arbitrary parts in the input group.

\begin{lemma}\label{01:lem:rec-delta}
Let $T$ be an $L$-tree with infinite cyclic edge groups. At each
vertex $v$ use the stage $i$ parts of $L_v$. Make a graph $\Delta_i$
of pairs $(v,D)$ with $D$ such a local part. Over every edge of $T$
place one edge joining the two local parts containing its label.
Components of $\Delta_i$ project injectively onto subtrees of $T$
and correspond bijectively to the global parts at stage $i$ containing
elliptic labels. The local part at $v$ is the intersection of the
global part with the labels visible at $v$. Each other global part
is a singleton translating label.
\end{lemma}
\begin{proof}
Put $T_c=\bigcup_{m\ge1}\Fix_T(a^m)$ for $c=[a]$. It is independent
of the representative and, when nonempty, is a subtree by divisibility.
The projection of a component is injective since there is only one
edge over each edge of $T$. Distinct components have edge-disjoint
images. We verify inductively that the image for $P$ is
$T(P)=\bigcup_{c\in P} T_c$ and contains the axes of all its
translating labels.

At zero a torus acting elliptically is visible in one vertex group.
For an unbalanced arrow with elliptic target the source is elliptic,
and a power of the target preserves the source subtree $T_c$.
Project a fixed vertex of this power to $T_c$ to see the arrow in
a vertex group, passing to powers. Identifications of the same label
along $T_c$ are precisely the ones in $\Delta_0$. A torus acting by
translations on a line has a unique elliptic label, its kernel class.
An arrow with translating target has elliptic source whose subtree
contains the target axis. Each translating label has at most one
such incidence or arrow. Indeed the associated elliptic class is
forced by any edge on the axis. Two tori with this class and the
common translating label are commensurable, and an arrow and a torus
would give incompatible absolute modular ratios. The translating
labels consequently do not identify two different components.

Suppose the description holds at stage $i$. A singleton translating
part has no outgoing arrow. For an arrow $P\to Q$ labelled by a
translation $g$, the source subtree $T(P)$ contains its axis by
invariance under a power. Hence $Q$ must be a singleton, since
otherwise its subtree would contain the same axis. The incoming
arrow is also unique by edge-disjointness. Thus these arrows only
attach singletons. For an elliptic label $c=[g]$, the arrow from
$P$ is visible locally at every vertex of $T_c\cap T(P)$. This
intersection is nonempty by projecting a fixed vertex of a power
preserving $P$ onto $T(P)$. At any vertex of the intersection a
common further power fixes the vertex and preserves the local part.
Conversely local arrows give global arrows, since a local part
determines its global part and distinct local parts at a vertex
remain distinct. Taking components therefore joins the local
components exactly along the prescribed edges of $\Delta_{i+1}$.
Their new subtrees contain the previous axes and the axes of the
newly attached translating labels. This proves the induction.
\end{proof}

\subsection{Effective tree operations}\label{01:sec:rec-axis}

We use the normal form algorithm for a finite graph of groups with
decidable word problem in its vertex groups and decidable membership
in the images of the edge groups. A successful membership test can
always be followed by enumeration of an expression in the edge group.
In particular one computes geodesic segments, stabilizer coordinates,
translation lengths and a period of an axis by cyclic reduction.
Membership in a cyclic subgroup is recursive. For a hyperbolic
generator compare translation lengths, leaving at most two exponents.
For an elliptic generator find a fixed vertex, test the candidate
there and descend to its vertex group.

We need both orbit comparison and generators of the stabilizer of
an axis of a hyperbolic element. We first give the details in a GBS
tree. For $h$ hyperbolic write $A_h$ for its axis and $F_h$ for the
pointwise kernel there. Write $\Delta(h)=n/m$ when $h a^m h^{-1}=a^n$
for a nontrivial fibre element $a$ and $mn\ne0$.
The kernel is trivial if $|\Delta(h)|\ne1$, since an infinite cyclic
kernel would be normalized by $h$. Otherwise, at a vertex $o\in A_h$,
\[
      F_h=\Stab(o)\cap\Stab(ho).
\]
Indeed an element of this intersection and its conjugate by $h^{-1}$
lie in the same cyclic vertex group and have exponents equal up to
sign. The intersection is computable by transporting powers over
one period using the edge indices.

For hyperbolic $h,k$, choose positive $r,s$ giving equal translation
lengths for $h^r,k^s$. A transporter $g$ takes $A_h$ onto $A_k$
if and only if
\[
                gh^rg^{-1}=k^{\pm s}f,\qquad f\in F_k.
\]
After left multiplication by a power of $k$, the image of $o$ is
one of finitely many vertices of a period. For each compatible vertex
the possible $g$ form a coset of a cyclic vertex group. The equation
now has only powers of elliptic elements with unknown exponents
among fixed words. Such equations in a GBS graph are decidable by a
finite disjunction of linear integer systems. Write the words as
edge paths, and at any possible pinch require the intervening exponent
to be a multiple of the edge index, introducing its quotient as a
variable. Replace that exponent using the index at the other end.
Each pinch shortens the path. For the identity a full reduction and
zero final exponent are necessary and sufficient.
This finds one transporter for each feasible position and orientation.
For $k=h$, together with $h$ and $F_h$ these generate the entire
axis stabilizer, since the remaining ambiguity fixes the line pointwise.

In a GBS group two tori with transverse elements translating on
a common axis are commensurable. Indeed their nontrivial kernels and
translation images have finite index in the corresponding groups of
the axis stabilizer. The converse follows by taking common powers.
For an unbalanced translation the axis stabilizer is infinite cyclic,
since the pointwise kernel is trivial and the group torsion-free.
This stabilizer is exactly the cyclic subgroup's commensurator.

Given a rank-two abelian or Klein bottle subgroup of a GBS group
with a specified finite-index lattice $\gp{h,f}$, where $h$
translates and $f$ is nontrivial and elliptic, its membership
problem is decidable. Try the finitely many cosets of the lattice.
At $o\in A_h$ the image of $o$ under $h^m f^n$ determines $m$,
since $f$ fixes $A_h$ pointwise. The remaining test is cyclic
membership. Thus equality of the given subgroup with the axis
stabilizer is decidable by testing the stabilizer generators, since
the given subgroup preserves the axis.

\subsection{Certificates at index zero}

Enumerate finite graphs of groups with nontrivial minimal tree,
of the following types. On cyclic-class vertices give a GBS graph
and declare its elliptic fibre class to be the prescribed label.
On torus-class vertices give a rank-two free abelian or Klein bottle
group and use the class of its finite-index torus. Mark every edge
as a torus incidence or an oriented unbalanced arrow.
All identifications below are in the vertex groups of the graph,
using the usual transports for the chosen lifted edge.

For a torus incidence take a rank-two abelian or Klein bottle edge
group. Give a finite-index abelian lattice with one generator mapping
to a nonidentity fibre element up to commensurability, and the
other to a translation in the GBS tree of the cyclic end. Its image
at the torus end must have rank two. Check the defining relations.
These conditions ensure injectivity on both sides, since they ensure
it on the lattice and the groups are torsion-free. At the cyclic
end require the image of the entire edge group to equal the axis
stabilizer of its transverse element. Require distinct torus germs
in the quotient at this end to have axes in different orbits.
At the torus end the corresponding fibre lines are rational lines
in a rank-two lattice. Require their orbits to be distinct and
the incident edge images to be the full stabilizers of the lines.
These tests are finite lattice computations, since the conjugation
action factors through a group of order at most two.

For an unbalanced arrow take an infinite cyclic edge group. Require
its generator to have unbalanced modular ratio at the source and
to be commensurable with the target fibre at the other end.
At the source require the image to be the full stabilizer of its
axis and different outgoing germs in the quotient to have axes
in different orbits. No extra test is required at the target.
Indeed if two incoming lifts had the same source class, a common
nonzero power would be in both opposite vertex groups. It would
therefore belong to the intervening cyclic edge group, contradicting
the unbalanced ratio at its source.

These tests are effective by Section~\ref{01:sec:rec-axis}. The resulting
Bass--Serre tree maps equivariantly to $\I(L)$ by its prescribed
labels and torus classes. The tests are sufficient for local
injectivity. In particular the unbalanced and torus germs cannot
coincide, and opposite unbalanced arrows between two classes
are impossible. A locally injective map into a forest embeds.
By minimality this recovers the canonical minimal initial tree.

Conversely all tests hold in the actual initial tree. At a cyclic
vertex the stabilizer commensurates the designated class, and its
GBS tree may be chosen with that class elliptic. In a non-virtually
abelian GBS group a commensurated translating class would give an
invariant axis with cyclic kernel, forcing virtual abelianness.
For $\Z^2$ choose the designated rational direction as fibre.
For the Klein bottle the two invariant lines occur as fibres of
the cyclic HNN presentation and the amalgam of two cyclic groups over
their squares. A torus at a cyclic vertex admits the required
finite-index lattice by choosing a fibre direction and a transverse
element. The equality and orbit tests follow from the actual
stabilizers and from the axis characterizations above.

\subsection{Certificates at positive index}

For $n>0$ put $i=n-1$. Enumerate finite oriented graphs with infinite
cyclic edge groups and nontrivial minimal tree $T$, together with
certificates for their vertex groups of heights at most $i$.
For every edge from $v$ to $w$ impose the following tests.
\begin{enumerate}
\item The source group $V=L_v$ has a nonterminal certificate with
$k(V)=i$. The generator of the edge is hyperbolic on $S(V)$ and
generates its full axis stabilizer in $V$. Distinct outgoing germs
at $v$ in the quotient have axes in distinct $V$-orbits.
\item At $w$ the image is nontrivial and its label belongs to
the distinguished local part at stage $i$.
\end{enumerate}
The axis tests for $S(V)$ are given below. In either type of certificate
minimality is checked by excluding valence-one lifts. Such a lift
occurs at a degree-one quotient vertex with surjective incident image.
This is decidable by the membership tests. A proper invariant subtree
in a tree with finite quotient would have a vertex at maximal positive
distance from it, necessarily a leaf.

At stage $i$ each source label is a singleton local part. Its vertex
in $\Delta_i$ has valence one. Indeed equal outgoing labels would
give equal axes, and the stabilizer and orbit tests exclude this even
among lifts of the same quotient edge. It cannot be an incoming label.
Consequently the component of each distinguished local part projects
to its vertex with just the incoming edges attached, and these
components are distinct for distinct vertices. All other components
are isolated vertices. By Lemma~\ref{01:lem:rec-delta} assigning the
corresponding global parts gives an equivariant embedding of $T$
in $Y_i(L)$. Each edge is the arrow of its label since the edge
group preserves the source part and the label belongs to the target.
Thus $T$ is the minimal tree of an invariant part at $i+1$.

An invariant part at $i$ with elliptic labels would give an invariant
subtree of $T$ consisting of a vertex or a star, impossible by
minimality. An invariant singleton translating label would force $T$
to be a line. Its pointwise kernel is trivial by the segment bound
on $Y_i$, so $L$ would be cyclic, contradicting the source condition.
An earlier invariant part gives an invariant part at $i$ by taking
the containing part. This proves $k(L)=n$.

Conversely the intrinsic tree at index $n$ satisfies these tests.
For its vertex corresponding to $P$ at stage $i$, the partitions
internal to $P$ agree in the vertex group and in $L$, by the
restriction argument of Theorem~\ref{05:thm:successor}. Thus $P$ is the
distinguished local part. At a source the edge label lies outside
$P$, so the height there is exactly $i$ and the edge generator
translates. The stabilizer of that arrow is precisely the
commensurator of the label in the source group, hence the full
axis stabilizer by the segment bound. Distinct outgoing edge orbits
give inequivalent axes. This proves necessity.

\subsection{A power equation for distinct axes in a GBS tree}
\label{01:sec:rec-power}

An initial incidence vertex can have several outgoing arrows.
Merely bounding the overlap of their axes would be insufficient,
since distinct unbalanced axes can share a ray.

\begin{lemma}\label{01:lem:rec-powers}
In a GBS tree suppose $h,k$ translate on distinct axes. For fixed
$u$ one can find all solutions of $h^m=k^n u$ in integers $m,n$.
\end{lemma}
\begin{proof}
Take vertices $o\in A_h$, $p\in A_k$. The distance between $h^mo$
and $k^np$ is $d(uo,p)$ at a solution. Consequently
\[
   \big|\, |m|\ell(h)-|n|\ell(k)\,\big|\le d(o,p)+d(uo,p).
\]
For each choice of signs the possible exponents are a finite union
of progressions $(m_0+ir,n_0+is)$ for $i\ge0$, with $r,s$ nonzero
and $|r|\ell(h)=|s|\ell(k)$. One may first rewrite
$h^{ri}h^{m_0}=k^{si}k^{n_0}u$. Thus with $H=h^r$, $K=k^s$ and
$w=k^{n_0}u h^{-m_0}$ we need to solve $H^i=K^iw$.

If the forward ends differ, the distance $d(H^i o,K^i p)$
eventually increases without bound and is convex in $i$, by the
tree metric on the two constant-speed rays. Search until this
distance is increasing and greater than $d(wo,p)$, checking each
preceding exponent. Dovetail this search with the following test
for a common forward end.

Write $d=K^{-1}H$ and $\lambda=\Delta(K)^{-1}$. On a common
forward ray the two translations advance by the same distance, so
$d$ fixes a vertex $v$ and all $K^jv$, $j\ge0$. We have $d\ne1$
by distinctness of the axes. If $d$ has nonzero exponent $b$ at
$v$, then $K^{-j}dK^j$ has exponent $b\lambda^j$ there, an integer
for every $j$. Thus $\lambda$ is integral. Conversely, look for
$v$ on $A_K$ with $d$ fixing $v,Kv$ and $\lambda$ integral. This
gives $K^{-1}dK=d^\lambda$ and hence
\[
                 K^{-i}H^i=d^{1+\lambda+\cdots+\lambda^{i-1}} .
\]
It also implies a common forward end, since $H^iv=K^iv$.
If $|\lambda|=1$ the axes coincide by the same identity for
negative powers, contrary to hypothesis. For $|\lambda|\ge2$ the
geometric sum has absolute value at least
$(|\lambda|^i-1)/|\lambda-1|$. Test $w$ for membership in $\gp d$
and check the resulting finite list of exponents. This completes
the procedure.
\end{proof}

\subsection{Axis tests in a certified incidence tree}

Suppose $S$ is a certified minimal incidence tree. Let $a$ be the
bound on segment length forcing trivial pointwise stabilizer,
and $h,k$ two translations. Put $l$ equal to the least common
multiple of their lengths. To test whether their axes are in the
same orbit, normalize the image of a vertex of the first axis
to a vertex in a period of the second, and choose the orientation.
It suffices to transport the corresponding segments of length $a+l$.
Indeed appropriate powers of $ghg^{-1}$ and $k$ then agree on a segment
of length $a$, hence are equal. Each prescribed match is unique.
For $h=k$ the resulting matches and $h$ generate the stabilizer.
One can test whether $h$ itself generates it by cyclic membership.

We give the decision procedure for segment matching. At a pair of
consecutive edges the equation on the common vertex group is a
coset equation. In vertex coordinates, if the two original germs
have representatives $p_1,p_2$ and the target germs have
representatives $q_1,q_2$, a matching element has to lie in
\[
       q_1 E_1 p_1^{-1}\cap q_2 E_2 p_2^{-1}
\]
where $E_1,E_2$ are the indicated edge images. Incompatible
quotient types are rejected first.

Suppose $S$ has positive index. Some interior vertex of the segment
has an outgoing germ, since two adjacent interior vertices cannot
both receive the edge between them. At that vertex the equation
has the form $b^m=Yc^n X$ in its group $U$, where $b$ is hyperbolic
on $S(U)$ and $c$ is either elliptic or hyperbolic there. In the
latter case $A_b$ and $Y A_c$ are distinct by the tests on target
germs. They have no common ray, since suitable powers of translations
would agree on a tail and hence everywhere. For $o\in A_b$ and
$p$ on $A_c$ or fixed by $c$ we have
\[
                  d(b^m o,Yc^n p)=d(o,X^{-1}p).
\]
Thus $m$ belongs to a computable finite interval. Along each ray of
$A_b$ the distance to the other line or point is convex and eventually
increases without bound. Distances to a periodic line are computable
by searching for its nearest vertex, using convexity. Test the
remaining variable by cyclic membership in $U$. Each successful
choice of $m$ determines the matching element at the vertex.
Test that element on the full segments.

If $S$ is the initial tree, use one variable in the abstract edge
group for each edge of the path. More explicitly, choose standard
lifts of the quotient edges. Write the two lifted paths edge by edge
as $p_j e_j,q_j e_j$. All possible transporters for this pair of
edges are $q_j u_j p_j^{-1}$, with $u_j$ in the stabilizer of the
standard lift $e_j$. Consecutive such expressions must be equal,
which, on transporting the common vertex to a chosen representative,
is exactly the preceding coset equation in its vertex coordinates.
An abstract edge variable is used at both endpoints with its two
specified inclusions. For a torus or Klein bottle edge choose
coordinates $h^m f^n r$ using its indicated finite-index lattice
and a finite list of coset representatives $r$. At a torus vertex
all equations are linear over the integers after finite coset choices.

At a cyclic-class vertex use its GBS tree. An incoming arrow contributes
an elliptic power, an outgoing arrow a transverse power, and an
incident torus a transverse and an elliptic power. If there are
two transverse axes in the target germs they are distinct by the
orbit and stabilizer tests, or by their different absolute modular
types. In the case of two outgoing arrows their equation is
$b^m=Yc^n X$, to which Lemma~\ref{01:lem:rec-powers} applies with
$h=b$, $k=YcY^{-1}$ and $u=YX$.
If one of two transverse elements is balanced the two lines have
no common ray. Indeed the common-ray calculation of that lemma
would give equal absolute modular ratios for equal-length powers,
since $K^{-1}H$ is elliptic, and then $|\lambda|=1$ would force
the axes to coincide. Use points on the lines, fixed by the
elliptic lattice powers, or a fixed point for a lone elliptic power.
Absorbing the finite representatives into constants, the distance
calculation above bounds both transverse exponents when there are two,
and the one transverse exponent when there is only one.
The remaining variables are elliptic powers with constants, and the
linear pinch test of Section~\ref{01:sec:rec-axis} applies. These finite
disjunctions may be conjoined over all vertices, keeping the same
variables at both ends of each edge. Solvability and a solution are
effective by integer linear arithmetic.

\begin{proof}[Proof of Theorem~\ref{01:thm:rec-inc}]
Enumerate the GBS terminal certificates and all finite certificates
above, in parallel with verifications of isomorphisms of their root
presentations with the input presentation. For the latter enumerate
maps in both directions together with proofs of the relators and
the two inverse identities on generators. The tests proceed from the
bottom upwards. All searches are dovetailed, so no test on a
candidate outside the promised class can obstruct termination.
The forest assertions are invoked for a certificate whose root is
identified with the promised input. All edge injections have been
verified by the lower-level tests, so all vertex groups embed in the
ambient group. The necessity arguments and strict decrease of the
positive index ensure that a successful finite certificate exists.
The GBS terminal certificates need no canonical choice of a GBS graph.
Their input and output markings are retained.
\end{proof}

\section{Comparison of marked hierarchies}\label{01:sec:recursive}

A mixed marking is a finite list of tuples of elements. An isomorphism
must carry each tuple to a conjugate of the corresponding tuple, with
one conjugator per tuple. We allow the empty list. We use the
\emph{uncollapsed} trees of Sections~\ref{05:sec:forest}--\ref{05:sec:all}. At positive least
index we use the minimal tree in the last partition graph. At index
zero, outside the generalized Baumslag--Solitar (GBS) case, we use the
minimal initial incidence tree, retaining the torus vertices, the
Klein bottle stabilizers and all directed edges. Each vertex group is
treated in its own right. The leaves are GBS groups by construction,
and the local incidence information on both sides of an edge is retained.

\subsection{Normal forms and local equations}\label{01:sec:nodeeq}
Work in the fundamental groupoid. A germ $h$ of a quotient edge has
vertex $v(h)$ and inclusion $i_h$ of the edge group. The opposite
germ is $\bar h$. For the edge letter $e$ from $h$ to $\bar h$ we
use $i_h(a)e=e i_{\bar h}(a)$. After choosing a matching of the
finite graphs, suppress the matching in the indices and use primes
for the target. Write $\beta_v$ for the vertex isomorphisms and
$\kappa_e$ for the edge isomorphisms. The map of groupoids is given by
\begin{equation}\label{01:eq:node-edge}
 e\longmapsto \delta_h e' \delta_{\bar h}^{-1},
 \qquad \beta_{v(h)}i_h(a)=
 \delta_h i'_h(\kappa_e(a))\delta_h^{-1}.
\end{equation}
This is the usual description obtained by comparing lifts of vertices
and edges of the two quotient graphs. Conversely these data give an
isomorphism by normal forms. We match incidence types and
distinguished cyclic classes, as rational lines in the relevant
lattices.

We explain below how to select based representatives of each tuple
in the two trees. For now assume they have been chosen. Compare
reduced paths for the entries, rejecting different edge sequences.
For each occurrence $j$ of an edge $e$ in one such path take a
variable $a_j$ in the target edge group. Both ends of that occurrence
use the \emph{same} $a_j$. Put
\[
 c_{h,j}=\delta_h i'_h(a_j).
\]
At a vertex passage let $p,q$ be the two occurrence ends, or the
root at the beginning or end of the path. Each tuple has one root
with a free variable $c_r$ in the corresponding vertex group. For
the vertex letters $u,u'$ the equation is
\begin{equation}\label{01:eq:node-turn}
                    \beta_v(u)=c_p u' c_q^{-1}.
\end{equation}
For a path of length zero both nodes are the same root. The equations
are necessary and sufficient by the reduced path equality criterion.
In particular the freedom of conjugating an entire tuple has not
been replaced by freedom of conjugating its entries separately.

We repeatedly use the following elementary observation.
For finitely many equations of the form \eqref{01:eq:node-turn}
with independent node variables, put the equations on a finite
directed graph of nodes. Along a spanning tree of each component
express all variables in terms of the root variable of the component.
A path from that root to $p$ with products $U_p,U'_p$ gives
$c_p=\beta_v(U_p)^{-1}c_0U'_p$. Thus the tuple at the root consists
of the elements $U_p u U_q^{-1}$ for the remaining edges, including
loops, and their primed counterparts. This gives exactly a mixed
marking. Conversely one recovers all node variables from the conjugators.

\subsection{Choosing the bases of the tuples}\label{01:sec:roots}
The uncollapsed trees have trivial pointwise stabilizers of
segments of length five by Lemma~\ref{05:lem:active} and Theorem~\ref{05:thm:successor}. In particular distinct axes
of translations cannot have a common ray. Otherwise suitable powers
agree on a tail and hence everywhere as group elements. An axis
stabilizer embeds in the isometry group of a simplicial line, so in
our torsion-free groups it is cyclic.

Discard tuples consisting of identities after checking the target.
Test the entries and their pairwise products for translation.
If a translation $g$ occurs, take the first such word in a fixed
order, include it in the tuple, and take its oriented axis $A$.
If an entry $b$ moves this axis, take the first such entry and
base the tuple at the initial endpoint of the projection of $bA$
onto $A$. If every entry preserves $A$, the tuple lies in a cyclic
group. Choose any vertex of $A$ and try target vertices on one
period of the corresponding axis. Translating the target vertex by
a power of the distinguished word does not change the tuple.
These tests are effective. To check equality of axes one may test
commutation with $g$. For two distinct axes, minimizing distance to
one along the other gives a finite interval. The distance to the
axis of a translation $w$ at $p$ is
$(d(p,wp)-\ell(w))/2$. One searches in both directions until the
convex sequence has increased on both sides of a minimum.

If there is no translation the tuple fixes a vertex, by the
fixed point lemma for trees. Use the first nonidentity entry $g$.
At an initial tree the cyclic vertex $[g]$ belongs to the full
component, and at a positive level the corresponding vertex is the
part containing $[g]$. Call this vertex the owner. It is canonical
and is fixed by $g$. Project it to the minimal tree and then to
the common fixed subtree of the tuple. The second projection is
computed on the segment to any common fixed vertex, which can be
found by enumeration. We describe the first projection explicitly.

At a positive level start at any fixed vertex $P$ in the minimal
tree. Unless it is the owner, the full tree has one arrow from
$P$ to the owner labelled $[g]$. Therefore move across an outgoing
edge fixed by $g$ if there is one, and otherwise stay at $P$.
Every outgoing edge generator translates on the lower canonical
tree of its source. Indeed, if $P$ is a part of stage $i$, it is an
invariant part in its own stabilizer, with the same internal
partitions by Theorem~\ref{05:thm:successor}. An earlier invariant part
would contain all classes of that stabilizer at the very next
stage, precluding an outgoing arrow. Thus, when there is an
outgoing edge the least index of that stabilizer is $i$, with
invariant part $P$, and a label outside $P$ translates on that
tree. This also excludes a terminal GBS source, since in a
noncyclic GBS group every element commensurates a cyclic fibre
and all classes are in its initial part. At a source with outgoing
edges the incoming edge generators are elliptic on the same lower
tree since their labels belong to $P$.
Consequently, if $g$ translates in the source tree, compare its
axis with the outgoing axes there by the transporter algorithm of
Theorem~\ref{01:thm:rec-inc}. The outgoing subgroups are the full
axis stabilizers. Thus an axis match gives precisely a fixed outgoing
edge, and a transporter locates it.

At an initial tree the projection is equally explicit. At a torus
vertex containing $g$, take the rational line of a nonzero power
of $g$ in the translation lattice. Move to the corresponding cyclic
vertex if that incidence is present, and stay otherwise. This
is a finite test since all indices on the torus side are at most
two. At a fixed cyclic vertex $v$ stay if $[g]=v$. Otherwise the
path in the full incidence tree to $[g]$ is either an outgoing
unbalanced arrow or a two-edge path through the torus of the
fibre and a power of $g$. These are the only possibilities by
the modular ratio criterion of Lemma~\ref{05:lem:active}. Find the
first edge in the minimal tree when present, else stay at $v$,
and at a torus continue as above. This requires only conjugacy
into each specified outgoing or torus subgroup, with a witness
obtained by enumeration. Incoming arrows play no role in this test.

Indeed $[g]\ne v$ means $g$ translates in the GBS tree with
the specified fibre at $v$. The edge images in question are the
full axis stabilizers, so one again uses the axis transporter of
Section~\ref{01:sec:rec-axis}. A fixed incidence is equivalent to
an axis match, since a translating element preserving a line
translates on it.

Transport every chosen vertex to a standard lift of its quotient
vertex and write all entries as based loop paths there. The choices
commute with isomorphisms and conjugacy, up to the stated finite
choices and changing the transport by the vertex group. Hence the
free root conjugators used in \eqref{01:eq:node-turn} are exactly what
is needed. At a hyperbolic tuple root there are two distinct germs,
supplied by the initial letter and the reverse of the final letter
of the distinguished loop, with the appropriate vertex letters.

For each occurrence end even at a root we may now use a reduced
turn through that germ. In fact, for two equations
$\beta_v(u_j)=c_r u'_j c_j^{-1}$, inverting a final equation if
needed, we have
\[
              \beta_v(u_1^{-1}u_2)
                  =c_1 (u'_1)^{-1}u'_2 c_2^{-1}.
\]
Use either of the two distinguished germs different from the given
one. Check distinctness in the target as well. This supplies a
turn even for a marked path of length one.

\subsection{A finite calculation at each positive level}

\begin{lemma}\label{01:lem:positive-shifts}
At a positive level all $a_j$ on the same edge are determined
up to a common additive constant. Necessary differences, or failure,
can be computed effectively.
\end{lemma}
\begin{proof}
Choose signs for the cyclic edge maps and generators on the source
of each arrow compatibly with these choices. Write $b=i_h(1)$
and $b'=i'_h(1)$ in these coordinates. Orient their translation
axes on the two lower canonical trees by $b,b'$. The translation
lengths must agree. For an occurrence $j$ consider a reduced turn
at the outgoing end $h$, inverting the turn if necessary so it
starts with $h$. Its other lifted germ has stabilizer generated
by $u i_k(1)u^{-1}$, where $u$ is the turn label.
On the lower tree take the axis of this element if it translates,
and its fixed subtree otherwise. Project that set to the $b$-axis
and let $p_j$ be the midpoint of the projection.
The projection is bounded. For an elliptic element this follows
from the fixed subtree bound. For a translation the other germ
must be outgoing. Two different outgoing germs have different
labels, by the definition of the partition graph. Equal axes or
a shared ray would force commensurability, a contradiction.
These midpoints are effective by minimizing displacement along
the axis as above, since elliptic displacement is twice distance
to the fixed subtree.

Write $F$ for the isometry of the lower trees induced by any
admissible $\beta_v$. Equations \eqref{01:eq:node-edge} and
\eqref{01:eq:node-turn} give
\[
       F(p_j)=\delta_h (b')^{a_j}p'_j .
\]
Indeed the action of the shift at the other germ preserves
its edge group. The map $\delta_h^{-1}F$ also preserves the
specified orientations. With $d_A$ denoting signed distance on
an oriented line, this gives for any two occurrences on this edge
\[
 a_j-a_i=
 \frac{d_A(p_i,p_j)-d_{A'}(p'_i,p'_j)}{\ell(b')}.
\]
Reject nonintegral answers. A common additive shift is absorbed
by right multiplication of both $\delta_h,\delta_{\bar h}$ by
the two images of a common edge element, without changing
\eqref{01:eq:node-edge} or the image of the edge letter. Thus normalize
one shift to zero on each used edge.
\end{proof}

Substitute the calculated shifts into \eqref{01:eq:node-turn},
absorbing their images into the target letters. Now only one
variable per incidence and one per tuple root remain. The edge
conditions \eqref{01:eq:node-edge} are loops at incidence nodes.
The spanning tree calculation of Section~\ref{01:sec:nodeeq}
therefore reduces this entire level to mixed marked isomorphism
at its children.

\subsection{The finite edge choices at the initial tree}
At an unbalanced arrow try both signs. At a torus vertex $B$ use
its translation lattice $L_B$, equal to $B$ for $\Z^2$ and to
$\gp{a,b^2}$ for $\gp{a,b\mid bab^{-1}=a^{-1}}$.
The latter is characteristic, for instance by the finite conjugacy
class criterion. Each lifted incidence is a rational line of this
lattice, the fibre at its cyclic end. There are at least two
different lines by minimality. In the abelian case an isomorphism
of $B$ is determined by its values on two independent primitive
vectors. Each image is the specified primitive vector up to sign,
and integrality and determinant are checked. In the Klein bottle
case the substitutions
$a\mapsto a^{\pm1}$, $b\mapsto a^j b^{\pm1}$
give all isomorphisms in Klein bottle coordinates, and $j$ may be
reduced modulo two up to inner automorphisms. The omitted inner
automorphisms of $B$ can be absorbed in all node variables there.
At either kind of vertex, conjugation on the lattice has finite
image. If a torus edge group is abelian its image on this side
is the full translation lattice, so \eqref{01:eq:node-edge} leaves
only finitely many choices of $\kappa_e$. If the edge group is
Klein bottle it maps onto $B$, and we may choose $\kappa_e$ up
to inner automorphisms of the target edge group. Indeed changing
$\kappa_e$ by an inner conjugation can be offset in both incidence
variables, multiplying the occurrence variables correspondingly.
Discard choices incompatible with the fibre lines.

\subsection{Unbalanced arrows without a rigidity assumption}

\begin{lemma}\label{01:lem:unbal-shifts}
At every initial unbalanced arrow the shifts of the occurrences
in \eqref{01:eq:node-turn} admit an effective finite list after
normalizing one shift to zero. This holds for arbitrary GBS groups
at the source, including ascending groups.
\end{lemma}
\begin{proof}
Let $V$ be the group at the source, $b$ the incident edge generator,
and $\Delta$ the signed modular homomorphism of the fibre. Thus
$|\Delta(b)|\ne1$. Choose a nonidentity fibre element $f$.
For every nonidentity elliptic element $x$ of a GBS tree of $V$
with the designated fibre, put
\[
 H(x)=|n/m|\quad\text{when}\quad x^m=f^n,\quad mn\ne0.
\]
This is well defined by commensurability, and computable by searching
for exponents. We have $H(x^d)=|d|H(x)$ for $d\ne0$ and
$H(yxy^{-1})=|\Delta(y)|H(x)$. Any fibre-preserving isomorphism
multiplies all heights by the same positive constant, namely the
height of the image of $f$ for the target reference. It preserves
the signed modular homomorphism.

At a turn starting with the outgoing germ, denote by $k$ the
element $u i_l(w)u^{-1}$ for the other germ $l$. Use an edge
generator $w$ for any arrow, and a transverse element of the
translation lattice at a torus incidence. The latter has absolute
modular ratio one, since it centralizes a fibre element. In the
torus case first choose the coset of the occurrence shift modulo
the translation lattice, absorbing the representative on the
right into the target letter as in Section~\ref{01:sec:lattice-nodes}.
Thus the remaining shift at the other germ commutes with the
marked element. Use $w'=\kappa(w)$ at that germ. The two equations
\eqref{01:eq:node-edge} and \eqref{01:eq:node-turn} say that $\beta_v$
carries the pair $(b,k)$ to $(b',k')$ conjugated simultaneously by
$\delta_h(b')^{a_j}$, with compatible choices of cyclic generators.

We associate to the pair a positive quantity $S(b,k)$ which scales
like $H$ and has computable positive lower and upper bounds. If
$k$ is elliptic use $H(k)$. Otherwise the axes of $b,k$ in the
chosen GBS tree are different, by the axis stabilizer tests at
distinct lifted germs and the distinction of the absolute modular
ratios. Choose positive $r,s$ with $r\ell(b)=s\ell(k)$, and test
whether $b^rk^{\pm s}$ is elliptic for either sign. Such an element
is nontrivial by the difference of the axes. If so use its height,
and use the \emph{same word} on the target, requiring its value to
be nonidentity and elliptic there.

If neither word is elliptic the axes have no common ray, since on a
common ray suitable signed powers of equal length would agree
on a tail. In this case use the following definition in both
groups. Write $\Delta(\xi)=p_\xi/q_\xi$ in lowest terms with
$q_\xi>0$. Set
\[
 S(b,k)=\inf\{H(x)\mid x\ne1\ \text{elliptic},\
      \xi x^{q_\xi}\xi^{-1}=x^{p_\xi}\ \text{for }\xi=b,k\}.
\]
The set is nonempty by taking a suitable power of $f$, giving an
effective upper bound. To obtain a lower bound take a vertex $w_0$
fixed by a candidate $x$, and let $D$ be a common positive multiple
of $|p_b|,|p_k|$. The element $x^D$ fixes the segments
$[w_0,bw_0]$ and $[w_0,kw_0]$. Hence it fixes the path between the
projections of $w_0$ onto the two axes. This path meets the bridge
of the axes if they are disjoint, or the bounded overlap otherwise.
These finite segments are computable by minimizing distances on the
axes. At each of their vertices the stabilizer is infinite cyclic.
The minimum of the heights of the respective generators divided
by $D$ is a positive lower bound. On the target, to ensure this
same calculation applies, also test the two equal-length words
computed with target lengths. If either is elliptic, its counterpart
must be elliptic on the source, in which case use that word on both
sides instead. Otherwise both pairs satisfy the finite segment
condition. This argument never assumes preservation of GBS
translation lengths.

For each occurrence choose a turn as in Section~\ref{01:sec:roots}.
Every surviving pair of quantities satisfies
\[
       C S_j=|\Delta'(\delta_h)|\,|\Delta'(b')|^{a_j} S'_j
\]
for one common multiplier $C$ at the vertex. Taking the ratio for
two occurrences at the same germ bounds
$|\Delta'(b')|^{a_j-a_i}$ above and away from zero by computable
rationals. Since the base differs from one this gives an effective
finite list of differences. Normalize as in
Lemma~\ref{01:lem:positive-shifts}. All candidates are checked by the
full node equations, so the use of bounds introduces no erroneous
positive answers.
\end{proof}

\subsection{The remaining lattice variables}\label{01:sec:lattice-nodes}
The finite choices are made in the following order.
For each torus incidence edge $e$ let $L_e$
denote the translation lattice of its target group. After choosing
one of finitely many coset representatives $s_j$, write
$a_j=\lambda_j s_j$, $\lambda_j\in L_e$. Absorb $i'_h(s_j)$ into
the corresponding target letter at each end. With these choices
made, use Lemma~\ref{01:lem:unbal-shifts} and absorb the resulting
cyclic shifts into the target letters. This leaves the nodes
\begin{equation}\label{01:eq:lattice-difference}
             d_{h,j}=\delta_h i'_h(\lambda_j).
\end{equation}
The same $\lambda_j$ occurs on both sides. There is a base node
$\delta_h$ at the incidence with the full generator markings in
\eqref{01:eq:node-edge}. At every extra node $d_{h,j}$ we may add
the generator markings of the preimage of $L_e$ under $\kappa_e$,
since $L_e$ is abelian.

The required output at a vertex is the joint set of attainable
$\lambda_j$ for its incident occurrences, in the chosen integer
coordinates, subject to all its node equations. It suffices to
give this set by a formula of Presburger arithmetic, equivalently
an effective semilinear set. The final simultaneous test is
conjunction with common variables and existential quantification.
At a torus vertex the equations are integral linear equations
after choosing cosets of the translation lattice, since the map
on fixed input words is known and all conjugation actions on the
lattice factor through the finite quotient. This also handles a
virtually abelian cyclic vertex. In rank two with group $\Z^2$
only one rational line may then be prescribed. In bases starting
with primitive vectors of this line the two diagonal signs are
finite choices and the remaining shear is an arbitrary integer.
It enters linearly because the vertex map is evaluated only on
fixed words. For an infinite cyclic vertex try both signs.
For $\BS(1,n)$ with $|n|>1$ there are no remaining lattice
variables. The calculation of Section~\ref{solv} applies.

\subsection{The joint difference set at a terminal vertex}

\begin{proposition}\label{01:prop:joint}
At a non-virtually-abelian GBS vertex fix a matching and all the
finite edge choices and substitutions above. Omit the equations
\eqref{01:eq:lattice-difference} but retain the extra markings. If this
mixed comparison is possible, the vectors of differences attainable
before matching them to the other ends of the edges form a single
coset of a subgroup of $\prod_{h,j} L_e$. This subgroup is the
image of the group of solutions for the marked target with itself,
including the conjugators. Thus a decision procedure for the mixed
comparison together with a basis algorithm for this image suffices.
\end{proposition}
\begin{proof}
Write $p$ for a base node and $q$ for its extra node. The element
$c_p^{-1}c_q$ centralizes $i'_h(L_e)$ by the two sets of lattice
markings. In the cyclic-class vertex group the centralizer of this
lattice is exactly the lattice. Indeed it lies in the full axis
stabilizer by the transverse element. This is the incident edge
image by the certificate. In the Klein bottle case the elements
outside the translation lattice invert a nontrivial lattice element.
So $c_p^{-1}c_q$ gives a uniquely computable lattice vector, by
enumeration. Use one coordinate for every such pair of nodes.

A solution $(\psi,(e_p))$ for the target with itself acts by
$(\beta,(c_p))\mapsto(\psi\beta,(\psi(c_p)e_p))$.
The solutions for the target form a group under this composition,
and the action on all solutions of the comparison is transitive
by taking inverses. A difference $z=c_p^{-1}c_q$ is replaced by
\[
 e_p^{-1}\psi(z)e_q=z(e_p^{-1}e_q),
\]
because the marked lattice is fixed pointwise after correction by
$e_p$. This proves the assertion by addition of the vectors.
One initial solution is found by enumeration after a positive
mixed comparison. A basis of the image then gives ordinary integral
linear equations for all the differences simultaneously.
\end{proof}
\section{Solvable groups and the unimodular model}\label{solv}
\subsection*{Recognizing the elementary cases}
Collapse an edge whose endpoints are in different orbits when one
inclusion is onto, recording the change of generators. Repeat until
reduced. This preserves the elliptic subgroups. This rule never
removes a loop, even if it has a unit label. A single vertex without edges
gives $\Z$. Otherwise the tree is minimal. Indeed, a vertex omitted
by a nonempty invariant subtree has a unique first edge towards it.
The vertex stabilizer fixes that edge, whose endpoints are in
different orbits by distance to the subtree.

If the tree is a line, the valence calculation leaves one loop with
absolute labels $(1,1)$ or a segment with labels $(2,2)$. The loop
gives $\Z^2$ or the Klein bottle group according to the sign. For
the segment write $u^2=v^2$, reversing a generator if needed.
Putting $a=uv^{-1}$ and $s=v$ gives $sas^{-1}=a^{-1}$.
If the tree has an invariant end, the first edge towards it at each
vertex has full stabilizer there. Reducedness forces each such edge
to be a loop downstairs. Every edge points towards the end from
one of its endpoints, and the forward direction is unique, so
there is just one loop with a unit label. This gives $\BS(1,n)$.
All other reduced graphs give non-solvable groups. Indeed a
finitely generated action without a fixed point contains a
translation. If its conjugate axes always share an end pairwise,
their pairs of ends have a common end or form the three pairs of a
triple. An invariant triple would fix its branch point, and an
invariant pair gives a line. Otherwise two axes have disjoint pairs
of ends and large powers generate a free group by ping-pong.

Use the elementary equations of Section~\ref{01:sec:lattice-nodes}
when a fibre line is prescribed. In a standalone $\Z^2$ comparison
with no prescribed line, take the root tuples by the spanning
forest calculation. The two matrices whose columns are the tuple
entries must agree up to left multiplication by $\mathrm{GL}_2(\Z)$.
This is equality of row Hermite normal forms, including matrices
of deficient rank. In the standalone Klein bottle case use
$a\mapsto a^{\pm1}$ and $s\mapsto a^j s^{\pm1}$, since $\gp a$ is
the preimage of the torsion subgroup in the abelianization and the
quotient is infinite cyclic. For fixed parities multiplication
$(u,k)(v,l)=(u+(-1)^k v,k+l)$ gives only linear equations on the
remaining coordinates.

\subsection*{The ascending case}
Let $B_n=\BS(1,n)$ with $|n|>1$.
Write $R=\Z[1/n]$. The standard ascending HNN normal
form gives
\[
 B_n=R\rtimes\Z,\qquad (a,k)(b,l)=(a+n^k b,k+l).
\]
The kernel $R$ of height is characteristic, being the kernel of the
map to the torsion-free abelianization. Conjugation by a height-one
element multiplies it by $n$. Thus the parameter is determined up to
inversion in $\Q^\times$, which gives no two distinct integer parameters
here. Indeed isomorphisms of the additive groups of these subrings
are rational scalings. For $|n|>1$ no nonzero element of $R$ commutes
with an element of nonzero height, excluding $\Z^2$.

Put $s_k=(n^k-1)/(n-1)$. Every automorphism, and conversely every choice
of the indicated parameters, has the form
\[
 (a,k)\longmapsto (u a+s_k v,\epsilon k),\qquad
 u\in R^\times,\quad v\in R,\quad \epsilon=\pm1,\quad n^\epsilon=n .
\]
Indeed the two parameters specify the restriction to $R$ and the first
coordinate of the stable letter. Inner automorphisms have exactly
$\epsilon=1$, $u\in\ang n$ and $v\in(1-n)R$.

\subsubsection*{The mixed Whitehead problem}
Try the possible $\epsilon$ and $v$ modulo $(n-1)R$. Check heights.
Writing $a_{ij},b_{ij}$ for the first coordinates and $k_{ij}$ for
source heights, conjugating the image of tuple $i$ gives exactly
\begin{equation}\label{01:scalar}
 b_{ij}=\alpha_i a_{ij}+s_{k_{ij}}\beta_i,\qquad
 \alpha_i\in u\ang n,\qquad \beta_i\equiv v\pmod{(n-1)R}.
\end{equation}
In fact conjugation by $(e_i,h_i)$ gives $\alpha_i=n^{h_i}u$ and
$\beta_i=n^{h_i}v+(1-n)e_i$. The displayed conditions suffice since
$n^{h_i}\equiv1$ modulo $(n-1)R$.

Solve each block over $\Q$. Inconsistent blocks fail. If $\alpha_i$ is
forced, test that it is a unit and, if $\beta_i$ is determined,
check $\beta_i-v\in(n-1)R$. All forced multipliers must agree modulo $\ang n$,
decidable by rational power tests. In this case choose one of them as $u$.
When $\alpha_i$ is free, either no equation remains or a single row
with $s_k\ne0$ determines $\beta_i$. The remaining condition is
\[
                  b-\alpha_i a-s_kv\in(n^k-1)R .
\]
Take a common nonzero ideal contained in all these moduli, for instance
their product. In the finite quotient enumerate the powers of $n$ for
each free tuple independently. If $u$ is still free, enumerate the image of
$R^\times$, generated by $-1$ and the prime divisors of $|n|$.
Every choice so obtained lifts to actual units and powers. This decides
\eqref{01:scalar}, including when there are no congruences.

\smallskip
\noindent\emph{Constructing the unimodular model.}
Let $V$ be a non-virtually-abelian unimodular GBS group.
Use a reduced GBS graph. On a maximal tree assign nonzero integral
weights to vertex generators so that their incident powers agree.
One obtains these weights first over $\Q$ and then clears denominators.
Each remaining edge identifies weights up to sign by unimodularity.
Send the vertex generators to translations of those weights and
the stable letters to multiplication by the corresponding signs on
the line. Write $\tau$ for the translation coordinate and $\omega$
for the sign. The coordinate $\tau$ is crossed for $\omega$ and
injective on each vertex stabilizer.

Let $m$ be the least common positive multiple of the absolute
weights of all edge images and vertices. Elements of weight $m$
in the vertex groups agree across tree edges and are identified
up to inversion across the remaining edges. The resulting
infinite cyclic group $N$ is exactly the kernel on the GBS tree.
Indeed an element of the kernel belongs to each vertex and edge
stabilizer and thus has weight divisible by $m$. The quotient
$W=V/N$ is given by a finite graph of finite cyclic groups.
It is non-elementary virtually free, since a virtually cyclic
quotient would make $V$ virtually abelian. The subgroup $N$ is
characteristic. A normal infinite cyclic subgroup has finite image
in $W$, hence fixes a vertex of the GBS tree and by normality fixes
the entire minimal tree.
The same reasoning shows uniqueness of the commensurated cyclic
class, since a translating element in such a class would give an
invariant line. Put $\rho(\bar v)=\tau(v)\bmod m$.
The map $v\mapsto(\bar v,\tau(v))$ gives the model below, with
surjectivity onto it by multiplication by powers of a generator
of $N$. Rescale both integral heights to give the same value on
the respective chosen kernel generators, using a common multiple.
The rescaled residue maps are computable from the generators.

\subsection{The unimodular calculation}\label{01:sec:unimodular-nodes}

\begin{lemma}\label{01:lem:unimodular-nodes}
Let $V$ be a cyclic-class vertex group which is torsion-free and
virtually $F_r\times\Z$, $r\ge2$. Its joint solution set in
Section~\ref{01:sec:lattice-nodes} is effectively semilinear.
\end{lemma}
\begin{proof}
By the preceding construction write the two groups with a common modulus
$m$ as
\[
 V=\{(x,t)\in W\times\Z\mid t\equiv\rho(x)\pmod m\},\qquad
 (x,t)(y,s)=(xy,t+\omega(x)s)
\]
and similarly with primes. Here $W$ is non-elementary virtually
free, $\omega$ is a sign character, and $\rho$ is a crossed
homomorphism for that character. The fibre is the class of the
vertical kernel. Indeed a commensurated cyclic subgroup has finite
image in $W$ since an infinite image would give an invariant axis.
All isomorphisms have the form
\[
 (x,t)\longmapsto(\phi(x),\epsilon t+\mu(x)),\quad
 \epsilon=\pm1,\quad \omega'\phi=\omega,\qquad
 \mu\equiv \rho'\phi-\epsilon\rho\pmod m ,
\]
where $\phi:W\to W'$ is an isomorphism and $\mu:W\to\Z$ is crossed
for $\omega$. Conversely these conditions suffice. We must retain
the joint freedom in the node variables as well as in $\phi$.

Project the node equations, temporarily omitting only
\eqref{01:eq:lattice-difference}, and write $w_p$ for the projected
node variables, with $w_h$ for the base node and $w_{h,j}$ for
an extra node. The projected equations are
\begin{equation}\label{01:eq:node-projection}
                   \phi(x)=w_p x' w_q^{-1}
\end{equation}
with fixed $x,x'$. These include the loops specifying the edge
markings at both kinds of node. Let $D_h\le W'$ be the projection
of $i'_h(L_e)$. It is infinite virtually cyclic and abelian. The
lattice contains a transverse element of infinite order modulo the
vertical kernel. The loop equations force
\[
          z_{h,j}=w_h^{-1}w_{h,j}\in C_h=C_{W'}(D_h).
\]
Choose an infinite order element $b_h\in D_h$. Then $\gp{b_h}$
is central of finite index in $C_h$. All cosets, representatives
and normal forms here are effective. For example, a centralizer
element preserves the axis of $b_h$ in a virtually free tree,
and modulo $\gp{b_h}$ it carries one chosen vertex to a vertex
in a bounded period. The finite vertex stabilizers give a finite
list, on which one tests commutation. This also computes cyclic
coordinates in $C_h$.

\smallskip
\noindent\emph{Solutions in the quotient.}
By the spanning tree calculation, \eqref{01:eq:node-projection} is
mixed marked isomorphism of virtually free groups. Apply
\cite[Theorem~8.1]{01:DGh}, dropping trivially marked entries after
checking them. Find an initial solution by enumeration if there is
one. We compute generators for the group of solutions of the
corresponding equations of the target with itself, with the
conjugators included. Indeed the cited theorem gives generators
of the tuple stabilizer in the outer automorphism group. Lift them,
include inner generators and find conjugators by enumeration. For
a fixed automorphism, the remaining freedom in the conjugators is
given, component by component, by the common centralizer of the
tuple at the root. The variables at the other nodes are then
determined by the spanning tree. These centralizers have computable
generating sets. If the tuple generates an infinite group, a
generator or a product of two generators is hyperbolic in a
virtually free tree. First take its centralizer as above. In a
given coset of its central translation subgroup one needs to solve
$f b^k x b^{-k}f^{-1}=x$ for the other entries $x$. If $x$
preserves the axis, the line action either forces one exponent
or leaves a periodic test, since its pointwise kernel is finite.
If $x$ moves the axis, the two axes meet in a bounded segment
or are disjoint, and projection determines the only possible
exponent. Here rays in common force a common power, since vertex
stabilizers are finite. More explicitly, compare the projections
of $xA$ and $f^{-1}xA$ to $A$, with $A$ the axis of $b$ and
$f$ centralizing $b$. In the line-preserving, orientation-preserving
case $b^k x b^{-k}$ has constant action on the line and runs
through finitely many elements. Iterate to repetition.
If the tuple generates a finite subgroup, its common fixed subtree
in a virtually free tree has finite quotient by the common
centralizer. Indeed at a lift of each graph vertex record the
transported tuple in that finite vertex group. Two records agree
exactly up to transport by the common centralizer. Starting at a
fixed vertex, explore the fixed subtree, stopping at repeated
records. The vertex stabilizers in the centralizer and elements
identifying repeated records generate it by path lifting.
All tests are finite, including finding one fixed vertex by
enumeration when the subgroup is elliptic. For the trivial tuple
use the whole group.

Include inverses of all generators. A target solution
$(\psi,(e_p))$ acts on a solution by
\[
       (\phi,(w_p))\longmapsto
             (\psi\phi,(\psi(w_p)e_p)).
\]
This action is transitive by composing with the inverse of an
initial solution. Each difference in the new solution is
\begin{equation}\label{01:eq:difference-action}
 z_{h,j}\longmapsto
        \big(e_h^{-1}\psi(z_{h,j})e_h\big)(e_h^{-1}e_{h,j}).
\end{equation}
The automorphism in parentheses fixes $D_h$ pointwise by the
base markings. The multiplier belongs to $C_h$ by the extra
markings. Write $z_{h,j}=b_h^{l_{h,j}}f_{h,j}$ in fixed coset
representatives. Formula \eqref{01:eq:difference-action} changes the
coset by a finite rule and adds a computable integer to $l_{h,j}$
depending only on the old coset and the chosen generator.

We need finite information about the solution at the same time.
Set $B_m=(\Z/m)\rtimes\{\pm1\}$ with the sign action. For every
homomorphism $\theta:W'\to B_m$ record
\[
                       \theta\phi,\qquad (\theta(w_p))_p .
\]
This finite family updates under every move since $\theta\psi$
is also on the list. In particular it contains the data for
$\theta=(\rho',\omega')$. Together with the cosets $f_{h,j}$ this
is a finite state, and the move adds a fixed vector to the list
of integers at that state. The sets of reachable vectors are
computable translates of subgroups of a free abelian group.
Indeed the moves are reversible. Choose paths from the initial
state to the reachable states. For each oriented transition subtract
the chosen path to its endpoint from the path to its start followed
by the transition, taking vector sums. These differences generate
the weights of all closed walks, by telescoping and reversibility.
Every walk lifts, since the moves are actual target solutions with
no further tests on the unknown coordinates.

\smallskip
\noindent\emph{Reinstating the lattice and lifting.}
At each state impose
\[
             z_{h,j}=\overline{i'_h(\lambda_j)}
\]
in $C_h$. These are linear conditions with congruences. For instance
take powers of the two basis images lying in $\gp{b_h}$ and
enumerate residues of the two exponents modulo these powers.
The remaining exponents contribute additively to $l_{h,j}$.

Choose $\epsilon$ and check $\omega'\phi=\omega$ on generators.
Choose integer variables for the values of $\mu$ on generators,
impose the crossed rule on the relators and impose the displayed
congruence modulo $m$. For the lift of $w_p$ introduce $t_p$
with $t_p\equiv\rho'(w_p)\pmod m$. For a node equation on
$(x,a)$ with target $(x',a')$, the lifted equality
$\beta_v(x,a)c_q=c_p(x',a')$ has second coordinate
\[
        \epsilon a+\mu(x)+\omega(x)t_q
                    =t_p+\omega'(w_p)a'.
\]
The second coordinate of \eqref{01:eq:lattice-difference} is likewise
linear. The restriction of the height to $i'_h(L_e)$ is additive,
since this abelian group contains a nontrivial power of the fibre
and hence acts with positive sign. Thus if $k_h$ is this restriction
in lattice coordinates the equation reads
\[
                 t_{h,j}=t_h+\omega'(w_h)k_h(\lambda_j).
\]
All coefficients and residues used here were retained in the state.
Every solution in the state lifts because the quotient equations
hold and these equalities are precisely the remaining coordinates.
Taking the finite union and projecting away auxiliary integer
variables proves the lemma.
\end{proof}

\section{Jointly filling markings}\label{jointintro}
A generalized Baumslag--Solitar group $G$ is given by a finite graph
of infinite cyclic groups. A \emph{vertical} element fixes a point in
the associated tree. A \emph{full tree} is a minimal cocompact tree
with the same verticals and infinite cyclic vertex and edge groups.
We subdivide to avoid inversions. We require isomorphisms to preserve
verticals in both directions. For non-solvable groups this is automatic.
A nontrivial vertical generates a commensurated cyclic group, whereas
a commensurated translation would give an invariant line and a
virtually abelian group.

The inputs are two groups $G,G'$ and a finite directed graph with a
pair of labels $u_e,u'_e$ on each arrow. We ask for one isomorphism
$\phi:G\iso G'$ and elements $c_i\in G'$ with
\begin{equation}\label{node}
             \phi(u_e)=c_i u'_e c_j^{-1}\qquad(e:i\to j).
\end{equation}
At designated pairs $(i_s,j_s)$ identical ordered bases of a
self-centralizing rank-two abelian group are marked by loops at both
nodes, on each side. Record the coordinates $d_s\in\Z^2$ of
$c_{i_s}^{-1}c_{j_s}$ in the target basis. Write $\cD$ for the
set of attainable joint vectors $d=(d_s)_s$.

Take a spanning forest. With $U_i$ the label of the path from the
root of its component to $i$, using inverses on backward traversals,
we have $c_i=\phi(U_i)^{-1}c_{\mathrm{root}} U'_i$.
The words $U_i u_e U_j^{-1}$ give one tuple per component. We include
the transported lattice loops explicitly. The tuple subgroups
\emph{jointly fill} if no tree obtained from a full tree by collapsing
an invariant forest and retaining at least one edge makes
each of them elliptic, with a separate fixed vertex allowed for each.
Equivalently the minimal system of special factors carrying them is
$\{[G]\}$. Test the entries and all pairwise products, keeping only
words hyperbolic in the original tree. The fixed subtree criterion
for a product of elliptics and the tree Helly property give the
equivalence. Papin's algorithm \cite[Corollary 4.14 and Theorem
4.15]{P} applies with all cyclic edge groups allowed.

\begin{theorem}[Joint filling]\label{main}
For non-solvable $G,G'$ with jointly filling tuples there is an
algorithm computing $\cD$ as an effectively semilinear set. In
particular it decides comparison with any finite list of linear
congruences on $d$. There is no restriction on the modular image,
graph rank, number of tuples, or number of designated pairs.
\end{theorem}

A semilinear set here is a finite union of translates of finitely
generated additive monoids. In fact the nonempty set $\cD$ is a
single coset by the composition argument in Proposition~\ref{01:prop:joint}.
Its subgroup basis is computable by subtracting one attainable
vector and taking the integer span of the translated base points
and periods.

\subsection*{Transporters for the lattice markings}
At the tuple roots write $L_i,L_j$ for the two transported copies
of a designated lattice, using the corresponding bases. Retain
$W=U_iU_j^{-1}$ carrying the second basis to the first. For the
conjugators $C_I,C_J$ of the two root tuples the element
\begin{equation}\label{weight}
     C_I^{-1}\phi(W)C_J(W')^{-1}
        = U'_i(c_i^{-1}c_j)(U'_i)^{-1}\in L'_i
\end{equation}
has coordinates $d_s$ by substitution, including when $I=J$.
In an intermediate model one can choose \emph{any} such transporter
for each pair. Under composition the vectors add, because the
corrected second map takes the intermediate basis to the final
basis pointwise. Changing the intermediate transporter contributes
opposite vectors on adjacent steps. Thus its length need never enter
a bound on states.

\section{Replacing tuples by families of ends}\label{families}
Use $\Delta(g)=j/i$ if $gf^ig^{-1}=f^j$ for a nontrivial vertical $f$
and $ij\ne0$. Fix a rational affine action with multiplier $\Delta$
and translation coordinate $p$, so $p(gh)=p(g)+\Delta(g)p(h)$.
Assign compatible nonzero translations along a maximal tree and
the indicated multipliers on the remaining edges. The coordinate
is faithful on each cyclic vertex group. Its values on all verticals
are fixed up to one common nonzero rational factor by commensurability.

Here are the two kinds of subgroups used in the cost.
\begin{enumerate}
\item For a translation $f$ with $\Delta(f)=1$ put
$B_f=\gp{f,K_f}$, where $K_f$ is the pointwise stabilizer
of its axis. The group $K_f$ is exactly the vertical part of $C_G(f)$.
At $x\in\Ax(f)$ it is the stabilizer of $[x,fx]$, since
an element fixing that segment and its conjugate by $f^{-1}$
agree in $G_x$ by their signed coordinates. Thus $K_f$ is
infinite cyclic and computable. The subtree of $B_f$ is a line.
\item For $t$ with $\Delta(t)^{-1}=m\in\Z$, $|m|>1$, put
\[
 U_t=\{z\text{ vertical}:t^{-1}zt=z^m\},\qquad B_t=\gp{U_t,t}.
\]
The group $U_t$ consists of the verticals fixing a tail in the
positive direction of $t$. Indeed the equation gives fixation of
the successive translates of a fixed vertex, and conversely compare
$z,t^{-1}zt$ in a common cyclic vertex group far out on the ray.
At $x\in\Ax(t)$ let $A$ be the stabilizer of $[x,tx]$.
Then $t^{-1}At=A^{m}$ by the calculation in $G_x$, and
$U_t=\bigcup_{j\ge0}t^jAt^{-j}$. Consequently $p$ is injective
on $U_t$, and $B_t=\gp{A,t}\simeq\bs(1,m)$. The definition
is intrinsic even if $m$ has several prime factors.
\end{enumerate}

For either type a period and its translates cover the minimal
subtree. At a vertex on the oriented ascending axis the stabilizer
in $B_t$ fixes the forward edge. Over one period these stabilizers
are nested with index $|m|$ between the extremes. There is one
orbit of backward directions under the vertex stabilizer, by the
period description and displacement towards the invariant end.
Thus the valence is at most $1+|m|$. For a line both incidence
indices in the subgroup are one.

\begin{lemma}[A nonintegral ratio]\label{nonint}
Let $\Delta(h^{-1})=q/p_0$ with $p_0,|q|>1$ and
$\gcd(p_0,q)=1$. Consider the equation
\begin{equation}\label{root}
                  h^{-1}z^{p_0}h=z^q .
\end{equation}
Let $\mathcal S_h$ consist of the cyclic groups $\gp z$ for which
$z$ is a nonidentity vertical satisfying \eqref{root}.
The maximal members of $\mathcal S_h$, ordered by inclusion, form
finitely many orbits under conjugation by $\gp h$. Representatives
can be computed. For every $\gp z\in\mathcal S_h$ the group
$\gp{z,h}$ acts without a fixed end or an invariant line.
\end{lemma}

\begin{proof}
If $x$ is fixed by $z$, then $z^{p_0}$ fixes $[x,hx]$ and $z^q$
fixes $[x,h^{-1}x]$. Both segments contain the projection of $x$
to the axis. Coprimality puts $z$ itself in its stabilizer.
Inside a specified axis vertex group the solutions are a nontrivial
cyclic subgroup. Search for the first positive power of the vertex
generator satisfying \eqref{root}. Existence follows by
commensurability and the given multiplier.

Take one period of vertices. The fixed interval of any nonidentity
solution on the axis is finite. A fixed positive ray would put
elements of coordinates $(q/p_0)^j p(z)$ in one cyclic vertex
group for all $j\ge0$, impossible by a prime dividing
$p_0$. The reverse ray uses a prime dividing $q$. Walk out to the
ends of that interval. Every member of $\mathcal S_h$ containing
$\gp z$ fixes a vertex of this interval, by projection to the axis.
At each of its vertices the cyclic subgroup of solutions computed
above therefore suffices for the inclusion test. In particular
maximality is intrinsic to $(G,h)$ with its verticals. A fixed end
would be an end of $h$, excluded by the same calculation. On an
invariant line $z$ would have a nonzero power fixing the line
pointwise, again impossible.
\end{proof}

\begin{example}[Maximality among solutions]
In $G=\BS(4,6)=\gp{a,t\mid ta^4t^{-1}=a^6}$ set $h=t^{-1}$.
For $z=a^d$, Britton's lemma gives
\[
       ta^{2d}t^{-1}=a^{3d}
       \quad\Longleftrightarrow\quad 4\mid 2d
       \quad\Longleftrightarrow\quad 2\mid d .
\]
Neither incident index divides $2$, so $a^2$ fixes just the vertex
with stabilizer $\gp a$. Every cyclic overgroup of $\gp{a^2}$
preserves this vertex. Its only possible strict enlargement is
$\gp a$, whose generators fail \eqref{root}. Thus $\gp{a^2}$ is
maximal in $\mathcal S_h$ although $a^2$ has a proper root in $G$.
The $h$-axis has one vertex orbit under $\gp h$, so requiring
ambient maximality would discard every candidate.
\end{example}

\subsection*{The list for each tuple}
A tuple fixing a vertex consists of powers of a common vertical.
Extract its subgroup generator by a B\'ezout word and check the same
powers in the target. Set the independent vertical conjugacy test
aside until Section~\ref{search}. Such a tuple cannot meet a
designated pair. Remove trivial tuples after checking their partners.

For a tuple generating $S$ with a translation use the following cases.
\begin{enumerate}
\item If $S$ preserves a line and all moduli have absolute value one,
choose a translating word $b$ and use the line of $b^2$.
Keep the whole tuple.
\item Suppose $S$ has a common end and contains an element of
absolute modulus different from one. Displacement towards the end
has vertical kernel. The modulus factors through its infinite cyclic
image and is injective there in absolute value. Choose a word $t$
generating the modular image with $|\Delta(t)|<1$. The entries are
$r_i t^{j_i}$ with $r_i$ vertical. If some $r_i\ne1$, the tail
argument of Lemma~\ref{nonint} forces $m=\Delta(t)^{-1}$ to be
integral and the fixed end to be positive. Thus $r_i\in U_t$.
When $m$ is integral, keep $t$ alone, use $B_t$ and reserve the
tests on $r_i$ for Section~\ref{search}. No rank-two lattice occurs
here. For nonintegral $m$ the tuple is cyclic. Adjoin to $t$ a
generator $z$ of a maximal member of $\mathcal S_t$ in
Lemma~\ref{nonint} and try a signed generator
from each target representative. Conjugating the target tuple by
a power of $t'$ fixes $t'$ and accounts for all choices. Continue
with the enlarged tuple in case~3.
\item In the remaining case choose two translations $f,g$ of
multiplier one with distinct axes in $S$. Include in a list
\[
                 f,\ g,\ u f u^{-1},\ u g u^{-1}
                       \quad(u\text{ a tuple entry}).
\]
Use the lines associated to these words and to every translating
product of two of them. Keep the whole tuple.
\end{enumerate}
Require the same vertical status and signed modulus for all
corresponding words, including every auxiliary product used to
choose a period. All choices are effective. Indeed distinct axes of
multiplier-one translations cannot share a ray. Take common powers
with equal step on a long common segment, reversing one if needed.
Their difference fixes a full period of the first translation,
hence its whole axis. Thus a subgroup of absolute modulus one fixing
an end preserves the line of a translating element, by applying
this observation to its square and conjugates. In case~3 require
the corresponding $f',g'$ to translate on distinct axes in the
target, using the same common-power test. A subgroup preserving
a line with a nonunit absolute modulus has trivial pointwise kernel
and embeds in the isometry group of a simplicial line. It is cyclic
by torsion-freeness. The line test compares the axis of $b^2$ with
its translates under the tuple generators by the same overlap bound.
In case~1 also include the lines of the squares of all entries and
all two-entry products which translate. Test the same case and,
on the line, the same orientation characters in the target.
Test case~2 by signed prime valuations, expressing a generator of
the image as a word and checking the conditions on the $r_i$.
Use the same word and exponents in the target.

In case~3 the action is irreducible. Two translations with disjoint
end pairs exist. Indeed a pairwise intersecting family of end pairs
has a common end, a common pair, or is supported on three ends.
In the last case the invariant tripod gives a fixed point.

For translations $u,v$ with disjoint end pairs the projection of
$\Ax(v)$ onto $\Ax(u)$ is bounded. Hence the axes of $u^nvu^{-n}$
and $v$ are disjoint for large $n$, so $u^nvu^{-n}v^{-1}$
translates. Its multiplier is one and a conjugate has a different
axis by irreducibility. Enumeration therefore terminates.
The distinctions above
are invariant under equivariant identification of the end spaces.

\begin{lemma}\label{fill}
The subgroups on the resulting list jointly fill exactly when the
original tuples do.
\end{lemma}
\begin{proof}
A translation becoming elliptic in a collapse fixes a unique vertex,
since edge groups are vertical. In case~3 the products force the
listed translations and their conjugates to fix the same vertex.
Thus every tuple entry fixes it. Conversely $K_f$ centralizes $f$.
In case~1 each conjugate $u b^2u^{-1}$ commutes with $b^2$, since both belong to the abelian subgroup generated by the
pointwise kernel and the square of a lift of a primitive step. The same unique fixed vertex argument applies. In case~2 if
$t$ fixes a vertex $v$, each $z\in U_t$ fixes $[x,tx]$ for $x$
fixed by $z$. This segment contains $v$ by uniqueness. For
\eqref{root} use the two segments and coprimality once more.
\end{proof}

\section{The cost of a cut}\label{cuts}

Throughout the proof of Theorem~\ref{main} we assume that the
tuples jointly fill and the groups are non-solvable. The full trees
are locally finite, without leaves. An invariant line would make
the group virtually abelian. An invariant end would give a
displacement homomorphism to $\Z$ with kernel an increasing union of
cyclic groups, making the group solvable.
Write $\Omega$ for the end space of a full tree. Equivariant maps
between two full trees are obtained by sending each vertex to a point
fixed by its group. Their composites are a bounded distance from the
identity by cocompactness. Thus $\Omega$ and the endpoint pairs of
translations are canonically identified. The same holds for the ends
of each listed subgroup subtree, by closure of translation endpoints.
For each listed $B$ count the sets $g\partial T_B$, indexed by
$gB\in G/B$, retaining multiplicities. The union of these families
is denoted by $\cH$. Conjugating a tuple independently merely
reindexes its family.

A cut partitions $\Omega$ into two nonempty clopen sets. Write $c(P)$
for the number of members of $\cH$ meeting both sides. For an edge
this counts precisely the translates of the subtrees containing it.
For each period occurrence in that edge orbit the contribution is
$[G_e:B_e]$ at the occurrence. Indeed distinct edges of a half-open
period are inequivalent under $B$, by displacement along the line or
towards the fixed end. The stabilizers are computed on the line by
$K_f$, and in the ascending case at an axis vertex $x$ by
$\Fix([x,tx])$ pointwise, using the forward direction for edges.
Every cut is determined outside a finite subtree, so the cost is finite.

\subsection{Choosing compatible cuts}
Write $K$ for the acting group in the next three lemmas. Two cuts
are compatible if one of the four intersections of their sides is
empty. Otherwise they cross.
\begin{lemma}\label{20:cross}
For crossing cuts $P,Q$ one has
\[
        c(P\cap Q)+c(P^c\cap Q^c)\le c(P)+c(Q).
\]
One may interchange either side with its complement. The same
inequality holds for the number of cuts crossing a given cut in
any fixed family with finite crossing counts. If the family
contains $P,Q$, the latter inequality is strict.
\end{lemma}
\begin{proof}
For the first assertion count each $H$ separately. If it meets
both corners, it crosses both partitions. If it contributes to
only one corner, it crosses at least one partition. For the second
assertion a cut crossing a corner must cross one of the original
cuts. Otherwise the two complementary sides of the original cuts
are each monochromatic for it, and they meet, so their union
is monochromatic too. A cut crossing both corners crosses both
originals. The two original cuts contribute to the right side alone.
\end{proof}

Fix a full tree $T$. The edges crossing a cut form a finite
connected subtree when nonempty. Indeed they are confined to a
finite subtree determining the partition, and every intervening
edge has both colours on each side. When none cross, the cut is
an edge cut or partitions the directions at one vertex. To see
this, orient each edge towards its side containing both colours,
unless the edge gives the cut. The orientations have a sink in
a finite determining subtree, giving the assertion. In particular
cuts crossing at most $k$ edges of $T$ have finitely many $K$-orbits
for each $k$, and every fixed cut crosses only finitely many of
them. For the last assertion their determining subtrees have
bounded diameter and must meet a fixed finite determining subtree
(up to one adjacent edge). The setwise stabilizer of a cut preserves
a finite subtree, using the crossed edges, the supporting vertex
or the finite chain giving the same edge cut. It contains a
finite-index subgroup of a vertex stabilizer fixing a sufficiently
large finite ball. In particular it is vertical cyclic.

\begin{lemma}\label{20:choice}
There is a cut of minimum cost whose translates are pairwise
compatible. The following relative version holds as well.
Let $S$ be obtained from $T$ by collapsing an invariant forest,
with at least one edge left. At a vertex $v$ with noncyclic
stabilizer consider the cuts constant on each incident direction
of $S$ and having infinitely many such directions on each side.
They exist, and a minimum among them can be chosen with pairwise
compatible $K$-translates.
\end{lemma}
\begin{proof}
An incident direction means the clopen sector beyond the
corresponding retained edge, viewed in $\End$. The fibre at $v$
is a tree on which $K_v$ acts cocompactly. Every point of the fibre is within a uniform distance of some
attachment point in the $K_v$-orbit of any one incident edge. Consequently the sectors are dense
in the end space in the sense that their union is dense, including
at ends internal to the fibre. A noncyclic $K_v$ contains a
translation of the fibre, since it is finitely generated and has
cyclic point stabilizers. An edge of its axis gives a candidate,
by translating an attachment point in both directions. Cuts so
supported at distinct vertices of $S$ are automatically compatible.

Minimize first the cost, then the number $k$ of crossed $T$-edges,
then the number of crossings with all cuts crossing at most $k$
edges of $T$. All three quantities are invariant. If a minimizing
cut crosses a translate, take two opposite corners. In the relative
case choose two containing infinitely many incident directions
each. This is possible since every row and column of the two by
two array has an infinite entry. The resulting cuts are admissible
in the same minimization. By Lemma~\ref{20:cross} both must have
minimum cost and then both have the same minimum $k$. Strict
inequality for the last count gives a contradiction.
\end{proof}

\section{Inserting compatible translates}\label{20:insert}
A star expansion at $p$ separates disjoint blocks of directions,
equivariantly under $K_p$. Move each block to its own vertex joined
to $p$ by a new edge. Use the setwise stabilizer of the block for
both new stabilizers. Simultaneously expand all translates of $p$.
Nested blocks can be separated in successive expansions. We keep
central vertices of valence two for now. We also use the inverse
operation of collapsing an orbit of edges with endpoints in
different orbits and with one endpoint stabilizer equal to the edge
stabilizer. These operations preserve the full tree conditions
provided no leaves are created. Indeed the new stabilizers have
finite index in cyclic groups by local finiteness, and a cocompact
leafless tree containing an axis is minimal since the distance
to the minimal subtree is bounded.

\begin{lemma}\label{20:surgery}
Let $\beta$ be a cut with pairwise compatible translates $\cB=K\beta$.
It can be made an edge cut by finitely many star expansions and
collapses. Only old edges crossing some member of $\cB$ need be
removed. Each added cut is a member of $\cB$ or is obtained from
an old edge cut by taking successive corners with crossing members
of $\cB$. If $\beta$ has minimum cost among all cuts, the maximum
edge cost need never increase.
\end{lemma}
\begin{proof}
A useful observation about any finite transitive family of mutually
compatible cuts is that its sides can be oriented as disjoint
blocks if the family has more than one member. Give equal mass to
the nonempty atoms of the Boolean algebra generated by the family.
The smaller side of each cut has the same mass. A half-mass side
would force all cuts to coincide by compatibility. Otherwise the
smaller sides are disjoint, since strict containment and covering
the whole space are both impossible.

If no edge crosses $\beta$, it is either already displayed or
supported at a vertex. At that vertex use the observation for the
finite orbit under the vertex group and separate the indicated
blocks. For a single partition one can separate both parts,
retaining the old vertex as a midpoint even if the parts are
interchanged. This finishes the construction in this case.

Otherwise take a leaf $p$ of the finite tree of edges crossing
$\beta$. Write $e$ for the unique crossed edge there, $t$ for
its direction at $p$ and $a=t^c$, identifying directions with
their sets of ends. Then $\beta$ splits $t$ and is constant on
every other individual direction. Indeed the opposite side of
each such direction contains $t$. Let $L=K_p$ and let
$t_1,\ldots,t_k$ be the $L$-orbit of $t$, with corresponding
edges $e_i$ and complements $a_i$. Here $k=[L:K_e]$. The finite
orbit $L\beta$ consists of cuts each splitting just one $t_i$
and partitioning the remaining directions into two nonempty sets.

For each $i$ subdivide $a_i$ by all the cuts of $L\beta$ splitting
$t_i$, calling the nonempty final parts atoms of $a_i$. Each
effective subdivision of a part $C$ is by a crossing cut, since
$C^c$ contains $t_i$. The two new parts are corners. A member of
$\cB$ crossing a new part must have crossed $C$ by
Lemma~\ref{20:cross} and compatibility with the subdividing cut.
It can cross at most one new part, since it cannot split both
sides of the subdividing cut. In particular
\begin{enumerate}
\item for each fixed $\gamma\in\cB$ at most one atom of $a_i$
inherits a crossing with $\gamma$,
\item each atom has strictly fewer crossings with $\cB$ than
$a_i$, since at least the first subdividing cut is lost.
\end{enumerate}
These counts are finite by the bounded determining subtree
observation. Thus no atom, as a partition, can be a translate of
the edge cut of $e$. In particular a singleton block cannot be a
direction of either orientation of that edge orbit.

We realize the atoms before collapsing $K\cdot e$. If $k=1$, separate
each nonsingleton atom at $p$. The central vertex still has
stabilizer $L=K_e$. No opposite incidence of $K\cdot e$ remains at
that central vertex, by the singleton observation. In particular
even if $e$ was a loop in the quotient it is now collapsible.

Suppose $k\ge2$. There are at least two cuts in $L\beta$.
Orient them by disjoint smaller sides as above. A smaller side
splitting $t_i$ contains no other $t_j$, by disjointness from a
smaller side splitting $t_j$. Its part outside $t_i$ is a
nonempty block $B_{i,l}$ of complete directions, where $l$ indexes
these cutters. The blocks are disjoint for all $i,l$. Separate
first the disjoint blocks
\[
                   D_i=t_i\cup\bigcup_l B_{i,l},
\]
then separate the nonsingleton $B_{i,l}$ inside each. The edge
for $D_i$ displays the remaining atom $D_i^c$ of $a_i$, and the
other atoms are the $B_{i,l}$. The vertex for $D_i$ has stabilizer
exactly $K_{e_i}$ because $t_i$ is its unique direction from the
original $L$-orbit and the construction is equivariant. No opposite
incidence of $K\cdot e$ is left there, again by the singleton observation.
Thus the endpoints are in different orbits and we can collapse
$K\cdot e$. Each block construction uses at least two directions where
it inserts a new outer vertex, and every centre has valence at
least two. There is no change to the partitions of surviving
old edges.

For counting, assign every added edge to the old oriented edge
$e_i$ and the atom that gave it, also at all translates of $p$.
There is at most one added edge for any such assignment. The
orientation is fixed by the choice of $p$ as initial endpoint of
$e$ and there are no inversions. For the particular cut $\beta$
the number of crossed edges strictly decreases after the collapse.
Indeed no atom at the chosen $e$ crosses $\beta$, and every other
removed edge contributes at most its previous crossing count.
This proves termination. Finally, for a globally minimizing cutter
the opposite corner has cost at least that of the cutter.
Lemma~\ref{20:cross} therefore bounds the cost of each new part by
that of its parent.
\end{proof}

\subsection{A common partial tree}
A nonempty invariant family of edge cuts displayed by two full
trees determines the same partial tree $S$ in both. Collapse all
other edges and ignore subdivisions. More explicitly, identical
cuts occur along unbranched segments. Such segments have bounded
length by minimality, cocompactness and the absence of a line.
Distinct cuts determine the betweenness relation on edges by
inclusion of oriented sides. Two distinct edges are adjacent
exactly when there is no third cut strictly between them.
The maximal sets of pairwise adjacent edges recover the vertices
of valence at least two. There are no leaves. This recovers the
action, with a midpoint inserted if an edge is inverted. Thus the sectors at a vertex of $S$ are the same in both
descriptions.

Joint filling now implies that every cut has positive cost.
Otherwise insert a zero-cost global minimum by Lemmas~\ref{20:choice}
and~\ref{20:surgery} and retain just its orbit. Each listed subtree
misses the interiors of all surviving edges. Its group fixes the
image vertex, contradicting Lemma~\ref{fill}.
For the cost alone the corner inequality holds also for compatible
cuts, assigning zero to the empty corner. This follows by the same
termwise argument.
Put $M=\max(\{1\}\cup\{|m|: B_t\text{ is on the list}\})$.
The next estimate addresses the case of an entire subgroup subtree
inside a collapsed component.
\begin{lemma}[Several families]\label{rel}
If the old maximum edge cost is at most $L$, insertion of a relative
minimum orbit at $v$ needs maximum cost at most
\[
                         L+(M+1)L^2 .
\]
\end{lemma}
\begin{proof}
An axis in the fibre of $v$ for a translating element of $G_v$
gives an admissible cut of cost at most $L$, by translating
an incident attachment in both directions. For each side $D$ of
a minimizing cut, any partition of $D$ into two nonempty clopen
pieces constant on sectors has a witness $H\in\cH$ meeting both
pieces. Otherwise their costs add to $c(D)$. At least one piece
has infinitely many sectors, so positivity contradicts minimality.
Here the union of sectors is dense since the attachments of one
incident orbit are coarsely dense in the fibre by cocompactness.

Trace a constructed cut back to an old edge cut $a$, viewed as a
two-colouring. Each corner makes one side $D$ of a cutter constant,
leaving its complement unchanged. All these cutters crossed $a$
and are supported at the same vertex of $S$, since $a$ lies in a
single fibre. At the time of a change both sides of the cutter
are mixed. By compatibility each previously recorded constant
side is disjoint from the new one or contained in it. Containment
in the other direction and covering the space would contradict
mixing. Discard the contained sides. The surviving sides are
disjoint, and the colours outside them are the original colours.

Replay just those surviving changes from $a$. Each surviving $D$
had both original colours, since every earlier constant block inside
it was made from a mixed block. Its original pieces have a witness
as above. Suppose both colours in $D$ contain ends internal to the
fibre of $v$. Then each piece contains infinitely many sectors,
by density after removing any finite list of sectors. At replay
the opposite corner is the piece in $D$ of the colour being erased.
It is an admissible relative cut, because its complement contains
$D^c$. The corner inequality therefore gives \emph{no increase}
for this change. It applies even if replay has removed the crossing.

For every other $D$ its witness cannot be wholly internal to this
fibre. A listed line projects to a line or a point. For an ascending
subtree, either $t$ fixes a unique vertex in $S$, in which case the
whole subtree is in its fibre by Lemma~\ref{fill}, or every ray
projects to a ray. Indeed forward and backward rays traverse the
same periodic edge types in opposite orders, and at least one
edge per period survives. In the latter case the projected tree
still has at most $M+1$ directions at a vertex by the nested
stabilizer argument of Section~\ref{families}. Indeed a vertex
stabilizer of the projected subgroup on the projected axis fixes
the forward edge, so is cyclic even when the ambient vertex
stabilizer is noncyclic. Moving forward a period enlarges it by
index $|m|$, by the power rule on $U_t$. A subtree lying
over another vertex meets just one sector here. Thus a witness of
this second kind meets at most $M+1$ sectors and has no internal
end here. It serves at most $M+1$ disjoint sides. There are at
most $c(a)$ choices of witness, since it meets both original
colours. Each such change costs at most $L$ extra by the corner
inequality. This gives the asserted bound.
\end{proof}
\section{Finiteness of the search}\label{finite}

\subsection{Strict decrease}
Write $F_G$ for the free quotient by the normal closure of the verticals.
The descent here is related to Papin's special-factor complexity
\cite[Proposition 4.5 and Corollary 4.11]{P}. We use a centralizer
index and give the proof for the one-edge steps needed here,
including numerical bounds for an effective stopping rule.
For a noncyclic group $G$ represented by a connected finite graph
of infinite cyclic groups, use the verticals of that graph. Write
$s(G)$ for the number of conjugacy classes of maximal cyclic
vertical groups. For each such group $C$ put
\[
 d_G(C)=[C:\gp{x\in C:C_G(x)\not\subseteq C}],\qquad
 \lambda(G)=\left(\rk F_G,\ s(G),\ \sum_{[C]}d_G(C)\right).
\]
In the index formula the angle brackets mean the subgroup generated
by the displayed elements.

\begin{lemma}\label{20:descent}
The entries of $\lambda$ are finite with effective upper bounds
from a graph presentation. In a nontrivial minimal one-edge-orbit
splitting over an infinite cyclic vertical group, with all verticals
elliptic and the vertex groups given by cyclic subgraphs, every
noncyclic vertex group has strictly smaller $\lambda$ in
lexicographic order.
\end{lemma}
\begin{proof}
Reduce the presenting graph by collapsing non-loop edges with
a unit incidence. All maximal vertical cyclic groups occur at
vertices. For such a vertex with stabilizer $C$, if a neighbour
has some element outside $C$, it centralizes the edge stabilizer,
bounding $d_G(C)$ by that incidence index. Otherwise the adjacent
vertex group lies in $C$, so the edge is a loop in the reduced
quotient and maximality of the conjugate vertex group forces
equality. A loop transporter or its square centralizes $C$ and
lies outside it. This gives the bounds. For a graph with at most
$n$ edges and absolute indices at most $J$, reduction increases
the maximum index to at most $J^{2^n}$, since each collapse
multiplies indices by at most the current maximum.

Killing the verticals gives the free product of the free graph
quotients of the vertices and a free group on the graph loops.
Thus a loop gives strict decrease in the first entry. In an amalgam
$G=P*_{D}Q$ follow a noncyclic vertex $P$ and suppose the ranks
of $G$ and $P$ agree. Then $Q$ has graph rank zero. If noncyclic,
its reduced graph is a tree with at least two leaves, giving at
least two distinct maximal classes. For cyclic $Q$ count one class.
Every maximal class in a factor except possibly the class of $D$
fixes just its vertex in the amalgam tree. It therefore remains
maximal and distinct. If $D$ is maximal on both sides, it stays
maximal, since every edge in its fixed subtree has group $D$
by induction from the base edge. Consequently
\[
                  s(G)\ge s(P)+s(Q)-1.
\]
Equality $s(G)=s(P)$ can occur only when $Q$ is cyclic and $D$
is maximal in $P$, since $D$ is then proper in $Q$.

In this last case the class of $D$ in $P$ is replaced by $Q$.
For any other maximal $C$ of $P$, one has $d_G(C)=d_P(C)$.
Indeed an external centralizer element outside $P$ forces the
centralized element to fix the first edge from $P$ towards its
translate. The conjugate of $D$ there already supplies a
centralizing element in $P$ outside $C$. Moreover
\[
                       d_G(Q)=[Q:D]\,d_P(D).
\]
For if $x\in Q$ has a centralizer element outside $Q$, it fixes
the path from the $Q$-vertex to its translate by this element.
Conjugating by an element of $Q$ makes the first edge the base
edge, without changing $x$. The second edge gives
$x\in D\cap jDj^{-1}$ for some $j\in P\setminus D$. If the two
maximal cyclic groups differ, the second supplies an external
centralizer in $P$. If equal, $j$ or $j^2$ centralizes $D$ and
lies outside $D$. Indeed in the inverting case $j^2\in D$
would make $j$ vertical, and vertical elements cannot invert a
nontrivial commensurable cyclic group. The converse is immediate
from $P\cap Q=D$. This proves the formula and strict decrease of
the third entry.
\end{proof}

\subsection{Bounding the labelled graphs}
Normalize by suppressing unbranched subdivisions, retaining a midpoint
for an inverted segment. We give the details of the bounds needed
to use the complexity argument of Lemma~\ref{20:descent} for the union of families.

\begin{lemma}\label{size}
For fixed input group and maximum cost $L$, the normalized graphs
have bounded size and bounded absolute labels. The periods of all
listed translations have bounded length. These bounds are effective.
\end{lemma}
\begin{proof}
Let $a$ be the number of chosen periods, counted with multiplicity.
Use $r=r(G)=\rk F_G$ and upper bounds $s,d_0\ge1$ for the number of conjugacy
classes of maximal cyclic vertical groups and for their indices
\[
         d(C)=[C:\gp{x\in C:C_G(x)\not\subseteq C}].
\]
These bounds are obtained from a reduced input graph as in
Lemma~\ref{20:descent}. A vertex with all labels greater than one in
absolute value is maximal with a unique fixed point. In particular
this holds for quotient leaves. The degree sum bounds the quotient
degree by $R=2r+s+2$.

Join two actual directions at $x$ if one listed translate meets
both. This graph is connected, since a component otherwise gives a
zero-cost cut. For a witnessing subgroup $W=gBg^{-1}$ and an edge
in its subtree,
\[
 [G_e:W_e]\le L,\qquad
 [G_x:G_e]=[G_x:W_x]\,[W_x:W_e]/[G_e:W_e],\qquad [W_x:W_e]\le M .
\]
Projecting to direction orbits bounds both terms of every reduced
ratio of labels at $x$ by $(ML)^R$. The gcd of all absolute incidence labels at $x$ is at most $d_0$,
since if it exceeds one the vertex is maximal and every element
centralized outside its group fixes a first edge. Taking the lcm
of denominators relative to a given label bounds that label by
$J=d_0(ML)^{R^2}$.

Mark the initial vertex orbit on each of the $a$ chosen periods, all quotient
vertices of degree at least three, and all vertices with no unit
incidence. Also mark both ends when two remaining degree-two
vertices meet at their unit ends. Such an edge group fixes exactly
the edge and is maximal. Thus $a+2r+4s+2$ bounds the marked vertices.
Between them lie chains of vertices with labels $1,l$, $l>1$, in
absolute value. Each chain has at most two runs with unit incidences
facing the same way. Orient such a run with the unit end incoming.
The first incoming edge occurs in a chosen period by positivity,
possibly read backwards. The period continues through the run
since the incoming lift is unique and the endpoints of the period
are marked. The product of outgoing indices is at most $JLM$.
Indeed the edge groups are nested along the run, the listed
subgroup has a common stabilizer over the period of index at most
$M$ in each of its vertex groups, and its index at an incident
edge is bounded as above. Thus each run has length at most
$\lfloor\log_2(JLM)\rfloor$. There are at most the number of
marked vertices plus $r$ chains. Finally each period traverses
each edge orbit at most $L$ times by the occurrence count.
\end{proof}

\begin{proposition}\label{path}
Given two full trees with their marked families, one can compute
$L_*$ from the two finite descriptions alone. For each identification
of the groups carrying the marked families to one another, the
two trees can be joined, up to subdivision, by expansions and
collapses of maximum edge cost at most $L_*$.
\end{proposition}
\begin{proof}
First fix such an identification to prove existence of a path.

Insert one orbit of globally
minimizing cuts in both trees and retain it. The retained cuts give
a common partial tree by inclusion of the sides as proved above.
Repeated cuts lie on unbranched segments. At each noncyclic vertex
apply Lemma~\ref{rel} in both trees with the same relative minimum
orbit and retain the new orbit too. The resulting splitting of the
vertex group is nontrivial. If it fixed a point in the new fibre,
only finitely many old incident directions could attach beyond
one new edge away from that point. Indeed for representatives of
the finitely many incident orbits consider the finite paths to their
attachments. The transporters of a path edge onto a specified edge
are a cyclic coset, giving finitely many translates of the incident
direction by commensurability. This contradicts admissibility.

We use the strict decrease of
$\lambda=(r,s_{\rm actual},\sum d(C))$ for every noncyclic child
of a one-edge splitting in Lemma~\ref{20:descent}. This lemma concerns
only the cyclic graph. A loop decreases rank. In an amalgam, if
rank does not decrease the opposite factor has graph rank zero.
Counting maximal cyclic classes then decreases the second entry
unless the opposite group is cyclic and the edge is maximal on
the retained side. In that case the index at the replaced class
is multiplied by the proper opposite incidence index in passing
from child to parent.

When only cyclic vertices remain, each remaining fibre has a
cyclic stabilizer fixing a point. It is bounded by cocompactness
and collapses towards its centre. This yields a common full tree.
Reversing the moves from the second input completes the path.

\smallskip
\noindent\emph{Computing the bound.}
We now bound the number of insertions without choosing an
identification or finding a minimizing cut. Let $L_0$ be the
larger endpoint cost, and take common upper bounds for
$r,s,d_0,a$ and $M$ from the two inputs as in
Lemmas~\ref{rel} and~\ref{size}. Put
\[
                     L_{i+1}=L_i+(M+1)L_i^2.
\]
The initial global insertion costs at most $L_0$ by
Lemma~\ref{20:surgery}. Each subsequent relative insertion costs
at most the next term by Lemma~\ref{rel}.

For each $i$ form a finite box $\mathcal B_i\subset\mathbb N^3$
containing all the possible complexity triples at cost at most
$L_i$. Indeed, use $J$ from Lemma~\ref{size} at this cost and put
\[
 A=a+2r+4s+2,\qquad
 N=A+2(A+r)\lfloor\log_2(JL_i M)\rfloor .
\]
The marked vertices and the runs between them give at most $N$
vertices and $N+r$ edges in a normalized graph. Enumerate all
graphs within these bounds with nonzero signed indices of absolute
value at most $J$. Include their connected subgraphs, allowing
midpoints on edges. A noncyclic vertex group of the partial tree
is represented by such a subgraph, since suppressing repeated
cuts only suppresses cyclic subdivisions. Apply the numerical bounds
of Lemma~\ref{20:descent} and include every integral triple up to
the resulting coordinate bounds. Realizability need not be tested.

Begin with any multiset of at most two triples in $\mathcal B_0$.
At step $i$ replace one of the current triples by zero, one or two
strictly smaller triples from $\mathcal B_{i+1}$, leaving the
others unchanged. This includes every actual refinement.
An infinite sequence of replacements would produce an infinite
forest of descendants with at most two roots and at most two
children per vertex. An infinite ray would strictly decrease in
the lexicographic order on $\mathbb N^3$, which is impossible.
The tree of choices is itself finitely branching, so exhaustive
enumeration terminates. If $D$ is its maximum depth, take
$L_*=L_D$. This computation makes sense for either outcome of
the comparison.
\end{proof}

\begin{lemma}[Finite marked models]\label{models}
For fixed input and bounded cost there are finitely many models up
to tree isomorphism and separate conjugation of the retained tuples.
The reserved vertical and ascending tests and the choice of $W$ in
\eqref{weight} are omitted from this equivalence.
\end{lemma}
\begin{proof}
First bound displacements at a suitable vertex of each tuple.
In case~3 the relevant axes have bounded periods, say at most $D$.
Pairwise distances are bounded by the lengths of the products,
since for disjoint axes the product translates by the two lengths
plus twice their distance. Distinct axes of $f,g$ have overlap
at most $D^2+2D$, by the common-power argument in
Section~\ref{families}. Choose $x$ on the first axis at the
bridge or in the overlap. Both $x$ and $ux$ are within a bounded
distance of the two original axes. Indeed the axes of $f,g$ and
their two $u$-translates have pairwise bounded distances, so their
closed neighbourhoods of that radius meet by Helly. The intersection
of the neighbourhoods of the first two has bounded diameter, at
most the overlap length plus four times the radius, by projection
to the first axis. Apply this also to the two translated axes.
This bounds $d(x,ux)$ for every entry.

In case~1 choose $x$ on the line, at a reflection centre if present.
Displacements of translations are bounded by including their squares
when nontrivial, and distances of reflection centres by the squares
of products of two reflections. All these words were included in
the list of case~1. In the
ascending case choose any axis vertex for the single retained $t$.

It remains to bound the terminal vertex powers of the words.
For a fixed graph model $Y$ let $\alpha:G\iso G_Y$ be the current
identification. Write $p_Y(\alpha(z))=\kappa p(z)$ on verticals,
and $Q=\kappa p\circ\alpha^{-1}$. Thus $Q$ agrees with $p_Y$ on
verticals. By postcomposing $\alpha$ with tree-preserving twists
one can bound $Q$ on the graph generators. For each stable letter
$s$ multiply it on the left by an arbitrary power of the adjacent
vertex generator $a_s$ centralizing the left edge image. This
subtracts that multiple of $p_Y(a_s)$ from $Q(s)$ and leaves
the other coordinates unchanged. These substitutions are independent.

For a tuple of type 1 or 3 conjugate by $g$ to put its chosen vertex
at a fixed lift of a graph vertex. For the chosen multiplier-one
line through that vertex let $z$ generate its original pointwise
kernel. Then $g\alpha(z)g^{-1}$ generates the new kernel. Its
index in the vertex group is at most $JL$ by an adjacent line
edge. Thus $|\kappa\Delta(g)|$ is bounded by comparing the two
vertical coordinates. Left multiplication of $g$ by a vertex
power bounds $Q(g)$ without changing the chosen vertex. Now
\[
 Q(g\alpha(u)g^{-1})=\Delta(g)\kappa p(u)+(1-\Delta(u))Q(g)
\]
is bounded for each entry. For a type 2 tuple with just $t$
retained, conjugate at its chosen vertex by a vertex power to
reduce $Q$ of its image modulo $(1-\Delta(t))p_Y(a_x)$, a
nonzero step. This needs no bound on a marked root index.

A bounded displacement gives a finite list of possible endpoint
vertices by local finiteness. For each endpoint all representatives
differ on the right by a vertex power. Their $Q$-values have
nonzero fixed spacing and a bounded representative value, since
$Q$ is bounded on the graph generators. Thus the remaining
exponent has finitely many possibilities. These conjugations are
independent for the different tuples. The transporters between
them are handled by \eqref{weight}.
\end{proof}
\section{Transitions between marked trees}\label{weights}
For each model fix a coordinate $p_Y$. For any comparison $\beta$
between models let $k_\beta$ be its signed scale on verticals
relative to these coordinates. For each retained ascending $t$
with root conjugator $C$ record
\begin{equation}\label{sc}
                    \eta_t=k_\beta/\Delta(C).
\end{equation}
These nonzero rationals multiply under composition. We store a
sign bit and signed prime valuations. Only finitely many primes
occur in the transitions below. Inner changes of the total map
preserve both \eqref{weight} and \eqref{sc} when all conjugators
are adjusted.

\begin{lemma}\label{transition}
For two models one can decide equivalence of their retained tuples
by a tree isomorphism and compute all joint weights \eqref{weight},
\eqref{sc} for such equivalences. The answer is effectively
semilinear. One can simultaneously record, for each source vertex
generator, a target vertex and signed exponent representing its
image up to conjugacy.
\end{lemma}
\begin{proof}
Try graph identifications and generator signs compatible
with the inclusions. In the path groupoid send each edge to its
mate with an arbitrary integer vertex power at either end, and
the reverse to the inverse path. These and a common inner change
give all tree isomorphisms by choosing lifts of the incidences.
The vertex images up to conjugacy and the signed scale are fixed
for each such choice of graph and signs with a fixed base path.
Equality of fixed paths with variable affine vertex exponents is
a finite linear test. Enumerate pinch orders, require divisibility
at each pinch, transfer the resulting multiple and test the last
exponent.

Let $F$ denote the induced tree isometry. In case~3 take the
endpoint on the first axis of the bridge to the second, or the
first endpoint of their overlap in the orientation of $f$.
Its mate is prescribed, so $Co'=F(o)$. The resulting possibilities
for $C$ are one path with affine vertex powers and one free vertex
power, or none. The path to $F(o)$ is the image of a fixed path
to $o$ under the chosen groupoid map. In case~1 a reflection gives the same conclusion
using its centre. Otherwise there is a translation $r'$ centralizing
the target tuple. If an entry has multiplier $-1$, use its
square. Indeed it moves along the line and inverts the pointwise
kernel, so its square is a power of the square of a primitive
step lift. Otherwise all entries have multiplier one and commute,
so any translating entry works. Try $o'$ over one period of $r'$ on the target
axis and put
\[
                       C=D(r')^n,\qquad Do'=F(o).
\]
Use the same formula with $r'=t'$ for a single ascending letter.
The tuple equations are tested on $D$ alone. In \eqref{sc} the
only dependence on $n$ is the factor $\Delta(t')^{-n}$, and
vertex powers have multiplier one.

In \eqref{weight} the extra right powers at the two roots centralize
their respective marked bases, so lie in the two lattices. Transfer
the second through $W'$ and add the corresponding signed coordinate
vectors. The expression with the $D$'s alone has bounded edge
length, including the two fixed transporters. Take a lattice basis
consisting of a vertical and a step on its line, by the signed
displacement homomorphism. At a fixed vertex on that line the
bounded length bounds its displacement, hence the step exponent.
Try these finitely many exponents and test equality with the
remaining vertical power by the same linear pinch test. Convert to
the given basis. All constraints for all pairs use the same graph
parameters and the same root variables. Project the resulting
Presburger formulas. This proves the assertion.
\end{proof}

\subsection*{Constructing the finite graph}
For every paired choice of auxiliary words compute $L_*$ by
Proposition~\ref{path}. Start at the endpoints and explore normalized
models of cost at most $L_*$. At a vertex try all equivariant
star expansions given by disjoint blocks of actual directions,
and all collapses of non-loop edges surjecting at one endpoint.
The cyclic permutation action on the finite set of directions is
known from the labels. Nested expansions are successive disjoint
block expansions. Transport the words by the elementary identification
and normalize. An expansion supported inside an unbranched
subdivision contributes only a subdivision, and deleting one
duplicate cut leaves the same normalized tree. If a collapse of one
orbit deletes every copy of a cut on such a segment, its setwise
stabilizer acts transitively on those copies. The segment is finite,
and its symmetry group has order at most two. Hence there is just
one edge or there are two halves interchanged by a reversal. Keeping
the midpoint in the latter case represents the collapse in the
normalized graph. Include each move and its inverse, computing the
vertical image data separately in the two directions. All labels
and subgroups at retained occurrences are computed by cyclic tree
normal forms.

Use Lemma~\ref{transition} to identify repeated states, ignoring
their weights for this purpose. Store one representative with
one transporter per pair. A move has an explicit isomorphism to
the transported model, with explicit weights. Follow it by
\emph{all} the weighted identifications with its representative.
Include the self-equivalences at each state and the identifications
with the two original endpoints. In particular merging two equal
states never sets a transporter difference to zero. The signed
power of a vertex generator under a fixed elementary identification
is found at a vertex where its image fixes a point. The finite
choices for these powers compose by following the vertex type and
multiplying the exponents.

\smallskip
\noindent\emph{Termination and completeness.}
Process each equivalence class once. The period count computes
the cost and is invariant under the equivalence of
Lemma~\ref{transition}. Each state has finitely many neighbours.
Every model encountered is obtained by transport from one of the
two input groups. Applying Lemma~\ref{models} to each input
separately gives two finite sets of equivalence classes, whether
or not the groups admit a comparison. The graph stores the
semilinear sets of weights on the transitions. Accumulated path
weights do not create new states. The search therefore terminates
also on negative instances.

For completeness, take a particular comparison, identify the two groups by it and apply
Proposition~\ref{path} to their trees. At each step a change to
the stored representative transports the next block or collapse.
Transport the chosen tuple conjugators as well. The intervening
identification and its inverse cancel by the composition laws.
The last equivariant identification is among the tests of
Lemma~\ref{transition}. This realizes the weights of the particular
comparison, even when a path returns to an earlier state.
Conversely every walk between the endpoints gives a comparison
of the retained tuples. If the endpoints are disconnected, reject
this choice of auxiliary words. Otherwise we impose the reserved
equations on the weights of all connecting walks.

\section{Vertical and ascending equations}\label{search}
\begin{lemma}\label{vert}
For a fixed vertical target element, all signed exponents at each
vertex whose powers are conjugate to it form an effective semilinear
set in prime valuation coordinates, for any fixed finite set of
primes containing the labels' primes and the target primes.
\end{lemma}
\begin{proof}
Use a state for the vertex and sign, with a vector in $\mathbb N^d$
of valuations. A transfer across an edge with signed indices $i,j$
consumes the valuations of $|i|$, adds those of $|j|$ and changes
the sign by $\operatorname{sign}(ij)$. The reverse transfer is
available. These moves give precisely conjugacy by following a
segment fixed by the element. Treat zero separately.

Here is an elementary effectiveness argument. Write $x$ for the fixed
configuration, $C$ for its component and $P=\{a\ge0:x+a\in C\}$,
with addition leaving the state unchanged. For $y\in C$ and
$a\ge0$, translating a path between $x$ and $y$ by $a$ gives
$y+a\in C$ exactly when $a\in P$. Thus $P$ is additive, and
$u,v\in P$, $u\ge v$ imply $u-v\in P$ by applying the equivalence
at $y=x+v$. Hence $P=\gp P_{\Z}\cap\mathbb N^d$. By Dickson's
lemma each state section of $C$ is its finite set of minima plus
$P$. Enumerate paths from $x$. Form the subgroup generated by
the nonnegative differences from $x$ seen in its own state, and
add its nonnegative part to all visited points. This gives a
Presburger subset of $C$. Test closure under all moves by Presburger
arithmetic. Closure proves equality. Eventually the finite minima
and a finite generating subset for the subgroup have appeared.
\end{proof}

\begin{proof}[Proof of Theorem~\ref{main}]
Along a walk track, in finite control, the successive vertex types
of any specified list of vertical generators. Record sign changes
and prime valuations of the exponents as additive weights, together
with \eqref{weight} and \eqref{sc}. The prime set is finite by the
completed finite graph and Lemma~\ref{transition}. Enlarge it by
the primes of the endpoint data and all target edge labels. All path sums
are effectively semilinear. Indeed use a regular expression and
replace union by union and concatenation by addition of sets.
The star of $b+\sum_i\mathbb N v_i$ is
$\{0\}\cup(b+\mathbb N b+\sum_i\mathbb N v_i)$, and the star of
a finite union is the sum of the stars. Sign coordinates are read
modulo two.

For a reserved ascending entry $r_i t^{j_i}$ require
\[
                        \eta_t\,p(r_i)=p'(r'_i).
\]
Test zero separately and compare signed valuations otherwise.
This is equivalent to the original equation, since
$C^{-1}\phi(r_i)C$ and $r'_i$ lie in $U_{t'}$ and the coordinate
is faithful there. This step handles arbitrary composite indices.
For a reserved vertical tuple use Lemma~\ref{vert} on the final
vertex and exponent of its generator. The independent conjugator
then works for every entry by the earlier power checks. Take the
finite union over auxiliary choices and project to $d$.
Positive witnesses can be recovered by enumeration of maps, inverse
maps and node conjugators.
\end{proof}

\noindent\emph{Additional output.}
We can retain signed powers representing the images, up to conjugacy,
of any prescribed finite list of verticals. The output specifies
at least one representative list for every actual comparison,
and every output list is realized. The individual representatives
need not be unique. Lemma~\ref{vert} also permits testing their
conjugacy in a larger fixed GBS group.

\section{Comparison relative to the marked factors}\label{relative}
Compute the least system carrying all the root tuples, by the
entry and product test of Section~\ref{jointintro}. A nonvertical tuple means
one with a translation in its subgroup. Collapse the corresponding
disjoint subgraphs and reduce non-loop edges surjective at an ordinary
cyclic endpoint. Call the resulting noncyclic vertices $P_i$ the
marked factors. Their inherited verticals are those of the ambient
group. The other vertices and all edges are cyclic. The system
is intrinsic by \cite{P}, since a vertical-preserving isomorphism
identifies the full deformation spaces.

Each $P_i$ carries some nonvertical tuple, and its assigned tuples
jointly fill it. Otherwise refine the vertex using a proper system
there. All outside attachments are vertical and can be attached
at fixed vertices in the refinement. Expanding the other vertices
back to their cyclic trees gives a full tree, after pruning, and
a strictly smaller carrying system. This is also the descent of
\cite[Theorem 4.15]{P}. Locate a tuple using a translating word in
it. Its fixed vertex in the collapsed tree is unique. One may
enumerate conjugators bringing the tuple into a factor, retaining
the actual base change.

For a repeated lattice the two transported copies are based at
vertices joined by $W$ as in \eqref{weight}. Uniqueness for a
transverse element forces $W$ to carry one vertex to the other.
Thus the two tuples are in the same factor orbit. If $a_I,a_J$
put their tuples into that factor, the new transporter
$a_I W a_J^{-1}$ lies in the factor. Make the same changes in
the target. The new root conjugator is
$\phi(a_I) C_I (a'_I)^{-1}$, followed by the common inner adjustment
identifying the two factors. Substitution in \eqref{weight} leaves
the coordinates unchanged. All resulting root conjugators are
local by the same fixed vertex argument. To encode this directly
by nodes, add a new node $k$ and an arrow $I\to k$ labelled by
the new transporters. Mark at $k$ and $J$ the same second basis.
Then $c_k^{-1}C_J$ is the conjugate of \eqref{weight} by the
inverse target transporter and has the required coordinates.

\begin{proposition}[Reduction to the action on verticals]\label{outside}
For each matching of the marked factors we can compute the local
joint difference sets together with representatives of the images
of all their cyclic vertex generators up to local conjugacy.
The remaining test is existence of an ambient isomorphism matching
these factors up to conjugacy and inducing on them the indicated
vertical conjugacy classes, for some choice of these data.
Independent vertical tuple tests are retained in the ambient group.
No other restriction on the maps of the factors is needed.
\end{proposition}
\begin{proof}
Use Theorem~\ref{main} and its additional output for the non-solvable
factors. Here are the elementary conventions. A cyclic group has
two signs. For $\Z^2$ with the vertical line prescribed, the two
diagonal signs and an integral shear give linear equations with
all conjugators retained. In the Klein bottle presentation
$\gp{a,s\mid sas^{-1}=a^{-1}}$, $a$ generates the preimage of torsion
in the abelianization, so the maps are $a\mapsto a^{\pm1}$,
$s\mapsto a^j s^{\pm1}$. Separate parities in the normal forms.
The pointwise kernel of the line is $\gp a$ in the cyclic
action or the centre $\gp{s^2}$ in the dihedral action. Their
types must match. In the latter case the verticals also include
$a^j s^{2m+1}$, with $j$ taken modulo two up to conjugacy. Thus
the vertical image lists up to conjugacy are finite.

For $\bs(1,n)$, $|n|>1$, use the calculation in Section~\ref{solv}.
In $\Z[1/n]\rtimes\Z$ the maps on the additive subgroup multiply by
a unit $u$, and the stable letter has one arbitrary additive offset.
The signed $n$ must agree. At a tuple of heights in $\Z$, Nielsen
operations leave at most one positive height $d$ and all other
heights zero. A nonzero additive entry determines $u$ up to
$n^\Z$, absorbed by an inner conjugation. Otherwise the positive
height tests impose only residue conditions on $u$ and the offset
modulo $(1-n^d)\Z[1/n]$, with conjugator height taken modulo $d$.
With a determined unit the additive entries fix the relevant
conjugator heights. These are finite tests. The units are generated
by $-1$ and the prime divisors of $n$, and their signed valuations
satisfying the residue tests form an effective semilinear set.
Multiplying by powers of $n$ clears denominators up to conjugacy.
There are no repeated tori in this case.

To prove sufficiency let $\alpha$ be an ambient comparison with
the reported vertical data and let $\theta_i$ be corresponding
local solutions. Remove the inner adjustments on each restriction.
Then $(\alpha|_{P_i})^{-1}\theta_i$ preserves every vertical
conjugacy class of $P_i$, since every vertical is conjugate to
a power of a cyclic vertex generator. It extends on the source
graph by independent corrections at each incident end, with
identity edge maps. Use these corrections at every factor at once,
including at both ends of a loop. Precompose $\alpha$ with this
automorphism. The prescribed local solutions and their weights now
apply, and every ambient vertical conjugacy class is unchanged by
the correction. Necessity follows by restriction.
\end{proof}

\section{A tree with one non-unimodular marked factor}\label{star}
\begin{proposition}\label{tree}
Suppose the collapsed graph on each side is a tree, with one
non-unimodular marked factor $B$ and all other vertices of trivial
signed modulus. Then $\cD$ is effectively semilinear.
\end{proposition}
\begin{proof}
Call an edge mobile here if its generator is conjugate into $B$.
Test this by following the simple path towards $B$. Until the
first visit to $B$, excursions return a power at the same port
with the same exponent by trivial signed modulus. For a local
transport the signed height gives the only possible exponent,
and vertical conjugacy tests it. Slide the inward end of a mobile
edge along that path to $B$. These slides are possible because
the moving generator is carried at each step. They decrease the
sum of distances to $B$ and do not change mobility of the named
edges. No inclusion at an ordinary vertex becomes surjective,
since the pivot image is proper. Removing $B$ now gives components
$D_j$, each with a single attachment, and all their internal
edges are nonmobile. Write the two images of its generator as
$h_j\in B$, $q_j\in D_j$.

To see why these components are intrinsic, work upstairs in the
tree before collapsing the $D_j$. The noncentral vertex stabilizers
are all conjugates of the other marked factors and all maximal
vertical cyclic groups outside conjugates of the marked factors.
Indeed ordinary vertex groups have unique fixed vertices by
properness, and all verticals are elliptic. On this set of
\emph{actual subgroups} join two if their intersection contains
a vertical not conjugate into $B$. Every internal edge supplies
such an element. Conversely such an element fixes the joining
segment and cannot cross a mobile edge. Hence the equivalence
classes are exactly the lifted components. Their setwise stabilizers
are the conjugates of the $D_j$.

The signed height in $D_j$, normalized at a nonzero vertical, is
constant under conjugacy in $D_j$. Among its nonidentity verticals
conjugate into $B$ the least absolute height is that of $q_j$,
and equality gives its local conjugacy class up to inversion.
Indeed the first edge towards a $B$-vertex forces local conjugacy
to a nonzero power of $q_j$. Thus an isomorphism must match the
$q_j$ up to signs. The corresponding $h_j$ must match with the
same signs up to $B$-conjugacy. A conjugacy in the ambient group
between elements of $B$ reduces to one in $B$, since every
excursion through a $D_j$ returns the same signed power. Conversely
these local conditions suffice by the graph of groups construction.

Try permutations and signs. Use Theorem~\ref{main} on $B$ or the solvable calculation of
Section~\ref{relative}, with the extra vertical conjugacies, and the unimodular node algorithm
of Section~\ref{solv} on each $D_j$, keeping its original vertical
direction and the additional $q_j$ marking. A vertical tuple
conjugate into $B$ is tested there. Otherwise its generator fixes a
unique component vertex of the star and is tested in that component.
The transporter calculation of Section~\ref{relative} applies to
these larger components too. Products and finite unions of the
local outputs give the result.
\end{proof}

\section{One complementary circuit}\label{circuit}

We work with any finite number of named factors, each carrying
its own tuple conditions. The absolute modular image can have
nonintegral generator.

\begin{lemma}\label{many}
Suppose the reduced graph after collapsing the marked factors has
graph rank one on each side, all its marked factors have trivial
signed modulus, at least one is present, and both ambient groups
are non-unimodular. Then $\cD$ is effectively semilinear.
\end{lemma}
\begin{proof}
Fix a matching and one marked factor as base. At every marked vertex
choose a generator $f_i$ of the largest normal vertical cyclic
subgroup. It is central and computable by transferring a common
power across the finite cyclic graph and taking the least such power.
Indeed any normal vertical subgroup fixes the full minimal tree.
Use the base generator to normalize the signed height of a vertical
$y$ to $h(y)=n/m$ when $y^m=f_0^n$. A comparison normalized at the
base preserves this coordinate up to a single sign $\epsilon$.

The signed modular homomorphism is trivial on every vertex
group and hence factors through the infinite cyclic fundamental
group of the complementary graph. As the ambient group is
non-unimodular, its image has a unique generator $Q$ with
$q=|Q|>1$.
Require equality of $Q$ on both sides. In the cover for
$K=\ker\Delta$ the underlying graph $C$ is a tree with a periodic
line and finite branches. Indeed the signed modulus induces an
injection from the circuit group $\Z$. The deck generator multiplies
heights by $Q$. At each positive height $s$ put over every vertex
the local conjugacy classes of vertical cyclic subgroups of that
absolute generator height. There are only finitely many at a given
vertex by the cyclic vertex presentations. When $s/d$ is a positive integer, an edge of height $d$
joins the two classes of the $(s/d)$th powers of its
endpoint images. It joins no other classes at that height.
If $s/d$ is not an integer the edge is absent. Each component of this
transport graph embeds in $C$, since there is at most one edge over
a given edge. Connectivity is exactly $K$-conjugacy of subgroups
by the fixed segment criterion.

Here mobility means unbounded root degrees of the generator.
This occurs exactly for an infinite transport component. A finite
one bounds degrees by the minimum local height. An infinite one
contains a decreasing ray on the line, on which the power exponents
are unbounded. It requires $q$ integral by the prime valuations
of successive powers. Test transport to the decreasing ray and
through a whole period including the next copy of the first edge.
It then repeats by taking powers. There is at most one infinite
component at a height, since two decreasing rays meet.

If a line edge is mobile, take it as stable edge with relation
$t a t^{-1}=d$ in the complementary tree group $R$. Transport to
the preceding copy gives $d$ conjugate in $R$ to $a^Q$, by the
signed heights and the path between the two copies. Changing $t$
gives
\[
                   G=R*_{\gp a}\gp{a,t\mid t a t^{-1}=a^Q}.
\]
For an ascending loop with unit label at an ordinary vertex combine
that vertex directly with its loop. The cover now has a central
vertex $A$ with additive group $\Z[1/q]$, with finite branches and
their translates. The nonzero absolute heights there are the positive
part of $|h(a)|\Z[1/q]$. A class has unbounded root degrees exactly
when it reaches $A$. Thus this height group must agree on the two
sides. Test by prime valuations. The transport test in this tree
is unchanged, with one class at every available height at $A$.

In either model the vertices other than $A$ are intrinsic as
$K$-conjugacy classes of conjugates of the marked groups and of
maximal vertical cyclic groups outside all their conjugates.
Ordinary incidences are proper, and $A$ has no maximal cyclic
subgroup. The components of nonmobile edges on these vertices
are intrinsic too. Join vertices sharing a $K$-conjugacy class of
verticals with bounded root degrees. This relation generates
exactly the nonmobile components by the transport test. In the
combined case all are finite, and in the other case the line
component is infinite. Hence the two types cannot match.

After matching the base lifts, try the permutations of ordinary
orbits and the specified matching of marked orbits. The level of
each image is forced by the absolute height of its vertex generator
or, at a marked vertex, of $f_i$, since levels scale by $q$.
The signed height fixes the sign at that level. At each named
factor record the local conjugacy classes of the images of all
its cyclic vertex generators. They have finitely many possibilities
by height. Compute the joint weights for each choice with the
extra signed vertical markings. This uses the unimodular algorithm
of Section~\ref{solv}, or Theorem~\ref{main} and the elementary conventions
above. These choices fix the image of every local vertical class.
Require transport of the endpoint subgroups of every edge along
the joining path in the other tree, in both directions. Only
finitely many paths modulo the deck group are needed. Passing
to powers and concatenating gives the entire transport relation. To perform the inverse test at a
named vertex, enumerate the finitely many local source classes
of the required absolute height and apply the recorded generator
images. Local conjugacy detects the unique inverse class. At a
fixed height the sign is prescribed by $\epsilon$. The two tests
also preserve root degrees. Indeed a root of a vertical is vertical,
and a root of degree $n$ can be found precisely when transport
reaches a local class of an $n$th power. In the combined description
include the corresponding test in $A$.

\smallskip
\noindent\emph{Transport and slides.}
Use the chosen equivariant bijection to identify the vertex sets
of the two covers. At each vertex identify the local conjugacy
classes by the chosen local isomorphism, taking account of the
common sign $\epsilon$. For a positive rational $s$ and an edge
$f$ of absolute height $d$, a traversal at height $s$ requires
\[
                s/d\in\mathbb N_{>0},\qquad
  [L_v]_v=[\gp{\iota_{f,v}(z_f)^{s/d}}]_v
                  \quad\text{at each end }v .
\]
Here $z_f$ generates the edge group, $\iota_{f,v}$ is the
incidence map, and $[L_v]_v$ is the prescribed local conjugacy
class of cyclic subgroups. Consecutive traversals must use the
same class at a common vertex. In particular, sliding an end of
an edge of height $s$ over $f$ is legitimate when its attaching
class agrees with the displayed class there and the two edge
orbits are distinct. Local conjugation gives the requisite
inclusion and the new end has the displayed class at the other
vertex. The slide and its inverse preserve transport at every
height, since a traversal of the old edge can be replaced by
a traversal of the new one and of the pivot, using powers.
Thus the two transport tests remain valid after each slide.

The main component is the nonmobile component containing the line,
or the singleton $A$ in the combined description. On both sides
slide the inward end of each mobile branch edge towards the line
or $A$ until it reaches it. Its attaching class travels along this path,
since a class with unbounded root degrees reaches the decreasing
ray or $A$.
The intervening branch edges are in different orbits from the
moving edge. Perform the slides equivariantly. Each remaining
component outside the main one now has a single attaching edge.

\smallskip
\noindent\emph{Exchange of nonmobile edges.}
Select an unmatched nonmobile target edge $e'$ of height $s$,
with endpoints $u,v$. The inverse transport test gives the path
$P=[u,v]$ in the current source tree, carrying the prescribed
classes of $e'$ at height $s$. Every edge of $P$ is nonmobile,
since a power of an element with unbounded root degrees also has
unbounded root degrees. Replace each edge $f$ of $P$ by the
target path supplied by the forward test at its own height $d_f$.
The resulting walk from $u$ to $v$ crosses $e'$. Thus for at
least one $e$ of $P$ we have
\[
                  s/d_e\in\mathbb N_{>0},\qquad
                  d_e/s\in\mathbb N_{>0},\qquad d_e=s.
\]
An already matched edge has its matched edge as target path,
so $e$ is unmatched. At both ends of $e$ the transported classes
on $P$ are now the classes of its full edge group. This equality
allows us to move the two ends of $e$ outwards along the two
parts of $P\setminus\mathring e$, obtaining exactly the attaching
classes of $e'$.

To see that these slides descend, let $T$ denote the deck
transformation increasing absolute heights by $q$. No other
translate of $e$ can appear on $P$. A higher copy has height
greater than $s$. If $T^{-k}e$ appears for $k>0$, then
$N=q^k=s/d_{T^{-k}e}$ is an integer greater than one.
Let $t$ induce $T$ and let $x$ generate the stabilizer of a lift
of $e$. Transport along the intervening path gives
\[
             x\sim_K (t^{-k}xt^k)^{\pm N},
\]
where $\sim_K$ denotes conjugacy by an element of $K$ and the sign
is determined by signed heights. Since $K$ is normal, conjugating
by successive powers of $t^{-k}$ and composing the resulting
relations gives a root of $x$ of degree $N^j$ for every $j$.
This contradicts nonmobility. Thus no pivot belongs to the moving orbit.
All translates of a slide can be performed together, and no
previously matched edge is changed. There are finitely many
target edge orbits. Once they are matched, an extra nonmobile
source edge would have its endpoints connected by matched edges
in their common nonmobile component, contradicting the tree
property.

\smallskip
\noindent\emph{The mobile attachments.}
In a component outside the main one, the height of the attaching
edge is the least absolute height of a class with unbounded root
degrees. Indeed every such class must cross that edge, and its
generator already has unbounded root degrees. Hence corresponding
attachments have equal height. At this height all classes with unbounded
root degrees belong to a single transport component. The two outside attaching
classes therefore correspond along the path joining their vertices
inside the matched component, and the same holds for the main
ends. Slide along these internal paths. They use only nonmobile
pivots. At $A$ the path is empty.

In the combined case the identification $x\mapsto\epsilon x$ in
the rational height coordinate intertwines multiplication by $Q$
and extends to $A\rtimes_Q\Z$ by $t\mapsto t'$. A level offset $k$
of a branch is realized by conjugation by $(t')^k$ at its central
incidence. In either description the signed heights give the same
sign at both ends of each lifted edge. The local conjugacies give
independent incidence corrections. The resulting isomorphism of
graphs of groups, composed with the slide isomorphisms, realizes
the local comparisons with their joint weights. Finally test the
vertical tuples on the recorded images by ambient vertical
conjugacy, using Lemma~\ref{vert}. This proves sufficiency, and
the intrinsic tests above give necessity.
\end{proof}

\begin{example}[A divisibility test at a loop]
In $G=\BS(2,6)=\gp{c,t\mid tc^2t^{-1}=c^6}$ put $a=t^{-1}c^3t$.
Then $a^2=c^2$, and adjoining $a$ and eliminating the original
relation gives
\[
        P=\gp{a,c\mid a^2=c^2},
        \qquad G=\gp{P,t\mid tat^{-1}=c^3}.
\]
In the cyclic graph with vertex generators $a,c$ and edge labels
$(2,2)$ and $(1,3)$, collapsing the latter edge gives the original
loop, whereas collapsing the former gives $P$. Mark the tuple
$(a,c)$. The absolute heights of $a$ and $c$ agree.

At the $c^3$-end of the loop a generator crosses to the class of
$a$ in the next copy of $P$. To continue down one more level one
would need the class of $a^3$ there to equal that of $c^3$,
since the ratio of successive edge heights is three. The two
elements project to nonconjugate reflections in
$P/\gp{a^2}\simeq C_2*C_2$. Thus the required local conjugacy
fails even though the divisibility test succeeds.

Indeed $c^3$ fixes only the vertex with group $\gp c$ in the
original tree, since neither $2$ nor $6$ divides $3$. Any root
preserves that vertex and has degree at most three. The same holds
for $a$, which is conjugate to $c^3$. For the square, however, the relation
gives
\[
               a^2=c^2=(t^{-n}c^2t^n)^{3^n}\qquad(n\ge1).
\]
Hence testing a higher power could give a different answer to the
question of unbounded root degrees.
\end{example}

\section{Rigidity from exact relative data}\label{rigid}

Recall that the elementary JSJ tree of cylinders of a one-ended
relatively hyperbolic group is bipartite. We call the vertices
with maximal elementary stabilizers \emph{black vertices} and
those with non-elementary stabilizers \emph{white vertices}.
The construction of this tree and its augmentation are described
in Section~\ref{outer}. 

We adapt the effective rigidity argument of the preprint
\cite{ER} to the white vertex groups of the tree of cylinders.
The input in that preprint includes an ordinary finite presentation.
Here the presentation is finite relative to the incident subgroups,
whose relations are accessible through a word algorithm. We give
the full proof for this input, including a finite test for the
isoperimetric bound used to construct the cusped space. The
resulting lists consist of assignments on generators. Section~\ref{outer}
explains how to check the relations of the incident subgroups.

All groups here are torsion-free. Elementary subgroups are the cyclic
subgroups, including the trivial group, and the subgroups of conjugates
of peripherals. Rigidity means the absence of a nontrivial elementary
splitting relative to the peripherals.
\begin{theorem}\label{02:thm:step4check}
Let $W$ be a torsion-free, non-elementary group hyperbolic
relative to a finite family $\mathcal P=(P_i)$ of finitely
generated infinite proper subgroups, one representative per
maximal parabolic class. The family may be empty. Suppose we are given
\[
                   W=\gp{X,P_1,\ldots,P_s\mid\mathcal R}
\]
as a finite relative presentation, with the $P_i$ embedded,
finite generating tuples $S_i$ for them, all peripheral letters
specified as words on these tuples, and a word algorithm on
the combined finite generating set. The following operations
are uniform in these data.
\begin{enumerate}
\item Decide membership in each $P_i$ with expression of members,
decide type and peripheral class, and solve simultaneous conjugacy
when the source tuple generates a subgroup containing a
loxodromic element.
\item Positively certify ordinary rigidity, meaning absence of
a nontrivial splitting relative to $\mathcal P$ over a cyclic
or parabolic subgroup, including the trivial group.
\item From a rigid source and a target with the same type of
input, compute a bound in the ordinary target word metric
for the generator images of all relative isomorphisms up to
postcomposition by an inner automorphism. With two rigid
inputs this gives finite lists of word assignments in both
directions, containing every relative isomorphism and its
inverse up to separate conjugacies.
\end{enumerate}
The lists are allowed to contain assignments failing some of
the relations. We will check these assignments using the black vertices.
\end{theorem}

\subsection{A finite certificate for linear filling}

Write DG for Dahmani and Guirardel \cite{01:DGp}. Their \S1.2 starts with an ordinary
finite presentation. We use their diagram argument at the
exact tables directly.

Enlarge the ordinary alphabet to contain all $S_i$. Replace
peripheral letters of $\mathcal R$ by words in the ordinary
copies, add bigons identifying the generators of $S_i$ with
their peripheral copies, and triangulate the finite ordinary
relators by adjoining prefix generators. Keep the original
expressions for the new generators. Identities and duplicates
can be eliminated using the word algorithm. Denote the resulting
finite symmetric ordinary alphabet by $A$. To these finite
relations add, on a disjoint alphabet for each $P_i$, its
multiplication table, with relators of length at most three.
We can omit identity letters, using the empty word, and use
inverse edges for inverse letters. Call this triangular
presentation $\mathcal X$. It presents $W$ by elimination of
the added generators. The word algorithm and injectivity give
the full tables on any finite collection of peripheral letters
and the balls of any finite radius in $S_i$. The complexity of
an ordinary letter is one, and that of a table letter is its
length in $S_i$. Write $\|w\|_1$ for the sum of these
complexities and $|w|$ for the number of letters. We take
one orientation for each inverse pair of generators. After
cyclic reduction and deletion of empty words the relators
have lengths two or three, since no letter represents the
identity.

\begin{lemma}\label{02:step4area}
One can compute an integer $K$ such that every null word $w$
over $\mathcal X$ has area at most $K|w|$, counting all faces
including table faces.
\end{lemma}
\begin{proof}
A cluster consists of a maximal edge-connected family of table
faces from one alphabet. On an interior edge of its frontier
the neighbouring face is an identifying bigon. In particular
the edge has complexity one. We will use the following two
facts from the proof of DG, Lemmas~2.2--2.6.

First, among diagrams minimizing area and then the number of
non-table faces, the clusters have no holes. A hole boundary
in one table reads a word trivial in $W$ and hence in the
corresponding $P_i$ by injectivity. Its disc can be relabelled
entirely in that table without increasing area. For instance,
assign group coordinates in $P_i$ around the boundary using
partial products, extend them to the interior vertices, and
label edges by differences. Degenerate edges may be collapsed.
This removes a non-table face, a contradiction. As usual one
separates corners at cut vertices when reading disc boundaries.
A cluster of perimeter $p$ can now be filled by a fan of
partial products with at most $p-2$ triangles for $p\ge2$.
The old area is at least $p-2$, by counting sides and using
edge connectivity. Trivial bigons freely cancel. Thus one may
use these fillings in a minimum diagram.

Second, if the minimum area is at most $a$, there is a filling
of that area with every letter of complexity at most
\[
                              3a+\|w\|_1 .
\]
Indeed a fan label has length bounded by the total complexity
on its cluster frontier. Interior frontier edges cost one and
there are at most $3a$ such sides. The rest occur on the
boundary. Edges outside the faces are also boundary edges.
It follows that area at most $a$ is decidable. Enumerate
planar diagrams with at most $a$ faces over the indicated
finite balls and with boundary $w$. The number of edges is
at most $3a+|w|$, including any edges traversed twice on the
boundary.

For clarity we derive a certificate using bounds on the
\emph{boundary} only. Take $K$ an integer square at least
$10^6$. Test every null word satisfying
\[
                |w|\le144000\sqrt K,\qquad
                \max\{\text{letter complexities of }w\}\le720K
\]
for area at most $\sqrt K\,|w|/600$, using the integer part.
These are finite tests.

If the desired linear bound $K$ fails, Papasoglu's theorem in
the form of DG, Theorem~1.1, applies to an arbitrary triangular
presentation, including one with infinitely many letters.
It gives a minimum diagram of area $a$ and perimeter $p$
with $K/2\le a\le240K$ and $a>p^2/(2\cdot10^4)$. In particular
\[
               \frac{a}{p}>\sqrt{\frac{a}{2\cdot10^4}}
                             \ \ge\ \frac{\sqrt K}{200}.
\]
Minimize the non-table count second. Discard edges outside
faces and split at cut vertices, keeping a disc with the
same strict lower bound on the ratio of area to perimeter.
Such a piece exists by additivity of area and because the sum
of the new perimeters is at most the old perimeter. Its area and
perimeter can only decrease,
and its filling is still minimal in both senses. Continue
to denote them by $a,p$. In particular $p<48000\sqrt K$.

Use the cutting operation of DG, \S\S2.4--2.5, as follows.
Separate the clusters with two or more exterior edges from
the remaining pieces. On the boundary of such a cluster
replace each nonempty interior arc between consecutive
exterior edges by one chord labelled by its product in the
table. Use the inverse chord on the adjacent piece, taking
an empty interval for a trivial product. The arcs are read
along the frontier, separating any contacts at a vertex.
There are at most $p$ of them, since each is followed by an
exterior edge of its cluster. Cutting along these arcs gives
the usual tree of pieces of DG, Lemma~2.8. Equivalently,
draw the arcs just inside their respective cluster discs
between the exterior edges. They are disjoint cuts joining
boundary points, with common endpoints separated into
corners. Thus the compressed boundaries can be filled
separately and reassembled along paired chords. Their
perimeters sum to at most $3p$. Only this planar part of
the cutting argument is used.

Each compressed cluster polygon fills at cost at most its
perimeter. Every other compressed boundary has letters of
complexity at most $3a$. Indeed a chord is a product along
at most $3a$ interior sides of complexity one. An exterior
table edge still present belongs either to an identification
or to a cluster with only that one exterior edge. In the
latter case it equals the inverse product along the other
sides, also of complexity one each. All the piece boundaries
are null by construction. If every remaining boundary passed
our test, the original filling would cost at most
$3p\sqrt K/600$, since $\sqrt K/600\ge1$. This contradicts
the strict ratio. This proves the certificate without a
bound on the areas of the newly cut pieces.

Finally, a linear constant exists. Relative hyperbolicity
gives a linear bound on the number of non-table faces for
this finite relative presentation, counting identifying
bigons among the finite relations (Osin \cite{Osin},
Theorem~2.34 and the relative Dehn function criterion).
To see the passage to total area, first minimize the
non-table count $b$ and then the total area. The same
hole argument applies. The sum of the cluster perimeters
is at most $3b+|w|$, so fan fillings give area at most
$4b+|w|$. Therefore increasing the squares $K$ terminates,
since eventually $\sqrt K/600$ exceeds a valid linear
constant.
\end{proof}

\subsection{Metric data and the finite conjugacy tests}

\begin{proof}[Proof of Theorem~\ref{02:thm:step4check}, part (1)]
If an ordinary word $u$ represents $a\in P_i\setminus\{1\}$,
consider the boundary $u a^{-1}$, with just the last letter
in the separate copy. That edge belongs to a face since
there is no second table occurrence to give a free return.
It either occurs in an identifying bigon or is the sole
exterior edge of its cluster. The preceding argument bounds
$|a|_{S_i}$ by $6K(|u|+1)$. This gives the membership test
and computes $A\cap P_i$.

We give the metric estimates of \cite[\S\S2--3]{ER} with constants
obtained from the preceding certificate. Use the cusped graph $X_W$ with base alphabet $A$ and
combinatorial horoballs on the left peripheral cosets.
In the coned-off complex compress a passage through a cone
vertex to the corresponding table letter. On expanding a
filling, a table triangle maps into a cone star and costs
nothing, an identifying bigon uses a cone triangle, and an
ordinary face is already present. This gives coned-off
linear constant $K$. Groves and Manning \cite{GM},
Definition~2.47, Theorem~3.24 and Proposition~2.23,
apply to finite relative presentations. They give a cusped
linear constant $3K(2K+1)$ and a computable hyperbolicity
constant, since the face lengths are bounded by five.
Use an integer four-point error $\delta\ge1$ for the
geodesic metric graph, increasing the calculated constant
to at least $100$ times one plus the calculated thin-triangle constant. With no peripherals use the ordinary
complex directly.

A vertex at depth $j>0$ is specified by its group coordinate,
the peripheral index and $j$. Horizontal neighbours use
the ball of radius $2^j$ in the induced base generators
$A\cap P_i$. Hence the graph is effectively locally finite.
The word algorithm and breadth first search compute vertex
distances. A path of length $L$ from a vertex of depth $j$
changes its group coordinate by ordinary $A$-distance at most
\begin{equation}\label{02:step4metric}
                              L\,2^{j+L}.
\end{equation}

For an isometry $v$ write $\ell_\infty(v)$ for its stable
length on $X_W$. If $a_i=d(z,v^i z)$, four-point comparison
at $z,v^{i-1}z,v^iz,v^{i+1}z$ gives
\[
                       a_2-a_1\le\ell_\infty(v)+\delta .
\]
Indeed if $a_2-a_1>\delta$, induction gives
$a_{i+1}-a_i\ge a_2-a_1-\delta$. Thus for a group element $v$
the positive test $d(o,v^{2n}o)-d(o,v^no)>\delta$, for
some $n>0$, detects exactly positive stable length, which
is loxodromicity. Indeed the test difference divided by $n$
converges to $\ell_\infty(v)$, loxodromic orbits are
quasi-isometrically embedded and powers of a parabolic have
paths at logarithmic depth in a horoball. Here $o$ is the
identity vertex. For the subgroup properties used below see
Guirardel and Levitt \cite{01:OuterGL}, \S3.1 and Groves
and Manning \cite{GMe},
Theorem~2.8 and Proposition~2.9.
On a nontrivial tuple search for such a word in its entries
in parallel with a conjugation of the tuple into one peripheral.
The subgroup alternative for relatively hyperbolic groups
makes the search exhaustive. For a nontrivial parabolic
tuple malnormality identifies the peripheral class. Triviality
is tested first.

We record the metric estimate used both here and for the
image bound. Put
\[
 E_{x,y}(v,w)=\max_{\substack{z=x,y\\u=v,w}} d(z,uz).
\]
There is a computable integer $C\ge6$ such that
\begin{equation}\label{02:step4sep}
       d(x,y)\le C E_{x,y}(v,w)
       \quad\text{if $v$ is loxodromic and $[v,w]\ne1$.}
\end{equation}
For completeness, let $D=d(x,y)>16r$, where both $v,w$
move $x,y$ by at most $r$, and let $p$ be a midpoint.
Write $A_1\sim_b A_2$ for $|A_1-A_2|\le b$. For $u=v$
and $z=p,wp$ the four-point condition gives
\[
 d(u^{-1}x,z)\sim_\delta d(x,z)+d(u^{-1}x,y)-D .
\]
Indeed the remaining sum $d(u^{-1}x,x)+d(y,z)$ is at
most $D/2+2r$, and the two compared sums are at least
$3D/2-2r$. Applying the formula twice gives
\[
 d(x,vwp)\sim_{2\delta}D/2+d(x,vy)+d(x,wy)-2D .
\]
Thus $vwp,wvp$ differ in distance from $x$ by at most
$4\delta$. For $u=vw,wv$ apply the midpoint formula at
both ends with displacement bound $2r$. The four-point
inequality gives $d(x,uy)+d(y,ux)\le2D+\delta$, hence
$d(x,up)+d(y,up)\le D+3\delta$. Applying four-point
comparison to $x,y,vwp,wvp$ gives $d(vwp,wvp)\le8\delta$.
Applying this to the inverse elements and translating gives
$d(p,[v,w]p)\le8\delta$, with $[v,w]=vwv^{-1}w^{-1}$.

Take $R_0=8\delta+2$, $B_0=(2|A|+1)^{R_0 2^{2R_0}}$
and $C=16(B_0+3)$. If \eqref{02:step4sep} fails, apply the
midpoint estimate to $(v^j,w)$ for $1\le j\le B_0+1$
and to $(v,vwv^{-1})$. Their commutators move a nearest
vertex to $p$ by at most $R_0$. The first $B_0+1$ are
distinct since a nonzero power of a loxodromic has the
same cyclic centralizer. At depth at most $R_0$, conjugating
the vertex coordinate to the identity contradicts the
ball bound \eqref{02:step4metric}. At greater depth all these
elements preserve the same horoball. It would contain in
its stabilizer both $[v,w]\ne1$ and $v[v,w]v^{-1}$.
Malnormality would make $v$ parabolic. This proves
\eqref{02:step4sep}.

For simultaneous conjugacy we use the argument of
\cite[Lemma~6.1]{ER}. Find a loxodromic word $v$ of
the source tuple and require the corresponding target word
$v'$ to be loxodromic. If some entry $w$ fails to commute
with $v$, apply \eqref{02:step4sep} at $o,u^{-1}o$ for a
putative conjugator $u$. The four displacements are known
from the two tuples. This bounds $d(o,u^{-1}o)$ and hence
the ordinary word length by \eqref{02:step4metric}.
Otherwise choose $n$ by the preceding positive test with
$4\delta$ in place of $\delta$, so $a=v^n$ has stable
length greater than $3\delta$. Put
$r=\max\{d(o,ao),d(o,(v')^no)\}$. Minimize
$D=d(x,y)$ for $x=o,y=u^{-1}o$ among conjugators.
Right multiplication by powers of $v$ is allowed, so
$d(x,ay),d(y,ax)\ge D$. If $D>16r$, their sum is at most
$2D+\delta$. The midpoint formula at both ends now gives
$d(x,ap),d(y,ap)\le D/2+2\delta$. Four-point comparison
would give $d(p,ap)\le3\delta$, a contradiction.
Thus $D\le16r$, giving the required finite test.
Applied to $(v),(v)$ separately in each coset of
$\gp v$ in $C_W(v)$ this also gives a finite list of
representatives covering the centralizer.
Membership in $\gp v$ is decidable since the same power
test yields a positive lower bound for $\ell_\infty(v)$.
\end{proof}

\subsection{The splitting implication and the image bound}

\begin{proof}[Proof of Theorem~\ref{02:thm:step4check}, parts (2) and (3)]

We use the finite systems of \cite[\S4]{ER} for ordinary
rigidity. We include the limiting argument and the proofs of
the rigidity test and generator bound, adapting
\cite[Proposition~4.1 and Theorems~5.1 and~8.1]{ER}.

Let $\mathcal U$ contain each generator of
each $P_i$ and each product of two distinct entries of the
same tuple, taken in order. Enumerate
\[
  \mathcal L=\{(v,w): v\text{ is loxodromic},\ [v,w]\ne1\}.
\]
This is effective by part (1). Choose integers $C\ge6$ and
$\Delta\ge1$. Form terms from a symbol $p$ by applications
of words and a binary operation $\mu$, with bounds
\[
 b(p)=0,\quad b(ga)=|g|+b(a),\quad
 b(\mu(a,c))=2(b(a)+b(c))+1 .
\]
Here $g$ is a written word on $A$. Give the variable $D(a,c)$
the interval $[0,b(a)+b(c)]$. Write
\[
 F(a)=\max_{s\in A}D(a,sa),\qquad
 E(a,c;v,w)=\max_{\substack{z=a,c\\ u=v,w}}D(z,uz).
\]
Always impose $F(p)=1$. At stage $n\ge1$ impose the first $n$
instances of a fixed effective enumeration of the following
requirements, using the current error terms.
\begin{enumerate}
\item[(i)] $D$ is a pseudometric and the words act isometrically
modulo distance zero. Thus $D(ga,gc)=D(a,c)$,
$D(1a,a)=D(g(ha),(gh)a)=0$, and $D(ga,g'a)=0$
when $g=g'$ in $W$.
\item[(ii)] The four-point inequality has additive error $\Delta/n$.
For a midpoint term $m=\mu(a,c)$ additionally require
\[
          \max\{D(a,m),D(c,m)\}\le D(a,c)/2+1/n .
\]
\item[(iii)] $F(a)\ge1$ for each term.
\item[(iv)] $D(a,u^2a)\le D(a,ua)+\Delta/n$ for $u\in\mathcal U$.
\item[(v)] $D(a,c)\le C E(a,c;v,w)$ for $(v,w)\in\mathcal L$.
\end{enumerate}
Choose a maximizing entry of each maximum and impose the
inequalities witnessing its choice. This reduces the finite
test to finitely many rational linear feasibility tests.

If all stages are feasible, extend each solution arbitrarily
in the unused compact intervals. Diagonal selection gives a
coordinatewise limit satisfying every condition with zero error.
After quotienting by zero distance and taking the completion
we have an isometric action on a real tree. Indeed, for pairs
of endpoints at corresponding distances at most $\epsilon$,
their midpoints are at distance at most $2\epsilon$ by the
four-point inequality applied to one pair and both midpoints.
Thus midpoints extend to the completion. Dyadic subdivision
makes the completion geodesic and the zero-error four-point
condition makes it a real tree.

By (iii) and continuity there is no global fixed point.
By (iv) no $u\in\mathcal U$ can translate, as is seen on
its axis. The product test for elliptic isometries of trees
and the finite intersection property for pairwise intersecting
subtrees imply that each $P_i$ fixes a point. The pointwise
stabilizer of a nondegenerate arc is elementary. Otherwise it
contains a loxodromic $v$ and an element $w$ outside its cyclic
centralizer, contradicting (v) at the endpoints by continuity.
One can restrict to the minimal invariant subtree. Some element
translates by finite generation and the same product test,
and one takes the convex hull of the axes. Ellipticity of each
$u\in\mathcal U$ persists because the midpoint of $[x,ux]$
is fixed by $u$ when $u$ is elliptic. Apply the product test
again in this subtree.

Apply Guirardel and Levitt \cite[Corollary~9.10]{01:OuterGL}
with the additional relative family empty. This gives a nontrivial
elementary splitting relative to $\mathcal P$. The hypotheses
here are relative hyperbolicity over finitely generated proper
subgroups, a nontrivial tree action relative to them, and
elementary arc stabilizers. Their underlying Theorem~9.9 allows
finite presentation \emph{relative} to the elliptic family.
In particular the use of the Rips machine at this point does
not impose an ordinary finite presentation on $W$ or on any
$P_i$. The alternative assertion in their Theorem~9.14 about
maximal virtually cyclic groups is unnecessary here.

Conversely suppose there is a nontrivial elementary splitting
relative to $\mathcal P$. Use its minimal simplicial tree
without inversions, retaining one orbit of elementary edges
and collapsing any others. A fixed vertex after collapse would
give a proper invariant subtree beforehand. With edges of length
one the maximum generator displacement attains a positive
minimum. On an edge each displacement is constant or affine
of slope $\pm2$ with integral endpoint values, so the minimum
of their maximum there is half-integral. Discreteness gives
attainment globally. Rescale to minimum one.

We verify (v) on this tree with $C=6$. Set $D=d(x,y)$,
$r=E_{x,y}(v,w)$ and suppose $D>6r$. Identify $[x,y]$
with $[0,D]$ and let $I_j=(jr,D-jr)$. Each of $v^{\pm1},w^{\pm1}$
acts on $I_1$ as addition of an offset of size at most $r$.
Indeed for such an isometry $u$ the projections of $ux,uy$
onto the segment occur in order within $r$ of the respective
ends. The offset is
$d(x,\pi(ux))-d(ux,\pi(ux))$ for the projection $\pi$.
Thus $v^{-1}w^{-1}$ and $w^{-1}v^{-1}$ agree on $I_2$, so
$c=[v,w]$ fixes $I_2$ pointwise. Both $c$ and $vcv^{-1}$
fix a nondegenerate subarc of $I_3$. Its stabilizer is
elementary, being contained in an edge stabilizer.
In a torsion-free relatively hyperbolic group each nontrivial
element lies in a unique maximal elementary subgroup, which
is malnormal. Hence the maximal elementary group $M$ of $c$
is normalized by $v$, and $v\in M$. As $v$ is loxodromic,
$M$ is cyclic. Now $wvw^{-1}=c^{-1}v\in M$ gives $w\in M$,
a contradiction.

Take $p$ at a minimum and use actual midpoints. The interval
bounds follow by induction from the triangle inequality.
Ellipticity of $u\in\mathcal U$ gives $d(a,u^2a)\le d(a,ua)$
because its fixed set is contained in that of its square.
Thus every stage is feasible with $C=6,\Delta=1$. The
procedure stopping at the first infeasible stage with these
parameters positively certifies exactly rigidity.

Finally suppose the source is rigid. Use instead the target
constant $C'$ of \eqref{02:step4sep} for $C$ and its four-point
error $\delta'$ for $\Delta$. An infeasible stage $n$ still
exists by the splitting implication. For a relative isomorphism
$f$ define the positive integer
\[
       L=\min_{z\in V(X_{W'})}\max_{s\in A} d(z,f(s)z).
\]
The action on vertices is free. If $L\ge n$, take a minimizing
vertex for $p$, let the words act through $f$, choose nearest
vertices to midpoints, and divide all distances by $L$. The
interval bounds hold inductively with rounding error at most
$1/(2L)$. Conditions (i)--(iii) hold by construction, including
the minimum condition at every rounded vertex. Condition (iv)
follows from the stable length inequality since the images of
the peripheral words have stable length zero. Condition (v)
follows from \eqref{02:step4sep}, as relative isomorphisms
preserve loxodromicity. This contradicts infeasibility.
Consequently $L<n$.

A minimizing vertex has depth $j\le L$, since otherwise every
generator image preserves its horoball. Translating its group
coordinate to the identity and using \eqref{02:step4metric} gives
the ordinary target bound $L2^{j+L}\le n2^{2n}$. Multiply
by the maximum of one and the lengths of the expressions for
the target alphabet in its original generators. The original
source generators are among the ordinary letters up to
identities and duplicates. Enumerating the resulting word
balls gives the asserted lists. The same bound works for any
embedding preserving parabolic and loxodromic types.
\end{proof}

\section{Comparison at the augmented tree of cylinders}\label{outer}
For two groups $P,P'$ with finite lists of tuples
$(U_i)_{i=1}^m,(U'_i)_{i=1}^m$ of matching lengths, the comparison
required at a peripheral is to decide whether
\[
 \exists\,\alpha:P\xrightarrow{\sim} P',\qquad
 \exists\, c_1,\ldots,c_m\in P',\qquad
                  c_i\alpha(U_i)c_i^{-1}=U'_i \quad(1\le i\le m).
\]
Conjugation is entrywise. Empty lists give ordinary isomorphism.
We refer to this as comparison with tuples.

\begin{theorem}\label{01:thm:outer}
Relative isomorphism of torsion-free
one-ended non-elementary relatively hyperbolic groups with noncyclic
peripherals reduces to finitely many comparisons with tuples in the
peripherals. The input consists of finite presentations, word
algorithms and generating tuples for a finite list of representatives
of the peripheral conjugacy classes. A specified matching of these
classes may be required. No assumption about residual finiteness,
effective coherence or a generation algorithm for subgroups of the
peripherals is needed.
\end{theorem}
We will repeatedly use the following consequence. Given a tuple
with a nonidentity entry, one can check if it can be conjugated into
a specified peripheral $E_i$ and give its entries there. Test the
type and peripheral class of one nonidentity entry, finding a
conjugator by enumeration in the positive case. By malnormality
every other such conjugator differs on the left by an element of
$E_i$. Thus it suffices to test membership of all the other entries
with this conjugator. The result is determined up to simultaneous
conjugation in $E_i$.

\subsection{Recording all peripheral vertices}

We recall the elementary JSJ tree of cylinders of a one-ended
relatively hyperbolic pair $(G,\mathcal P)$, using
\cite[Corollary~9.20]{01:GL} and
\cite[\S3, in particular Lemmas~3.7--3.8]{01:OuterGL}.
The tree $J$ is universally compatible. Its edge and vertex
stabilizers are finitely generated. It is bipartite, with maximal
elementary black stabilizers and non-elementary white stabilizers.
Edges have infinite stabilizer. The black vertices correspond
to distinct actual maximal elementary groups. A peripheral absent
among the black vertices fixes a unique white vertex. Add a black
leaf there for this peripheral, with edge group the whole peripheral,
doing this equivariantly for all such subgroups. Denote the result
by $J^+$. This convention also works for a one-point $J$.

At a white vertex the incident subgroups, one per orbit under the
vertex group, now form its entire augmented peripheral structure.
It is hyperbolic relative to this list. The white pair is either
rigid or a compact hyperbolic surface group with its full list of
boundary groups. We count the rigid pair of pants as a surface.
These statements follow from the cited JSJ structure, or
\cite[Propositions~2.23 and~3.6]{01:DT}. Torsion-freeness
eliminates orbifold singularities and finite fibers.

\begin{lemma}\label{01:lem:outer-tree}
The tree $J^+$ can be found from the input of
Theorem~\ref{01:thm:outer}, giving ordinary presentations for black
vertices, generating tuples of edge groups in them, finite relative
presentations at white vertices, all attaching words and both changes
of generators for the total group.
\end{lemma}

\begin{proof}
We spell out the recognition criterion, following
\cite[\S3.2]{01:DT}. Consider cocompact bipartite trees $T$ with
the following properties.
\begin{enumerate}
\item The black stabilizers are all the peripherals and possibly
some maximal loxodromic cyclic groups, with no repetition as actual
subgroups. All edge groups are infinite. White stabilizers are
non-elementary.
\item Each white group with its incident groups is rigid or a
surface pair as above.
\item Every loxodromic black vertex has valence at least two in
the tree. If it has valence two, its two neighbours are not both
surface vertices.
\end{enumerate}
For the last condition valence is the sum of the indices of the
edge images in the black group over the incident quotient edges.
In particular a single edge of index two has to be considered.

The tree $J^+$ satisfies these conditions. In the last condition
two index-one attachments would glue surface boundary circles,
possibly of the same surface, and a single index-two attachment
would add a M\"obius band. In either case the resulting compact
hyperbolic surface has an essential interior seam or one-sided
core. An essential simple closed geodesic crossing it exists by
\cite[Lemma~5.11]{01:GL}. Cutting along that geodesic relative
to the other boundary components extends to a splitting of $G$
in which the old edge group is nonelliptic. This contradicts
universal ellipticity of the edges of $J$.

Here is a verification of sufficiency in the torsion-free case.
Abstractly delete all black leaves from $T$. They are parabolic
and their full groups remain recorded at the white vertices.
No new leaves arise at white vertices since each incident edge
group is proper there and has infinite index by non-elementarity.
The remaining tree $T_0$ is minimal, possibly a point. This deletion
is only for the proof and never requires a test of surjectivity onto
a parabolic group. Both $T_0$ and $J$ are their own trees of cylinders
when nontrivial. Indeed the edges belonging to one maximal elementary
group form the star of the corresponding black vertex.

All edge stabilizers of $T_0$ are elliptic in $J$ by compatibility,
using the unique lift of an uncollapsed edge in a common refinement.
Hence every rigid white group of $T$ is elliptic in $J$. In restricting
an elementary action to such a white group, intersections with
parabolics are carried by its incident groups. To see this, follow
the path to the black vertex of the parabolic. The same observation
holds for $J^+$. If a surface vertex of $T$ acted nontrivially on
$J$, its minimal action would be dual to disjoint essential curves,
up to subdivision, by \cite[Proposition~5.4 and Remark~5.5]{01:GL}.
Indeed the boundary groups are elliptic and the edge intersections
are cyclic or trivial. A crossing curve as above gives a relative
elementary splitting of $G$ in which a subgroup of a $J$-edge
group is nonelliptic. This is impossible. Black groups of $T$ are
elliptic in $J$ as well, by relativity or finite index over an
incident cyclic group.

Conversely, rigid white groups of $J$ are universally elliptic.
Suppose a surface group $Q=G_q$ of $J$ acts nontrivially on $T_0$.
Its minimal tree is again dual to essential curves up to subdivision.
Take a black vertex $b$ on a cut between two noncyclic piece
stabilizers in this tree, including the midpoint of a one-sided cut.
The cut subgroup is loxodromic in $G$, since the intersections of
$Q$ with parabolics are boundary subgroups or subgroups thereof.
Every nonzero power of its generator fixes just $q$ in $J$, since
no such power is carried by a boundary. Thus $G_b$ is cyclic and
contained in $Q$ by uniqueness of this fixed vertex.

Every white neighbour $w$ of $b$ in $T_0$ has $G_w\le Q$. Indeed
$G_w$ fixes a vertex of $J$ by the preceding paragraph, and
$G_w\cap G_b$ contains a nonzero power of the cut element.
The vertex $w$ lies in the minimal $Q$-tree, since otherwise its
non-elementary group fixes an edge towards that tree. It is a
surface piece vertex there, as all other vertices in the dual
tree have cyclic stabilizers. It follows that $b$ has valence
two in $T_0$, hence also in $T$.

For clarity, each such $G_w$ is a surface pair with its given
markings. An incident group from a black vertex of $T$ intersects
$Q$ in a boundary direction of $Q$ or in an interior direction.
In the latter case it is cyclic and the same unique-fixed-vertex
argument puts the whole adjacent black group and all its white
neighbours in $Q$. Thus that edge is on the dual tree and gives
a cut boundary. In the former case the boundary subgroup of $Q$
is elliptic in the dual tree and fixes its corresponding piece
vertex, since no cut is parallel to that boundary. Its intersection
with $G_w$, if nontrivial, is the full boundary group there.
Incident groups in $G_w$ are maximal elementary in $G_w$, being
intersections with the adjacent maximal elementary stabilizers.
Consequently the markings consist of distinct full boundary groups
of the piece. None is omitted. Omitting a boundary of a hyperbolic
surface with boundary gives a free basis containing generators of
all the remaining boundary groups, contrary to relative free
indecomposability of $G_w$. This proves that both neighbours of
$b$ are surface vertices, contradicting condition (3).

All black vertices of $J$ are elliptic on $T_0$ by the same
finite-index or parabolic argument. Hence the two minimal trees
have the same elliptic subgroups and their trees of cylinders are
isomorphic by \cite[\S7]{01:GL}. Restoring the missing peripheral
leaves recovers $J^+$ uniquely.

\smallskip
\noindent\emph{Enumeration.}
Obtain the peripheral presentations by \cite[Corollary~3.5]{01:DGp}.
Enumerate finite bipartite graphs with the prescribed peripheral
groups as black groups, one for each class, and any further black
groups infinite cyclic. Use finite ordinary generating sets and
finite extra relators at white vertices. For each edge specify
a tuple of words on the black side and corresponding words on the
white side. Require a nonidentity entry. Use only the black
presentations, the finite white relators and the edge identifications
with stable letters in the ordinary graph presentation. Enumerate
Tietze equivalences of these presentations with the input.

Require that the peripheral copies map to the prescribed subgroups
up to conjugacy by the prescribed markings, allowing choices of the
initial identifications. This is a positive test by enumeration.
Require that the cyclic black generators map to primitive loxodromics
in distinct unoriented conjugacy classes. These tests use
Theorem~\ref{02:thm:step4check}(1). Its proof computes
finitely many cosets of the given cyclic subgroup covering its
centralizer, so maximality is tested by cyclic membership there,
or by computing the index from the resulting finite coset list.
Membership in a loxodromic cyclic subgroup follows from the positive
lower bound on stable translation length in the cusped graph and
the word algorithm. White non-elementarity has the positive witness
of a loxodromic element and an element not commuting with it.

Define the edge group to be the actual subgroup generated on the
black side. At the white end add all relations of this subgroup
on the corresponding tuple. This defines a finite relative
presentation there. These added relations already hold in the total
group by the edge identifications. The map from each edge group to
the white group is injective since its composite into the total
group is injective by the black tests. Hence we have a genuine graph
of groups by normal forms, and the white groups inherit word algorithms.
Their incident groups are precisely their peripheral groups for the
ambient structure augmented by the cyclic black groups.
Indeed every nontrivial intersection with a conjugate of a black
group fixes the first edge towards its black vertex. At a white
vertex distinct adjacent black groups have trivial intersection by
malnormality, so the path has length one. There is no duplication
up to white conjugacy among distinct incident orbits.

Adjoin the finitely many distinct maximal loxodromic cyclic black
groups successively to the peripheral structure by
\cite[Corollary~1.7]{OE}. The remaining classes are still loxodromic
because they are contained in no conjugate of the groups adjoined
so far. Now all edges are parabolic. In the minimal tree the white
groups are relatively quasiconvex by
\cite[Proposition~3.4]{01:OuterGL}. They are relatively hyperbolic
for the indicated intersections by \cite[Theorem~9.1]{Hr}, as in
\cite[Lemma~3.8]{01:OuterGL}. Peripheral leaves in the augmented tree
record the peripheral groups contained in white vertices.

\smallskip
\noindent\emph{White tests.}
Run the rigidity test and surface recognition in parallel. The latter
is positive. Search for a generator of each infinite cyclic incident
group, expressed in the tuple, and exponents expressing the whole
tuple in this generator. On success one has finite ordinary
presentations and can search for a marked isomorphism with a compact
hyperbolic surface group with the prescribed boundary list. To deal
with a positive rigidity test we must also recognize the possible
rigid surface, the pair of pants by \cite[Proposition~5.12]{01:GL}.
A positive test is already available. For the negative test compare
with the pants group with its three boundary subgroups. For each
matching, take both finite lists of Theorem~\ref{02:thm:step4check}.
Discard a pair if a composite on the generating tuple is not
simultaneously conjugate to that tuple, or if either assignment fails
to carry an incident tuple into a conjugate of its designated target
group. Reject a trivial image of a nontrivial incident tuple. Also
enumerate violations of all relators in each direction. If a pair
survives forever the maps are homomorphisms with both composites
inner. Thus they are isomorphisms. The peripheral inclusions are
onto by malnormality applied to each composite, so this really
is a relative isomorphism. In the negative case the finite lists
are exhausted in finite time. These parallel tests classify every
permitted white vertex, including pants, and allow the valence
check. No decision on arbitrary nonrigid nonsurface candidates is
needed.

Finally the actual $J^+$ occurs in the enumeration. The edge groups
are finitely generated and the white groups have finite relative
presentations by relative hyperbolicity. After expressing the
edge generators as ordinary generators at the white vertices the
relations of their subgroups follow in the total group from the
black presentations and identifications. The required Tietze
equivalence therefore exists. Dovetailing the searches finishes the
construction.
\end{proof}

\begin{proof}[Proof of Theorem~\ref{01:thm:outer}]
Compute the two augmented trees in finite quotient form. Try the
finitely many isomorphisms of the underlying graphs respecting all
types, markings of peripheral classes and incidence data. At a
surface vertex all incident groups are cyclic. For each choice of
signs on the generators of the boundary groups decide existence of
the marked isomorphism, allowing independent conjugations. This is
the marked hyperbolic group algorithm of \cite{01:DGh}. On success
take one witness and its inverse by enumeration. Only its boundary
restrictions up to conjugacy matter. At each rigid nonsurface white
vertex choose a pair of assignments from Theorem~\ref{02:thm:step4check}
and require that both composites on generators are inner, tested by
simultaneous conjugacy. Here the source tuple in each composite
test generates the entire non-elementary white group. It therefore
contains a loxodromic word in its entries, as required in
Theorem~\ref{02:thm:step4check}(1). The test uses the chosen
substitutions on words, before the assignments have been certified
to induce homomorphisms. Check all the finite extra relators in both
directions. For both vertex types check containment of every image
edge tuple in the specified target incident subgroup up to a common
conjugation for that tuple, rejecting trivial images. Express the
resulting tuples on the generators of the target edge groups.

At each black vertex compare its group with the corresponding black
group, prescribing simultaneously the original edge tuples and
their images transported through the white assignments into the
target black group. Use a separate conjugator for each edge. For
a cyclic black group this just tries the two signs. Make the checks
in both directions with independent choices of black isomorphisms.
These checks are finite and use only the required comparisons.

To prove sufficiency, each successful black test ensures that every
relation in every incident subgroup is respected by the corresponding
white assignment. Indeed the transported tuple is, up to conjugacy,
the image of the original tuple under an actual black isomorphism,
and the target edge group injects in the target black group. Thus
both white assignments now define homomorphisms on the full relative
presentations. The composite tests make them isomorphisms. For an
incident group $E$, after adjusting the conjugations, the forward and
backward restrictions are injections $E\to E'\to E$ whose composite
is conjugation by an element $g$ of the white group. Thus
$1\ne gEg^{-1}\le E$. Malnormality forces $g\in E$, so the
composite maps $E$ onto $E$. The same holds in
the other direction. Hence each restriction maps onto its designated
edge group. The forward black isomorphisms and the forward white
maps now match along actual edge isomorphisms up to the two
incidence conjugators. Bass--Serre theory gives an isomorphism of
the total groups with the required peripheral matching.

Conversely a relative isomorphism preserves the augmented tree by
its construction. Its graph and rigid choices occur in the lists,
up to inner automorphisms, and the surface maps can be replaced by
the selected witnesses with the same oriented boundary data.
Independent conjugations at incidences absorb these changes.
Its inverse provides the reverse choices. Thus one branch succeeds.
\end{proof}

\begin{corollary}\label{01:cor:outer-ol}
Assume the relative hyperbolicity result of \cite{01:R}, the canonical
peripheral computation of Theorem~\ref{01:canonical} and Theorem~\ref{02:thm:step4check}.
The isomorphism problem for torsion-free one-relator groups with
proper canonical peripherals reduces to comparison with tuples in
the canonical peripherals. It suffices to handle the tuples arising
from the finite procedure above.
\end{corollary}
\begin{proof}
Each noncyclic canonical peripheral $P$ satisfies $\M(P)=\{P\}$
by \cite{01:R}. It fixes a point in any free splitting. Indeed its
Baumslag--Solitar subgroups are elliptic there, as the cyclic base
cannot translate on a tree with trivial edge stabilizers unless
the whole subgroup is cyclic. Nontrivial point stabilizers of
vertices in a free splitting form a malnormal family. Apply this
to the action of $P$. Compute the ordinary Grushko decomposition
by \cite[Corollary~1.1]{01:To} using the word algorithm. Locate
the peripheral classes in its factors by enumeration of inclusions.
Each nonfree factor has the induced relative structure by relative
quasiconvexity. Equality with an included peripheral is decided by
membership in that peripheral in the original group. Such factors
need the empty-list comparison. Apply Theorem~\ref{01:thm:outer} to
the other one-ended factors and use Grushko uniqueness. Abstract
isomorphisms preserve the canonical peripheral family.
\end{proof}

\section{The complementary graph}\label{ranksect}
Let $V$ be a non-solvable, non-unimodular generalized Baumslag--Solitar
group. A full tree is a minimal cocompact $V$-tree with infinite cyclic
vertex and edge groups in the given deformation space. We call its
elliptic elements vertical. For a nonidentity vertical $f$ the signed
modulus is $\Delta(g)=n/m$ when $gf^mg^{-1}=f^n$ with $mn\ne0$.
All nontrivial vertical cyclic groups are commensurable.
Non-unimodularity means that some $|\Delta(g)|\ne1$.

Use the node equations \eqref{node} for the fixed finite choices in
Section~\ref{01:sec:recursive}, with $G=V$ and $G'=V'$.
Choose a rooted spanning forest of the node graph. Write $U_i$ for the
product of source labels along the path to $i$, inverting labels on
backward steps. The root tuple in each component consists of
\begin{equation}\label{roots}
                  U_i u_e U_j^{-1}\qquad(e:i\to j).
\end{equation}
Tree arrows give the identity. Retain all the incidence and lattice
loops. Consider a tree $S$ obtained by collapsing an invariant forest in
a full tree, such that each root tuple fixes a vertex. Distinct tuples
may use different vertices. We allow the point tree.

\begin{theorem}[Rank bound]\label{rank}
Suppose the source markings are obtained by the hierarchy described
in Section~\ref{lift} from the full source incidences of a canonical
peripheral. For every such $S$, put $\Gamma=V\backslash S$ and write
$V_z$ for a stabilizer above $z$. Then
\begin{equation}\label{key}
   b_1(\Gamma)+
   \#\{z\in\verts(\Gamma):\Delta(V_z)\ne\{1\}\}\ \le\ 1.
\end{equation}
In particular a vertex with image $\{1,-1\}$ counts in this inequality.
\end{theorem}

The bound concerns the graph remaining after collapse. A marked vertex
may itself have large graph rank. The proof of \eqref{key} uses only
the structural hypotheses stated in Section~\ref{lift}. It uses no
algorithm for comparing marked groups.

\begin{remark}
The source hypothesis is essential. With an empty list the GBS
group $\gp{x,t,b\mid tx^2t^{-1}=x^4,\ [b,x^2]=1}$ has a
one-vertex cyclic graph with two loops and complementary rank two.
Theorem~\ref{rank} excludes this unmarked system from the
terminal comparisons in the proof. The lifting argument uses
the incidence loops even if some of the proposed target maps
subsequently fail the local tests.
\end{remark}

\begin{theorem}[Terminal comparison]\label{alg}
For the terminal systems arising from the full source lists of
Theorem~\ref{01:thm:outer} and Corollary~\ref{01:cor:outer-ol},
or from the empty list at $G=P$, including
unsuccessful candidate matchings, the set $\cD$ is effectively
semilinear. In particular one can decide
$\ell d\equiv r\pmod {p^k}$ for any given integral row $\ell$,
residue $r$, prime $p$ and $k\ge1$.
\end{theorem}

\section{Characters of a two-generator group}\label{chars}
We give the tree argument independently of the hierarchy. All actions
are simplicial and without inversions. We use the geometric realization
with unit edges. Write $b_1(H)=\dim_{\Q}\Hom(H,\Q)$.

\begin{lemma}\label{nielsen}
Let $P$ be a torsion-free, nonfree, two-generated group acting on a
tree $X$ without a global fixed point. There is a generating pair
$(x,y)$ such that $x^j$ fixes an edge for some $j\ne0$. Consequently
if every rational character of $P$ vanishes on every edge group, then
$b_1(P)\le1$.
\end{lemma}
\begin{proof}
Minimize the sum of the two translation lengths over Nielsen moves
on a generating pair. Suppose first that both generators translate,
with lengths $l\le L$. If their axes overlap for length at least $l$,
orient both translations along a common segment of length $l$. At
its initial point the two images are at distance $L-l$. Multiplying
the longer generator on the left by the inverse of the shorter
decreases the sum. Otherwise choose on each axis a fundamental
segment with the overlap in its interior, or with the endpoint of
the bridge in its interior if the axes are disjoint. The four closed
exterior half-trees are disjoint, with cuts taken in edge interiors.
Each generator takes the complement of its negative half-tree into
its positive half-tree, and inversely for the inverse. Ping-pong
would make the pair free.

Thus one generator $x$ fixes a vertex $v$. Suppose neither generator
has a nonzero power fixing an edge. Then $\Fix(x^j)=\{v\}$ for every
$j\ne0$. If the other generator is elliptic, its fixed vertex must be
different. Cut at the midpoint of an edge between the vertices. Every
nonzero power of either generator carries the closed half containing the
other vertex into the open half on its own side, since otherwise it
fixes the cut edge. This gives a free product of two infinite cyclic
groups.

It remains to consider a translation $s$. Choose a fundamental
segment $[a,sa]$ on its axis with the projection of $v$ strictly
inside and both endpoints in edge interiors. Let $H_-,H_+$ be the
closed exterior half-trees at $a,sa$. For $j\ne0$ neither $x^jH_-$
nor $x^jH_+$ meets its original half-tree. Such an intersection would
put the original and moved cut points at equal distances on the same
geodesic from $v$, forcing equality. If $x^jH_-$ meets $H_+$, the two
cut points again lie on one geodesic from $v$, whence
\[
 d(a,x^{-j}sa)=d(x^ja,sa)=|d(v,a)-d(v,sa)|<\ell_X(s).
\]
This contradicts minimality. The other crossing follows by inversion.
All nonzero powers of $x$ therefore send $H_-\cup H_+$ into its
complement, and all nonzero powers of $s$ send the complement into
$H_-\cup H_+$. Ping-pong again contradicts nonfreeness.

Some generator thus has an edge-fixing nonzero power. Under the last
hypothesis every rational character kills this generator, leaving at
most one independent value.
\end{proof}

\begin{lemma}[Counting after vertex identifications]\label{count}
Let $P$ be a nonfree, locally indicable two-generated group.
Suppose $V\le P$ and $S$ is a nontrivial tree as in Section~\ref{ranksect}.
Suppose $S$ embeds $V$-equivariantly in a $P$-tree $X$ and that
\begin{enumerate}
\item the map on unoriented edge orbits from $V\backslash S$ to
$P\backslash X$ is bijective,
\item $P_e=V_e$ for every edge $e$ of $S$.
\end{enumerate}
Then \eqref{key} holds.
\end{lemma}
\begin{proof}
There is no $P$-fixed point, for its projection to $S$ would be
$V$-fixed. Here $S$ is minimal since it is a collapse of a minimal
tree. Each edge group is conjugate to a vertical cyclic group of $V$.
For its generator $f$ some $g\in V$ conjugates $f^m$ to $f^n$
with $m\ne n$. Thus every rational character of $P$ kills the edge
group. Applying Lemma~\ref{nielsen} to this action gives $b_1(P)\le1$.

Put $\Lambda=P\backslash X$. The map $\Gamma\to\Lambda$ is bijective
on unoriented edges and onto on vertices, since every vertex of $X$
touches an edge. Thus, writing $t_0=|\verts(\Gamma)|-|\verts(\Lambda)|$,
\begin{equation}\label{mergers}
                    b_1(\Lambda)=b_1(\Gamma)+t_0 .
\end{equation}
Let $Z$ be the set of vertices counted in \eqref{key} and $W$ the set
of vertices of $\Lambda$ whose entire fibre lies in $Z$. A fibre of
size $a$ contributes at most $a-1$ elements of $Z$, plus one if it lies
in $Z$. Hence $|Z|\le t_0+|W|$.

Fix $w\in W$ and a lift $\widetilde w$. Every incident edge at
$\widetilde w$ is a translate of an edge of $S$ at a vertex over
$z\in Z$. The corresponding conjugate of $V_z$ lies in
$P_{\widetilde w}$ and contains the full edge stabilizer. Inside $V_z$
an element of modulus different from $1$ conjugates unequal signed
powers of that edge generator. Thus every incident edge group dies in
$H_1(P_{\widetilde w},\Q)$. If the modulus is $-1$ the two powers have exponents $m$ and
$-m$, so a character with values in $\Q$ still vanishes on the
generator. The argument applies at both ends of a loop.

The vertex groups of $\Lambda$ are nontrivial and finitely generated.
Indeed they contain incident infinite cyclic groups. In each vertex
group retain generators of the incident edge images and the vertex
syllables used by a finite generating set of $P$ in the graph
presentation. With the same edge groups this smaller graph of groups
embeds by normal forms, and intersects each old vertex group in exactly
the retained subgroup. It generates $P$, proving the assertion.

Local indicability gives a nonzero character at $\widetilde w$.
It extends by zero on the other vertex groups and all stable letters
because it kills the incident groups. Restriction to vertex groups
shows that these $|W|$ characters are independent modulo the graph
characters. Consequently
\[
 1\ \ge\ b_1(P)\ \ge\ b_1(\Lambda)+|W|
   \ =\ b_1(\Gamma)+t_0+|W|\ \ge\ b_1(\Gamma)+|Z| .
\]
\end{proof}

\section{Lifting a terminal splitting}\label{lift}

\subsection{Source markings and the two-generator subgroup}
We record the facts about the comparison at a canonical peripheral
$D$ in the direction in which it is the source.
\begin{enumerate}
\item By \eqref{containment}, after conjugacy $D$ lies in the
nonfree two-generated subgroup $P$ of $G$. This subgroup is locally
indicable by Brodski\u{\i}'s theorem \cite[Corollary~3.2]{05:Howie}.
\item Either $D=P$, or $D$ is the stabilizer of a black vertex in
the augmented tree $J^+$ of the one-ended factor containing $P$.
In the latter case the source list at $D$ contains a generating
tuple of each incident group, up to a separate conjugation for
each incidence orbit. Added leaves have incidence group $D$.
\item Use the uncollapsed hierarchy of $D$. At each level use
the original source turns, the full incidence loops and the
root tuples \eqref{roots}, as detailed below. Additional tuples
are allowed. At the initial tree the children are GBS terminals.
All earlier levels on a descending path have cyclic edge groups
and use the single incidence node after the shift calculation.
\end{enumerate}
For clarity, $P$ is freely indecomposable by Grushko's theorem, since
a nontrivial free product generated by two elements without torsion
would be free. Thus the one-ended factor containing the noncyclic $D$
also contains $P$, by uniqueness of the fixed vertex in the free
splitting. If that factor is itself $D$, then $D=P$, which accounts
for the empty list in this case. In the other case we use $J^+$
relative to the canonical peripherals, with all its black vertices.
The proof below uses the restriction of $J^+$ to $P$, even when that
action is nonminimal.

\subsection*{One refinement and collapse}
Let $H$ act on an old tree $T$. Choose a vertex $v$ with group $B$
and a $B$-tree $Y$ in which the stabilizers of all incident edges
fix points. Replace the orbit of $v$ by copies of $Y$ and all other
vertices by points. For each $B$-orbit of incident edges choose an
attachment vertex fixed by its stabilizer and translate the choice.
This gives a tree, since collapsing the inserted trees recovers $T$
and the vertex spaces are trees. Now collapse all the \emph{old} edges,
leaving all inserted edges intact.

Each inserted tree embeds in the result. The unique path between
two of its points already lies in that tree, so distinct points
cannot be connected by old edges alone. Surviving open edges have
unique preimages. In particular, an element carrying one edge of the
chosen copy to another must preserve its old vertex and hence belongs
to $B$. Edge orbits and edge stabilizers of $Y$ are therefore preserved
on passing from $B$ to $H$. The same holds for oriented edges, so
inversions cannot be introduced. Vertices belonging to different
copies may become identified.

\subsection*{Keeping the parent tuples elliptic}
At a child vertex suppose each tuple \eqref{roots} fixes a point in
its tree. At every other child we use the point tree. For a component
choose a fixed vertex $y$ of its root tuple and put $y_i=U_i^{-1}y$.
Since $(U_i u_e U_j^{-1})y=y$, we obtain simultaneously for every
source turn
\begin{equation}\label{turn}
                        y_i=u_e y_j\qquad(e:i\to j).
\end{equation}
This also holds for tree arrows. The incidence node for a germ $h$
has loops for generators of the whole incident subgroup, so its point
$y_h$ is an allowed attachment. We check that \emph{all} occurrences
of a given germ can use this point.

At positive index the common shift is absorbed in the incidence
variable and the calculated differences are absorbed in the target
labels. There is just one source node for $h$. The same applies to
unbalanced arrows at index zero. On an initial torus incidence the
extra occurrence node and the base node carry the same lattice of
rank two, also for the translation lattice of a Klein bottle group.
At this stage the inserted nontrivial tree is $S$ at a GBS terminal.
The lattice fixes both points and cannot fix an edge with cyclic
stabilizer. Thus the points coincide. The extra lattice loops are
legitimate in the comparison because the remaining target shift is
in the abelian lattice. These are exactly the substitutions in
Lemmas~\ref{01:lem:positive-shifts} and \ref{01:lem:unbal-shifts}
and Section~\ref{01:sec:lattice-nodes}. The later steps going up the
hierarchy have the single incidence node convention.

For a parent tuple, start at the point of its root node. In a based
loop for any entry, a vertex letter $u$ takes the outgoing point to
the incoming point by \eqref{turn}. At an old edge letter the two
corresponding attachment points, translated by the path prefix, are
identified by the collapse. More explicitly, for a prefix $g$ the
turn gives $g y_i=gu y_j$, and at an edge $e$ the collapse gives
$g y_h=ge y_{\bar h}$ in the groupoid convention
$i_h(a)e=e i_{\bar h}(a)$. Following the path shows that its label
fixes the starting point. This point works for every entry of the
tuple. Length-zero paths use the root loop itself. Conjugating a tuple
when choosing its based representative simply translates the fixed
point back. This proves the assertion for the parent.

\begin{proof}[Proof of Theorem~\ref{rank}]
For the point tree \eqref{key} is immediate. Otherwise apply the
preceding construction successively from $V$ to $D$, using the branch
containing the chosen terminal. If $V=D$ there is no step. We get a
$D$-tree containing $S$ with the edge properties of
Lemma~\ref{count}, in which every original source tuple at $D$ fixes a
point.

If $D=P$ we are done with the construction. Otherwise restrict the
old action on $J^+$ to $P$. The chosen black vertex still has
stabilizer exactly $D$. Every edge incident there has stabilizer
contained in a $D$-conjugate of a subgroup generated by one of the
source tuples. Refine just this $P$-orbit using the $D$-tree and
collapse all the old edges. The result is a $P$-tree $X$ satisfying
both edge assertions of Lemma~\ref{count}, by composition. This step
does not require a finite quotient of the restricted old action.
The new quotient is finite because its edges come from $\Gamma$.
Lemma~\ref{count} proves the theorem.
\end{proof}

\section{The terminal comparison algorithm}\label{terminal-alg}

\subsection*{Choosing the relative graph}
A system of special factors is the collection of conjugacy classes
of noncyclic vertex groups in a collapse of a full tree. Compute the
least system carrying the root tuples by
\cite[Corollary~4.14 and Theorem~4.15]{P}. We take $I_v=\{1\}$
at each vertex in the notation of \cite[Definition~3.1 and
Examples~3.2]{P}, allowing every nontrivial cyclic subgroup of a
vertex group. For each tuple take its
entries and their pairwise products, retaining only elements translating
in a full tree. The discarded elements stay elliptic in every collapse.
The remaining tests suffice because two elliptics with disjoint fixed
sets have translating product, and finitely many pairwise intersecting
subtrees have common intersection. An empty test list gives the empty
system. A realizing tree can also be found by enumeration. Enumerate
finite minimal cyclic graphs, mutually inverse isomorphisms with $V$
certified on relators and generators, and subgraphs for collapse.
For the noncyclic components certify equality
up to conjugation with the computed factors by exhibiting the two
inclusions on generating tuples. Such a certificate exists by the
definition of a system. Reduce non-loop edges surjective at an ordinary
cyclic endpoint as in Section~\ref{relative}. Denote the noncyclic vertex groups
by $B_1,\ldots,B_s$. The other vertices are vertical cyclic.

The source calculation alone suffices for Theorem~\ref{rank}. A
candidate white assignment on the target side might generate only a
proper subgroup of an incidence. For a solution of \eqref{node},
telescoping gives
\[
 \phi(U_i u_e U_j^{-1})=
 c_{\rm root}\, U'_i u'_e (U'_j)^{-1}\,c_{\rm root}^{-1}.
\]
Between non-solvable GBS groups the verticals are intrinsic. A
commensurated cyclic subgroup generated by a translation would give
an invariant line and hence a virtually abelian group. A solution
therefore transports the least system and the signed modular images
of its factors. Write $r(H)$ for the rank of the free quotient by the
normal closure of the inherited verticals. Extending maximal trees
in the collapsed subgraphs gives
\[
                    b_1(\Gamma)=r(V)-\sum_{i=1}^s r(B_i).
\]
Thus the complementary graph rank is also intrinsic. Compute the
target system independently and reject incompatible ranks or modular
data. No surjectivity of a proposed white assignment is used.
For a reverse comparison apply the argument to its own source.

\begin{lemma}[The empty system]\label{empty}
In the non-solvable non-unimodular case, if both least systems are
empty and both graph ranks are one, comparison reduces to the
one-circuit case with a marked factor of trivial signed modulus.
\end{lemma}
\begin{proof}
Every root tuple is elliptic in a full tree. There are no designated
pairs, since a rank-two abelian group cannot lie in a cyclic vertex
group. By the spanning forest calculation, ordinary comparison of
the root tuples suffices, including when the list is empty.

In a reduced cyclic graph of rank one choose a vertex all of whose
incidences have proper image. A leaf works if present. Otherwise the
graph is a circuit, and a unit incidence can occur only on a single
loop, which would give a solvable group. A generator $a$ at the
chosen vertex fixes just that vertex. Hence $\gp a$ is maximal among
vertical cyclic groups. Every maximal vertical cyclic group on the
target side is conjugate to an entire vertex group, by ellipticity.
Try every target vertex generator $a'$ and both signs $\epsilon$.

Adjoin a loop of labels $(1,1)$ at the chosen vertex on each side,
giving
\[
     Y= V *_{\gp a}(\gp a\times\gp b),\qquad
     Y'= V' *_{\gp{a'}}(\gp{a'}\times\gp{b'}).
\]
Add the single tuple $(a,b)$ matched to $((a')^\epsilon,b')$.
Collapsing the new loop gives a system consisting of its torus
$L=\gp{a,b}$, with complementary rank one. This is the least system.
Indeed a factor of the least system must contain $L$ after conjugacy,
and must itself lie in a conjugate of $L$ by minimality. In the
displayed splitting $L$ fixes a unique vertex since edges are cyclic,
so these inclusions force equality. The same argument applies in $Y'$.
The new marked groups have trivial signed modulus.

An original comparison takes $a$ to a conjugate of some $(a')^\epsilon$.
After inner adjustment it extends by $b\mapsto b'$. Conversely an
enlarged comparison takes the marked entry $b$ to a conjugate of
$b'$, and hence carries its normal closure onto that of $b'$.
The quotient isomorphism gives the original comparison, with all root
tuples still matched. This proves the reduction using
Lemma~\ref{many}.
\end{proof}

\begin{proof}[Proof of Theorem~\ref{alg}]
First reject type mismatches. For elementary and unimodular vertices
use Sections~\ref{01:sec:recursive} and \ref{solv}. In particular, the torus and Klein bottle incidence
calculations retain the lattice coordinates in linear equations after
the finite choices. The solvable ascending groups $\bs(1,n)$ with
$|n|>1$ have no lattice pairs, so mixed comparison suffices there.

In the non-solvable non-unimodular case perform the preceding tests.
If the least system is the full group on both sides,
apply Theorem~\ref{main}. Otherwise apply
Theorem~\ref{rank} to the reduced relative graph.
\begin{enumerate}
\item If $\Gamma$ is a tree, its vertex groups in a lift of the tree
generate $V$. At least
one must be non-unimodular. By \eqref{key} it is unique and all
others have signed modulus identically one. Apply
Proposition~\ref{tree}.
\item If $b_1(\Gamma)=1$, every marked factor has trivial signed
modulus. Apply Lemma~\ref{many} when $s>0$ and
Lemma~\ref{empty} when $s=0$.
\end{enumerate}
These exhaust the possibilities. The comparison algorithms retain the original nodes and
the joint differences. In particular one
retains $c_i=\phi(U_i)^{-1}c_{\rm root}U'_i$ throughout the forest
calculation. The output is an effective semilinear set, a finite
union of translates of finitely generated additive monoids.
Intersecting it with
$\ell d-r=p^k z$, $z\in\Z$, is a Presburger test.
\end{proof}

\section{Proof of the isomorphism theorem}\label{finish}

\begin{proposition}[Comparison at a canonical peripheral]\label{decisionlocal}
Let $D,D'$ be a matched pair in a directed comparison of the
augmented trees. Give $D$ its complete list of generating tuples
of the incident edge groups. On the other side take the prescribed
images of these tuples from a candidate assignment. One can decide
the simultaneous marked comparison. One may append any finite list
of further tuples on both sides. The conclusion holds also with an
empty incidence list when $D=P$.
\end{proposition}

\begin{proof}
Compute the two uncollapsed hierarchies by
Theorem~\ref{01:thm:rec-inc}. Their isomorphism invariance allows
us to reject different levels, vertex types or underlying graph
types. At each level keep the finite choices of matching, tuple bases,
signs, edge maps and cosets separate. A prescribed incident map is
imposed by a single tuple on its generators. All the path turns
of all further tuples are retained.

At positive index use Lemma~\ref{01:lem:positive-shifts} and the
spanning forest calculation. This gives independent mixed problems
at strictly lower indices, with one conjugator at each tuple root.
Do this also when a child is itself a terminal. If a group at index
zero is GBS, the problem on that group consists of the resulting
tuples, with no extra equations. Otherwise at its uncollapsed initial
tree use Lemma~\ref{01:lem:unbal-shifts}. For every remaining torus
occurrence, temporarily allow two independent lattice coordinates at
the two ends as in Section~\ref{01:sec:lattice-nodes}. Keep the full
loops at the base and the lattice loops at every occurrence.
Section~\ref{lift} applies to precisely these equations, even if
the chosen target assignment fails to be a homomorphism on the
whole white group.

At each non-elementary terminal compute the full joint set of
differences by Theorem~\ref{alg}. The elementary vertex equations
give linear conditions with finitely many alternatives. At a
virtually abelian vertex retain the lattice \emph{variables}
themselves where needed, using the cosets and the linear equations
of Section~\ref{01:sec:lattice-nodes}. For each occurrence impose
equality of the two copies of the shift in the common lattice basis,
including the known changes of coordinates. In particular every
coordinate used at a given vertex comes from one and the same local
solution.

For clarity, in a fixed branch the final conditions have the form
\[
      d_v\in\cD_v,\qquad \sum_v A_vd_v+Bz=b
\]
with integral matrices and with integer variables $z$ for the
elementary equations. A component $a+\sum_i\mathbb N b_i$ of a
semilinear set is encoded by $d_v=a+\sum_i n_i b_i$ and $n_i\ge0$.
Thus the test is existential Presburger arithmetic. Any further
congruence is imposed by adjoining a multiple of its modulus.
This procedure decides the full equations in the groups.

For necessity, any marked isomorphism supplies one of the finite
branches and the actual common shifts at both ends. Conversely, choose
realizations for the joint vectors in a successful branch. The equalities
make the occurrence shifts agree at both ends of every edge.
Equations \eqref{01:eq:node-edge} and \eqref{01:eq:node-turn} then
give the isomorphism of groupoids and the required conjugacies of
tuples. Induction up the positive levels proves sufficiency.
There are finitely many choices at every step, and every positive
level decreases the partition index. This proves termination.
\end{proof}

\begin{proof}[Proof of the Main Theorem]
Cyclically reduce the relators. Empty relators present free groups.
The one-relator torsion theorem \cite{05:LS} detects torsion by a
nonempty proper power. Different torsion status excludes isomorphism.
If both groups have torsion, Newman's spelling theorem \cite{01:New}
gives hyperbolicity, and we apply \cite{01:DGh}.

For the torsion-free inputs use Theorem~\ref{01:canonical}.
The canonical family is intrinsic, so the two groups must agree
on whether it is empty, consists of the entire group, or is
nonempty and proper. In the empty case Theorem~A of \cite{01:R}
again gives the hyperbolic case.

When the whole group is its single peripheral, \eqref{containment}
gives $D=G=P$. Apply Proposition~\ref{decisionlocal} with empty
lists. The rank argument thus applies directly to the whole group.

Finally suppose both families are proper and nonempty.
Corollary~\ref{01:cor:outer-ol} gives finitely many tests. For
a factor equal to a canonical peripheral we have $D=P$ by
Section~\ref{lift}. In all remaining tests at noncyclic black
vertices, Proposition~\ref{decisionlocal} applies to the forward
and reverse comparisons independently, each time using the actual
source list of that direction. The composite tests in
Theorem~\ref{01:thm:outer} guarantee that the surviving white
assignments restrict to isomorphisms of the incident subgroups.
Its gluing argument and Grushko uniqueness now prove the decision
assertion.

After a positive decision enumerate two maps on the finite
generating sets with derivations of the relators and of both
composite identities on generators. The existence just proved
ensures termination and gives an explicit isomorphism and inverse.
\end{proof}

\section*{Acknowledgment}
The authors used ChatGPT~\cite{ChatGPT} to explore examples,
check proof arguments, verify references, and
prepare and revise the manuscript. The authors are responsible
for the mathematical content of the paper.

\clearpage
\renewcommand{\bibliofont}{\fontsize{9}{10.5}\selectfont}

\end{document}